\documentclass[11pt,a4paper]{article}
\usepackage[a4paper,margin=20mm]{geometry}
\usepackage[T1]{fontenc}
\usepackage[numbers, sort&compress]{natbib}
\usepackage{mathpazo, courier, microtype}
\usepackage{amsmath,amssymb,amsthm,mathtools,mathrsfs}
\usepackage{enumitem,xcolor,hyperref}
\usepackage{array,tabularx,booktabs,float,etoolbox}
\allowdisplaybreaks[2]
\hypersetup{
	hypertexnames=false,
	colorlinks,
	citecolor=blue,
	filecolor=blue,
	linkcolor=blue,
	urlcolor=black
}

\numberwithin{equation}{section}
\newtheorem{thm}{Theorem}[section]
\newtheorem{prop}{Proposition}[section]

\newtheorem{rem}{Remark}[section]
\newtheorem{lem}{Lemma}[section]
\newtheorem*{LEC}{Lane--Emden Conjecture}

\renewcommand{\d}{\mathrm{d}}
\newcommand{\dd}{\,\d}
\newcommand{\G}{\mathcal G}

\newcommand{\lam}{\lambda}
\newcommand{\Lam}{\Lambda}
\newcommand{\N}{\mathbb{N}}
\newcommand{\R}{\mathbb{R}}
\newcommand{\cL}{\mathcal{L}}

\renewcommand{\S}{\mathbb{S}}

\newcommand{\Ga}{\Gamma}
 
\renewcommand{\d}{\mathrm{d}}

\newcommand{\pa}{\partial}

\newcommand{\K}{\mathcal K}
\newcommand{\ve}{\mathbf e}
\newcommand{\hmu}{h_\mu}
\newcommand{\ellmu}{\ell_\mu}
\newcommand{\envM}{\mathscr M}

\newcommand{\E}{\mathcal E}
\newcommand{\IB}{\mathsf{B}}
\newcommand{\IC}{\mathsf{C}}
\newcommand{\ind}{\mathbf 1}

\renewcommand{\S}{\mathbb{S}}
\newcommand{\var}{\varepsilon}
\renewcommand{\d}{\mathrm{d}}
\newcommand{\be}{\begin{equation}}     \newcommand{\ee}{\end{equation}}
\title{\bf Classification of positive solutions to the 
	critical Hartree Lane--Emden system}
\author{
	Yuxia Guo\thanks{\raggedright Department of Mathematical Sciences,
		Tsinghua University, Beijing 100084, China. E-mail: \href{mailto:yguo@tsinghua.edu.cn}{\texttt{yguo@tsinghua.edu.cn}}.},\quad
	Miaomiao Niu\thanks{School of Mathematics, Statistics and Mechanics,
		Beijing University of Technology, Beijing 100124, China.
		E-mail: \href{mailto:niumiaomiao@bjut.edu.cn}{\texttt{niumiaomiao@bjut.edu.cn}}.},\quad
	Zhongwei Tang\thanks{School of Mathematical Sciences, Laboratory of Mathematics and
		Complex Systems, Ministry of Education, Beijing Normal University,
		Beijing 100875, China.
		E-mail: \href{mailto:tangzw@bnu.edu.cn}{\texttt{tangzw@bnu.edu.cn}}.},
	\quad
	Heming Wang\thanks{State Key Laboratory of Mathematical Sciences, Academy of
		Mathematics and Systems Science, Chinese Academy of Sciences,
		Beijing 100190, China.
		E-mail: \href{mailto:hmwang@amss.ac.cn}{\texttt{hmwang@amss.ac.cn}}. }
}
\date{}
\makeatletter

\begin{document}
	\maketitle

	\begin{abstract}
We classify all positive classical solutions of the Hartree
Lane--Emden system in $\R^N$
\be\label{1}\tag{$*$}
 \left\{\begin{aligned}
 -\Delta u(x)&=\Big(\int_{\R^N}\frac{v(y)^p}{|x-y|^\mu}\dd y\Big)v(x)^{p-1}&&\text{ for }\, x\in \R^N,\\
 -\Delta v(x)&=\Big(\int_{\R^N}\frac{u(y)^q}{|x-y|^\mu}\dd y\Big)u(x)^{q-1}&&\text{ for }\, x\in \R^N,\\u,v&>0&&\text{ in }\, \R^N,
 \end{aligned}\right.
\ee 
where $N\ge3$, $\mu\in(0,N)$ and $p,q>1$ satisfy
\[
 \frac{1}{p}+\frac{1}{q}=\frac{2(N-2)}{2N-\mu}.
\]
We first prove that \eqref{1} has a unique positive radial solution
$(U,V)$ centered at the origin with $V(0)=1$. Every positive classical solution
$(u,v)$ of \eqref{1} has the form
\[ \left\{\begin{aligned}
 u(x)&=\lam ^{\frac{2N-\mu}{2q}}U(\lam (x-a)),\\
  v(x)&=\lam ^{\frac{2N-\mu}{2p}}V(\lam (x-a)),
   \end{aligned}\right.
\]
for a unique pair $(a,\lam )\in\R^N\times(0,+\infty)$. Moreover, the two components
are strictly decreasing in $|x-a|$ and satisfy
\[ \iint_{\R^N\times\R^N}
 \frac{u(x)^q u(y)^q}{|x-y|^\mu}\dd x\dd y
 =
 \iint_{\R^N\times\R^N}
 \frac{v(x)^p v(y)^p}{|x-y|^\mu}\dd x\dd y<\infty .\]
No a priori estimate, decay at infinity or finite energy is assumed.
\end{abstract}



\makeatother

\tableofcontents

\section{Introduction}\label{sec:intro}

We study positive classical solutions of the Hartree Lane--Emden system
\be\label{maineq}\tag{S}
 \left\{\begin{aligned}
 -\Delta u(x)&=\Big(\int_{\R^N}\frac{v(y)^p}{|x-y|^\mu}\dd y\Big)v(x)^{p-1}&& \text{ for }\,x\in\R^N,\\
 -\Delta v(x)&=\Big(\int_{\R^N}\frac{u(y)^q}{|x-y|^\mu}\dd y\Big)u(x)^{q-1}&& \text{ for }\,x\in\R^N,
 \end{aligned}\right.
\ee
where $N\geq 3$, $\mu\in(0,N)$, and the pair $(p,q)\in(1,\infty)^2$ is on the critical hyperbola
\be\label{curve}
 \frac{1}{p}+\frac{1}{q}=\frac{2(N-2)}{2N-\mu}.
\ee
A nonnegative pair $u,v\in C^2(\R^N)$ is a classical solution of
\eqref{maineq} if the integrals are finite and the equations hold
at every $x\in\R^N$. By the maximum principle, either $(u,v)=(0,0)$
or $u,v>0$ in $\R^N$.

System \eqref{maineq} arose in Hartree--Fock theory. Applications in
quantum mechanics and the theory of Bose--Einstein condensates include
the study of collapse phenomena (see, e.g., \cite{ES2007,LY1987}).
As $\mu\uparrow N$, the normalized Riesz kernel
\[
 \frac{\Ga (\frac{\mu}{2})}
 {\Ga (\frac{N-\mu}{2})\pi^{\frac{N}{2}}2^{N-\mu}|x|^\mu}
\]
converges to the Dirac mass at the origin in the sense of distributions.
With the normalized kernel, the formal limit of \eqref{maineq}
is the Lane--Emden system
\be\label{LES}\tag{LE}
 \left\{\begin{aligned}
 -\Delta u&=v^r &&\text{ in }\, \R^N,\\
 -\Delta v&=u^s &&\text{ in }\, \R^N,\\
 u,v&\geq 0 &&\text{ in }\, \R^N,
 \end{aligned}\right.
\ee
with $r=2p-1$ and $s=2q-1$.

For $p=q=(2N-\mu)/(N-2)$, Le \cite{L2021} classified all positive
solutions of \eqref{maineq}. Each solution has the form
\[
 \left\{\begin{aligned}
  u(x)&=C_1\Big(\frac{\lam}{1+\lam^2|x-x_0|^2}\Big)^{\frac{N-2}{2}},\\
  v(x)&=C_2\Big(\frac{\lam}{1+\lam^2|x-x_0|^2}\Big)^{\frac{N-2}{2}},
 \end{aligned}\right.
\]
for some positive constants $C_1,C_2,\lam $ and $x_0\in\R^N$.  

Local estimates for \eqref{maineq} are more delicate than for \eqref{LES}
because each Hartree potential depends on the values of the solution
throughout $\R^N$.
Hartree interactions arise in the study of boson stars and stellar
collapse (see, e.g.,  Elgart and Schlein \cite{ES2007} and Lieb and Yau \cite{LY1987}).
For an introduction to the scalar Choquard equation, we refer to
Moroz and Van Schaftingen \cite{MVS2017}.
For results on scalar Hartree equations, see, e.g., \cite{DY2019,L2020,Lei2018}.
For more recent studies related to Hartree type systems, see, e.g., \cite{CW2024,CD2019,CDH2026,DFQ2018,DQ2023,DGY2022,GP2023,MYZ2022,NTWX2026,W2024,YRZ2022,Z2027,LY2026,P2022,DLQ2021,NTWX2027,LL2023}.

For the scalar Lane--Emden equation and the sharp Sobolev inequality,
we refer to \cite{GS1981a,GS1981b,LZ1995} and \cite{T1976}, respectively.

For system \eqref{LES}, de Figueiredo and Felmer \cite{FF1994},
Mitidieri \cite{M1993}, and Serrin and Zou \cite{SZ1994,SZ1996}
formulated the following nonexistence conjecture in the early 1990s.
\begin{LEC}
If $r,s>0$ satisfy
\be\label{subcritical}
 \frac{1}{r+1}+\frac{1}{s+1}>\frac{N-2}{N},
\ee
then \eqref{LES} has no positive classical solution.
\end{LEC}
\begin{rem}
The strict inequality  in \eqref{subcritical} is sharp. Lions \cite{L1985} obtained a
positive ground state on the critical curve, while Serrin and
Zou \cite{SZ1998} constructed positive radial solutions on and
above the critical curve. 
\end{rem}

The conjecture has motivated extensive research over the past decades.
For early results, partial proofs in various ranges of exponents, and
related a priori estimates, see, e.g.,
\cite{PS1986,CDFM1992,M1993,FF1994,SZ1994,S1995,M1996,SZ1996,BM1998,L1998,RZ2000,BM2002,Z2002,FS2005,MC2006,PQS2007,CL2009,S2009,CH2019,LLW2025}.
Further progress on weighted systems, stable solutions, and higher-order or
fractional systems in $\R^N$ can be found in
\cite{BG2010,P2012,C2013,FG2014,MHH2017,LZ2019,MY2019,LZ2021,L2022,CLZ2022,LYZ2024} and the references therein.
Recently, OpenAI \cite{O2026}
proved the full subcritical conjecture, including its H\'enon--Lane--Emden extension.
For recent progress on related problems, see, e.g., \cite{MW2026,LLZ2026,L2026,HZ2026,XL2026,M2026a,LZ2026,M2026b}.

On the critical hyperbola
\be\label{critical}
 \frac{1}{r+1}+\frac{1}{s+1}=\frac{N-2}{N},
\ee
we ask whether translation and dilation of a ground state account for
any positive solution of \eqref{LES}. Hulshof and van der Vorst \cite{HV1996}
proved uniqueness of the ground state up to translation and dilation.
For the corresponding integral system, Chen, Li and Ou \cite{CLO2005}
and Hang \cite{H2007} proved radial symmetry under integrability
assumptions. Recently, Guo, Hu, Peng and Yuan \cite{GHPY2026} classified
all positive classical solutions of \eqref{LES} on the critical
hyperbola \eqref{critical},  without assuming boundedness, decay at infinity or finite energy.

For the Hartree system \eqref{maineq}, our earlier work \cite{GNTW2026}
settled the Hartree Lane--Emden conjecture of Du, Li and Yang \cite{DLY2025}. More precisely,
$(0,0)$ is the only nonnegative classical solution when $p,q>1$ satisfy
\[
 \frac{1}{p}+\frac{1}{q}>\frac{2(N-2)}{2N-\mu}.
\]
On the critical curve \eqref{curve}, Le and Yang proved existence
(see \cite[p.~1]{LY2026arxiv}). Lu and Yang \cite[Corollary~1.2]{LY2026arxiv}
proved finite energy, radial symmetry and nondegeneracy for positive
classical solutions with finite potentials. We ask whether any two positive
solutions of \eqref{maineq} differ only by a translation and a dilation.

When $p=q$, Le \cite{L2021} used the method of moving spheres
for the integral system to prove $u=v$ and obtain the explicit
formula above. For related results on conformally invariant
integral equations, see Li \cite{Li2004} and Chen, Li and Ou
\cite{CLO2006}.

When $p\ne q$, \eqref{curve} implies
$(2N-\mu)/(N-2)\in(\min\{p,q\},\max\{p,q\})$.
Inversion in a sphere then introduces nonconstant weights in
\eqref{maineq}, so Le's argument in \cite{L2021} does not apply directly.  We start with the explicit solution for $p=q$, extend the family of
radial solutions to all $(p,q)$ on the critical curve \eqref{curve},
and then prove that every positive solution is radial about some point.


We call $(u,v)$ radial if $u$ and $v$ are radially symmetric about the same point. We first consider radial solutions centered at the origin and normalized
by $v(0)=1$.
\begin{thm}\label{thm:existence}
Let $N\ge3$, $\mu\in(0,N)$ and $p,q>1$ satisfy \eqref{curve}.
Then \eqref{maineq} has a unique positive radial classical solution
$(U,V)$ centered at the origin with $V(0)=1$.
\end{thm}
\begin{rem}
Theorem \ref{thm:existence} proves existence on the critical curve
in \cite[Conjecture 5.3]{DLY2025} and uniqueness among radial solutions
centered at the origin with $V(0)=1$.
\end{rem}

We now state the classification of all nonzero nonnegative classical solutions of \eqref{maineq}.
\begin{thm}\label{main}
Let $N\ge3$, $\mu\in(0,N)$ and $p,q>1$ satisfy \eqref{curve}.
For any nonzero nonnegative classical solution $(u,v)$ of \eqref{maineq},
there exist unique $a\in\R^N$ and $\lam >0$ such that
\be\label{intro:orbit}
\left\{\begin{aligned}
 u(x)&=\lam ^{\frac{2N-\mu}{2q}} U(\lam (x-a)), \\
 v(x)&=\lam ^{\frac{2N-\mu}{2p}} V(\lam (x-a)),
 \end{aligned}\right.
 \ee
where $(U,V)$ is the positive radial classical solution in Theorem \ref{thm:existence}.
The two components decrease strictly with $|x-a|$. Moreover,
\[
 u\in L^{\frac{2Nq}{2N-\mu}}(\R^N),\quad
 v\in L^{\frac{2Np}{2N-\mu}}(\R^N),
\]
and
\be\label{intro:energy}
 \iint_{\R^N\times\R^N}
 \frac{u(x)^q u(y)^q}{|x-y|^\mu}\dd x\dd y
 =
 \iint_{\R^N\times\R^N}
 \frac{v(x)^p v(y)^p}{|x-y|^\mu}\dd x\dd y<\infty .
\ee
\end{thm}
\begin{rem}
 The point $a$ in
\eqref{intro:orbit} is the unique maximum point of the two components, and
$\lam =v(a)^{\frac{2p}{2N-\mu}}$.
\end{rem}

We now outline the proofs of Theorems \ref{thm:existence} and \ref{main}.

To describe the scaling, we set
\be\label{intro:ab}
 n=N-2,\quad \hmu=\frac{\mu}{2},\quad
 \alpha=\frac{N-\hmu}{q},\quad \beta=\frac{N-\hmu}{p}.
\ee
By \eqref{curve}, we have $q\alpha=p\beta=N-\hmu$ and $\alpha+\beta=n$.
For $a\in\R^N$ and $\lam>0$, we write
\be\label{intro:dilation}
 u_{\lam ,a}(x)=\lam ^\alpha u(\lam (x-a)),\quad
 v_{\lam ,a}(x)=\lam ^\beta v(\lam (x-a)).
\ee
With the exponents in \eqref{intro:ab}, a change of variables shows
that \eqref{intro:dilation} maps solutions of \eqref{maineq} to solutions.

To compare the two energies in \eqref{intro:energy}, we write Hartree potentials
\[
 K_{\mu,p}^v(x)=\int_{\R^N}\frac{v(y)^p}{|x-y|^\mu}\dd y,\quad
 K_{\mu,q}^u(x)=\int_{\R^N}\frac{u(y)^q}{|x-y|^\mu}\dd y,
\]
and set
\[
 g=-\Delta u=K_{\mu,p}^v v^{p-1},\quad 
 f=-\Delta v=K_{\mu,q}^u u^{q-1}.
\]
We use the Newtonian kernel $\G(x)=1/(n|\S^{N-1}|\,|x|^n)$ for $x\neq0$.
By Lemma \ref{app:representation}, we have
\be\label{intro:int}
 u(x)=\int_{\R^N}\G(x-y)g(y)\dd y,\quad 
 v(x)=\int_{\R^N}\G(x-y)f(y)\dd y.
\ee
Since $\G(x-y)=\G(y-x)$, Tonelli's theorem implies
\be\label{intro:tonelli}
 \int_{\R^N}u(x)f(x)\dd x
 =
 \iint_{\R^N\times\R^N}f(x)\G(x-y)g(y)\dd x\dd y
 =
 \int_{\R^N}v(y)g(y)\dd y.
\ee
Identity \eqref{intro:tonelli} proves equality of the energies in
\eqref{intro:energy} even if each equals $+\infty$.

The proofs of Theorems \ref{thm:existence} and \ref{main} are described in the following steps.

\textbf{Step 1.} Existence and uniqueness of radial solutions.

For a radial solution centered at the origin, we set
\[
 \mathcal U(t)=e^{\alpha t}u(e^{t}),\quad 
 \mathcal V(t)=e^{\beta t}v(e^{t}),\quad  t\in\R.
\]
Under \eqref{intro:dilation} with $a=0$, the profiles shift by $\ln\lam$
in $t$. Proposition \ref{simp:main} establishes strict log-concavity,
\[
 (\ln\mathcal U)''(t)<0,\quad 
 (\ln\mathcal V)''(t)<0\quad \text{ for }\, t\in\R.
\]
For some sequence $L_j\to+\infty$, $j\in\N$, we have
$\mathcal U(L_j)+\mathcal V(L_j)\to0$. Strict log-concavity then
implies exponential decay as $t\to+\infty$. At $-\infty$, exponential
decay follows from continuity of $u,v$ at the origin. Hence radial
solutions have finite energy by \eqref{rad:energy}.

Every bounded solution of \eqref{cont:linear} is a multiple of
$(\mathcal U',\mathcal V')$, the derivative with respect to translation in $t$.
Once $v(0)=1$ fixes the dilation, compactness (Lemma \ref{cont:proper})
and local uniqueness (Proposition \ref{cont:local}) extend the
normalized solution from $p=q$ to all of \eqref{curve}
(Proposition \ref{cont:main}).

\textbf{Step 2.} Radial symmetry and local uniqueness.

For a general solution, we do not yet know whether the total energy
is finite. We therefore set
\[
 m_q=uf,\quad  m_p=vg,\quad 
 \E(R)=\int_{B_R}(m_q+m_p)(x)\dd x.
\]
The weighted energy in \cite[(2.17)]{GNTW2026} satisfies
\[ \int_{B_R}\Big(\frac{m_q(x)}{q}+\frac{m_p(x)}{p}\Big)\dd x
\in\Big[\frac{\E(R)}{\max\{p,q\}},\frac{\E(R)}{\min\{p,q\}}\Big]. \]

We adapt the interval comparison of Guo, Hu, Peng and Yuan \cite{GHPY2026}.
On a fixed line, we consider a bounded component $(a,b)$ of $\{f>t\}$.
Although $f(a)=f(b)=t$, we may have $u(a)\ne u(b)$ because
$K_{\mu,q}^u$ in $f=K_{\mu,q}^u u^{q-1}$ may differ at $a$ and $b$.
Using \eqref{sy:L} and \eqref{sy:P}, we compare superlevel intervals
of $u$ and $P$ separately, and likewise for $v$ and $Q$.
In \eqref{sy:D}, $D$ integrates the nonnegative quantity $\Delta$.
For bounded $u,v$ with $\E(R)=o(R)$, the comparison proves radial
symmetry about a single point (Proposition \ref{sy:main}\textup{(ii)}).

Rescaling can add a nonnegative constant to each Hartree potential,
as in \eqref{plus}. Proposition \ref{sy:main}\textup{(ii)} applies to
\eqref{plus} as well. We also prove local uniqueness near $(U,V)$.
After interchanging the components if necessary, we may assume $p\leq q$.
We consider a sequence $(u_j,v_j)_{j\in\N}$ of positive solutions of \eqref{plus} with
\[
 (u_j,v_j)\to(U,V)\quad\text{ in }\, C^2_{loc}(\R^N),\quad 
 v_j(0)=1,\quad \nabla v_j(0)=0.
\]
Then $(u_j,v_j)=(U,V)$ in $\R^N$ for all sufficiently large $j$
(Proposition \ref{iso}).

\textbf{Step 3.} Rescaling and Gaussian estimates.

As in \cite{GNTW2026}, we choose the centers and scales by applying
the doubling argument of Pol\'a\v{c}ik, Quittner and Souplet \cite{PQS2007} to
\[
 M(x)=\sqrt{\frac{g(x)}{u(x)}}+\sqrt{\frac{f(x)}{v(x)}}.
\]
We first normalize the two components separately so that
$U_j(0)=V_j(0)=1$. Local convergence does not determine the
contribution of points far from the origin to the Hartree potentials.
In the limit, the two potentials in \eqref{mix} take the form
\[
 B=\beta_p+d_p K_{\mu,p}^v,\quad  A=\beta_q+d_q K_{\mu,q}^u,
\]
where $\beta_p,\beta_q,d_p,d_q$ are nonnegative, and we omit an
integral if its multiplier is zero.

To prove $d_p,d_q>0$, we need more than the leading terms in the
energy estimate. Indeed, by \eqref{curve}, we have
\[
 \Big(1-\frac{\mu}{2N}\Big)\Big(\frac{1}{p}+\frac{1}{q}\Big)-\frac{n}{N}=0.
\]
For points far apart, the sharper estimate \eqref{gauss:target}
rules out $d_p=0$ and $d_q=0$ (Proposition \ref{gauss:prop}).
We can now rescale $u$ and $v$ together as in \eqref{intro:dilation}.
By Lemma \ref{limit}, a subsequence converges to a positive solution
of \eqref{plus} with $M\leq2$. The limiting potentials may still
contain additive constants.

\textbf{Step 4.} Classification under a boundedness assumption.

For a solution of \eqref{plus} with bounded $M$, we rescale so
$M\leq2$. Step 4 in the proof of Lemma \ref{limit} then yields
$u,v\in L^\infty(\R^N)$. To apply Proposition \ref{sy:main}\textup{(ii)},
we still need $\E(R)=o(R)$. For a contradiction, we assume $(u,v)$ is nonradial.
By \eqref{gauss:size} and \eqref{powergain}, for some $\theta\in(0,1)$, we have
\[
 D(B_R)\leq C\envM(R)^\theta,\quad 
 \envM(R)=\sup_{T\geq R}\Big(\frac{R}{T}\Big)^{\gamma_0}(1+\E(T)),\quad  R\geq1.
\]
By compactness and local uniqueness, $D(B)\geq\var>0$ for each ball
in Lemma \ref{gap}. Counting disjoint balls and integrating over the
levels of $m_q+m_p$, we obtain \eqref{end:growth}. Taking the supremum
in \eqref{gauss:size} then yields
\[
 \E(R)\leq C(\ln(2+R))^{\frac{1}{1-\theta}}=o(R)
 \quad \text{ as }\, R\to+\infty.
\]
Proposition \ref{sy:main}\textup{(ii)} contradicts the assumption of
nonradiality. For radial solutions, Lemma \ref{rad:constant} implies
$\beta_p=\beta_q=0$, and Step 1 completes the classification
(Proposition \ref{bounded:class}).

\textbf{Step 5.} Classification of all positive solutions.

We first assume $p\le q$. By Lemma \ref{limit}, we can rescale any positive
solution of \eqref{maineq} to obtain a sequence
$(\widetilde u_j,\widetilde v_j)$ converging to a solution of
\eqref{plus} with $M\le2$. By Step 4, the limit is radial.
For large $j$, we choose a local maximum of $\widetilde v_j$ near
the center of the limit and normalize as in Lemma \ref{gap}.
The resulting pairs $(u_j,v_j)$ converge to $(U,V)$ and satisfy
$v_j(0)=1$ and $\nabla v_j(0)=0$. By Proposition \ref{iso}, we have
$(u_j,v_j)=(U,V)$ for all large $j$. Reversing the normalization
yields \eqref{intro:orbit}. For $p>q$, we interchange the components
and then normalize the original second component.

The present paper is organized as follows. In Section \ref{radial}, we prove Theorem \ref{thm:existence}.
Section \ref{sy:section} establishes radial symmetry under an energy
condition and local uniqueness near a radial solution.
In Section \ref{compact}, we derive the compactness and local energy
estimates used in Section \ref{sec:proof} to prove Theorem \ref{main}.
Appendix~\ref{app:technical} contains the proofs of some technical lemmas.

\medskip
\noindent\textbf{Notation.} We collect here some main notation used throughout this paper. 
 \begin{itemize}[leftmargin=1.6em,itemsep=2pt,topsep=4pt]
 \item We set $\N=\{1,2,\ldots\}$, $\N_0=\N\cup\{0\}$ and
 $w_\pm=\max\{\pm w,0\}$. We use $\ind_D$ for the indicator of $D$.

 \item We write $B_r(z)=\{x\in\R^N:|x-z|<r\}$, $B_r=B_r(0)$ and
 $\S^{N-1}=\pa B_1$. With $\d S$ denoting surface measure, we set
 \[
 \overline w(r)=\operatorname*{avg}_{\ve\in\S^{N-1}}w(r\ve)
 =\frac{1}{|\S^{N-1}|}\int_{\S^{N-1}}w(r\ve)\dd S(\ve).
 \]

 \item As in \eqref{intro:ab}, $n=N-2$, $\hmu=\mu/2$ and
 $q\alpha=p\beta=N-\hmu$. On the critical curve \eqref{curve}, $\alpha+\beta=n$.
 The subscripts $p$ and $q$ refer to the first and second equations,
 respectively, even when $p=q$.

 \item For $x\in\R^N\setminus\{0\}$, the Newtonian and Hartree kernels are
 \[
 \G(x)=\frac{1}{n|\S^{N-1}|\,|x|^n},\quad
 \K(x)=\frac{1}{|x|^\mu}.
 \]
 We take convolutions with $\G,\K,\cL$ over $\R^N$ and with
 $G,\mathscr K$ over $\R$.

 \item For a radial function $u$, we write $u(r)=u(x)$ when $|x|=r$.

 \item The positive constants $c,C$ may change from line to line.
 For $a,b>0$, we write $a\asymp b$ if $cb\leq a\leq Cb$
 and $a\sim b$ if $a/b\to1$.
\end{itemize}

\section{Existence and uniqueness of radial solutions}\label{radial}

In this section, we prove Theorem \ref{thm:existence}.

For $p=q=(2N-\mu)/n$, Le \cite{L2021} classified all positive
classical solutions of \eqref{maineq}.
\begin{prop}\label{prop:conf}
Let $p=q=(2N-\mu)/n$. Then, 
any positive classical solution of \eqref{maineq} has the form
\[
 u(x)=v(x)=A_0\lam^{n/2}w(\lam(x-a)),
\]
where  $a\in\R^N$ and $\lam>0$ are the center and scale,
respectively, as in \eqref{intro:dilation}, and
\[
 w(x)=(1+|x|^2)^{-n/2},\quad
 A_0=\Big(\frac{Nn}{K_{\mu,p}^w(0)}\Big)^{1/(2p-2)}.
\]
Conversely, each such pair solves \eqref{maineq}.
\end{prop}
\begin{proof}
By Le's classification \cite[Theorem~1.2]{L2021} and \eqref{intro:dilation},
we may take $u=C_1w$ and $v=C_2w$ with $C_1,C_2>0$.
At $x=0$, \eqref{maineq} implies
$Nn C_1=K_{\mu,p}^w(0)C_2^{2p-1}$ and $Nn C_2=K_{\mu,p}^w(0)C_1^{2p-1}$,
so $C_1=C_2=A_0$.
Conversely, the substitutions $y=x+z/|z|^2$ and $\xi=(1+|x|^2)z+x$ yield
\[
 K_{\mu,p}^w(x)=(1+|x|^2)^{-\hmu}
 \int_{\R^N}(1+|\xi|^2)^{-N+\hmu}\dd\xi
 =K_{\mu,p}^w(0)(1+|x|^2)^{-\hmu}.
\]
Since $-\Delta w=Nn(1+|x|^2)^{-(N+2)/2}$, the pair $(A_0w,A_0w)$
solves \eqref{maineq}. The full family follows from \eqref{intro:dilation}.
\end{proof}

\subsection{Decay of radial profiles}\label{ex:sec}

Fix $(p,q)$ satisfying \eqref{curve}. For the radial profiles
$\mathcal U,\mathcal V$ in Section \ref{sec:intro}, the change of
variables $r=e^t$ turns the dilation \eqref{intro:dilation} with $a=0$
into a translation by $\ln\lam$.

To write the Hartree potentials in the variable $t$, fix
$\ve\in\S^{N-1}$ and define
\be\label{rad:K}
 \mathscr K(z)=\int_{\S^{N-1}}
 (2\cosh z-2\ve\cdot\theta)^{-\hmu}\dd S(\theta).
\ee
By rotational symmetry, $\mathscr K$ does not depend on the choice
of $\ve$. The kernel is even and positive, and
\[
 \mathscr K(z)\sim|\S^{N-1}|e^{-\hmu|z|}
 \quad\text{as }|z|\to\infty.
\]
Near $z=0$, we have
\[
 2\cosh z-2\ve\cdot\theta\asymp z^2+|\ve-\theta|^2.
\]
Since $\mu<N$, the singularity is integrable in $(z,\theta)$.
Hence $\mathscr K\in L^1(\R)$.

Since $p\beta=N-\hmu$, the substitution $y=e^s\theta$ yields
\[
 K_{\mu,p}^v(e^t\ve)
 =e^{-\hmu t}\int_\R\mathscr K(t-s)\mathcal V(s)^p\dd s
 =e^{-\hmu t}(\mathscr K*\mathcal V^p)(t).
\]
By Tonelli's theorem, the energy can be written as
\be\label{rad:energy}
 \iint_{\R^N\times\R^N}\frac{v(x)^pv(y)^p}{|x-y|^\mu}\dd y\dd x
 =|\S^{N-1}|\int_\R(\mathscr K*\mathcal V^p)(t)\mathcal V(t)^p\dd t.
\ee

For $m=p,q$, define
\[
 A_m(w)=(\mathscr K*w^m)w^{m-1}.
\]
Using $\alpha+\beta=n$, we can write the radial equations as
\be\label{rad:ode}
-\mathcal U''+(\alpha-\beta)\mathcal U'+\alpha\beta\mathcal U=A_p(\mathcal V),\quad
-\mathcal V''+(\beta-\alpha)\mathcal V'+\alpha\beta\mathcal V=A_q(\mathcal U).
\ee

The Green functions for the first and second equations in
\eqref{rad:ode} are $G(z)$ and $G(-z)$, respectively, where
\[
 G(z)=\frac1n\min\{e^{\alpha z},e^{-\beta z}\}.
\] 
Define $TF=G*F$ and $T^*F=G(-\cdot)*F$. In particular, 
\be\label{ex:green}
(TF)(t)=\frac{1}{n}\Big(e^{-\beta t}\int_{-\infty}^t e^{\beta s}F(s)\dd s+e^{\alpha t}\int_t^{+\infty}e^{-\alpha s}F(s)\dd s\Big).
\ee

For bounded positive profiles, \eqref{rad:ode} is equivalent to
\be\label{ex:int}
 \mathcal U=T\mathsf{g},\quad \mathcal V=T^*\mathsf{f},\quad
 \mathsf{g}=A_p(\mathcal V),\quad \mathsf{f}=A_q(\mathcal U).
\ee
Indeed, the homogeneous equations have no nonzero bounded solutions on $\R$.

We first show that the following estimates are sufficient for
$(u,v)$ to extend across the origin.
\begin{lem}\label{ex:ends}
Let $(\mathcal U,\mathcal V)$ be a bounded positive solution of \eqref{ex:int} satisfying
\[
\mathcal U(t)=O(e^{\alpha t})\quad \text{ and }\quad \mathcal V(t)=O(e^{\beta t})\quad \text{ as }\, t\to-\infty.
\]
Then $(u,v)$ extends to a positive radial classical solution of
\eqref{maineq} on $\R^N$.
\end{lem}

\begin{proof}
By \eqref{intro:ab} and the assumptions on $\mathcal U,\mathcal V$,
we have
\[
 u(y)+v(y)=O(1)\quad (|y|\to0),\quad
 u(y)^q+v(y)^p=O(|y|^{-N+\hmu})\quad (|y|\to\infty).
\]
The Hartree potentials are continuous at zero. Indeed, on $B_1$,
we use the continuity of translations of $|y|^{-\mu}$ in
$L^1_{loc}(\R^N)$. On $\R^N\setminus B_1$, we apply dominated
convergence using the decay at infinity.
Thus $g=-\Delta u$ and $f=-\Delta v$ are bounded near zero.

Integrating the radial equation for $u$, we obtain
\[
 u'(r)=-r^{1-N}\int_0^r s^{N-1}g(s)\dd s=O(r).
\]
The integration constant is zero because $u$ is bounded near zero.
The same calculation applies to $v$. Hence $u$ and $v$ extend
continuously to zero. Since $u',v'<0$, we have $u(0),v(0)>0$.
It follows that $g$ and $f$ are also continuous at zero.

Using the radial equations once more, we obtain
\[
 \lim_{r\downarrow0}\frac{u'(r)}r
 =\lim_{r\downarrow0}u''(r)=-\frac{g(0)}N,\quad 
 \lim_{r\downarrow0}\frac{v'(r)}r
 =\lim_{r\downarrow0}v''(r)=-\frac{f(0)}N.
\]
Therefore, $u,v\in C^2(\R^N)$, with
\[
 D^2u(0)=-\frac{g(0)}N\mathrm{Id},\quad
 D^2v(0)=-\frac{f(0)}N\mathrm{Id}.
\]
\end{proof}

We now linearize \eqref{ex:int}.
\[
 \mathsf{P}z=\frac{T(\mathsf{g}z)}{\mathcal U},\quad
 \mathsf{Q}z=\frac{T^*(\mathsf{f}z)}{\mathcal V}.
\]
For $(m,w)=(p,\mathcal V)$ or $(q,\mathcal U)$, set
\[
 R_{m,w}z=(m-1)z+m\frac{\mathscr K*(w^mz)}{\mathscr K*w^m}.
\]
The second subscript distinguishes the two operators even when $p=q$.
For bounded $z$,
\[
 \pa_\var A_m(w+\var wz)|_{\var=0}=A_m(w)R_{m,w}z.
\]
For bounded $\xi,\eta$, the pair $(\mathcal U\xi,\mathcal V\eta)$
solves the linearization of \eqref{ex:int} if and only if
\be\label{simp:rel}
\xi=\mathsf{P}R_{p,\mathcal V}\eta\quad \text{ and }\quad \eta=\mathsf{Q}R_{q,\mathcal U}\xi.
\ee

By \eqref{ex:int}, for any $t\in\R$,
\[
 \dd\pi_t(s)=\frac{G(t-s)\mathsf g(s)}{\mathcal U(t)}\dd s
\]
is a probability measure on $\R$.\[
 (\mathsf P F)(t)=\int_\R F(s)\dd\pi_t(s).
\]
For $F\in L^1(\R,\dd\pi_t)$, we have the formula for $(\mathsf P F)'(t)$
\be\label{simp:cov}
 (\mathsf{P}F)'(t)=n\int_t^{+\infty}
       (F(s)-(\mathsf{P}F)(t))\dd\pi_t(s).
\ee
Here we use, for $s\ne t$,
$\pa_t\ln G(t-s)=-\beta+n\ind_{\{s>t\}}$.
For $\mathsf Q$, the same calculation uses the probability density
$G(s-t)\mathsf f(s)/\mathcal V(t)$ and interchanges $\alpha$
and $\beta$.

For a positive radial solution of \eqref{maineq}, regularity at the
origin implies
\[
\mathcal U(t)\sim u(0)e^{\alpha t}\quad \text{ and }\quad
\mathcal V(t)\sim v(0)e^{\beta t}\quad \text{ as }\, t\to-\infty.
\]
To study the decay as $t\to+\infty$, we first prove that the profiles
are strictly log-concave.
\begin{prop}\label{simp:main}
Let $(u,v)$ be a positive radial classical solution of \eqref{maineq}
centered at the origin. Then there exist $c,C>0$ such that
\[
\mathcal U(t)+\mathcal V(t)\leq Ce^{-c|t|},\quad \forall\, t\in\R.
\]
In particular, the two Hartree energies are finite and $(u,v)\in L^{N/\alpha}(\R^N)\times L^{N/\beta}(\R^N)$. Moreover, the profiles $\mathcal U$ and $\mathcal V$ are strictly log-concave, with
\[
(\ln\mathcal U)''(t)<0\quad \text{ and }\quad (\ln\mathcal V)''(t)<0,\quad \forall\, t\in\R.
\]

Suppose $(\xi,\eta)$ solves the  linearized system \eqref{simp:rel} and satisfies $|\xi(t)|+|\eta(t)|\leq C(1+|t|)^k$ for some $k\geq 0$. Then $(\mathcal U\xi,\mathcal V\eta)$ is a constant multiple of $(\mathcal U',\mathcal V')$.
\end{prop}

To prove Proposition \ref{simp:main}, we first establish several
lemmas on the kernel and the linearized system.
\begin{lem}\label{simp:kernel}
Let $\mu\in(0,N)$. Then $\mathscr K'(z)<0$, $\forall\,z>0$, and
\[
\int_0^{+\infty}z e^{cz}|\mathscr K'(z)|\dd z<+\infty,\quad \forall\, c\in[0,\hmu).
\]
If $\mu\in(0,n]$, then $\mathscr K$ is also log-concave on $\R$.
\end{lem}
\begin{proof}
The proof can be found in Appendix \ref{app:technical}.
\end{proof}

Integrating \eqref{maineq} in the radial variable, we have
$u'(r),v'(r)<0$ for $r>0$. For $|x|=r$, substitute
$g=K_{\mu,p}^v v^{p-1}$ into \eqref{intro:int}. Restricting the two
integrals to $B_r$ and using the monotonicity of $v$, we obtain
\[
 u(r)\ge c r^{-n-\mu}|B_r|^2v(r)^{2p-1}
 =c' r^{N+2-\mu}v(r)^{2p-1}.
\]
The same argument applies to $v$. Since
\[
 \alpha+N+2-\mu=(2p-1)\beta,\quad
 \beta+N+2-\mu=(2q-1)\alpha,
\]
the change of variables $r=e^t$ leads to
\be\label{simp:powers}
 \mathcal U(t)\ge c\mathcal V(t)^{2p-1},\quad
 \mathcal V(t)\ge c\mathcal U(t)^{2q-1}.
\ee

Since $(2p-1)(2q-1)>1$, combining the two inequalities in
\eqref{simp:powers} yields
\[
 \mathcal U(t)+\mathcal V(t)\le C,
 \quad  \forall\, t\in\R.
\]
where the  constant $C>0$ can be chosen uniformly for $(p,q)$ in any
compact subset of \eqref{curve}. Hence \eqref{ex:int} applies.

By \eqref{ex:green}, $\mathcal U'/\mathcal U$ is a weighted
average of $-\beta$ and $\alpha$ with positive weights.
 Thus, with
$\mathfrak a=\mathcal U'/\mathcal U$ and
$\mathfrak b=\mathcal V'/\mathcal V$, we have
\be\label{simp:slopes}
 \mathfrak a(t)\in(-\beta,\alpha),\quad
 \mathfrak b(t)\in(-\alpha,\beta).
\ee

For $(w,m)=(\mathcal U,q)$ or $(\mathcal V,p)$,
\eqref{simp:slopes} implies
\[
 |(w^m)'|\le mn w^m,\quad
 |(\mathscr K*w^m)'|\le mn(\mathscr K*w^m).
\]
It follows that the logarithmic derivatives of $\mathsf g$
and $\mathsf f$ are bounded. In particular, for $s\in[t-1,t+1]$,
\[
 \mathsf g(s)\ge c\mathsf g(t),\quad
 \mathsf f(s)\ge c\mathsf f(t).
\]
Restricting the integrals in \eqref{ex:int} to $[t-1,t+1]$,
we obtain
\[
 \mathcal U(t)\ge c\mathsf g(t),\quad
 \mathcal V(t)\ge c\mathsf f(t).
\]
Then, \eqref{rad:ode} and \eqref{simp:slopes} imply
\be\label{simp:slopebound}
 |\mathfrak a'(t)|+|\mathfrak b'(t)|\le C,
 \quad \forall\, t\in\R.
\ee

  To rule out positive constant limits of translates of
$(\mathcal U,\mathcal V)$, we integrate \eqref{rad:ode} on 
$(-\infty,t)$.

For $(w,m)=(\mathcal U,q)$ or $(\mathcal V,p)$, we set
\[
J_m[w](t)=\int_t^{+\infty}\int_{-\infty}^t\mathscr K'(s-r)w(s)^m w(r)^m\dd s\dd r.
\]
For fixed $z=r-s>0$, we have $s\in(t-z,t)$. Since $\mathscr K$ is even and $\mathscr K'(z)<0$ for $z>0$,
Lemma \ref{simp:kernel} implies
\[
 0<J_m[w](t)\le\|w\|_{L^\infty(\R)}^{2m}\int_0^\infty z|\mathscr K'(z)|\dd z<\infty.
\]
We now show that
\be\label{simp:flux}
\int_{-\infty}^t (\mathscr K*w^m)'(s)w(s)^m\dd s=J_m[w](t).
\ee
For $\var>0$, set
\[
 \mathscr K_\var(z)=\mathscr K(\max\{|z|,\var\}).
\]
Since $\mathscr K_\var'$ is odd, we have
\[
 \iint_{(-\infty,t)^2}
 \mathscr K_\var'(s-r)w(s)^mw(r)^m\dd s\dd r=0.
\]
Thus only the region $(s,r)\in(-\infty,t)\times(t,+\infty)$ contributes to
\[
 \int_{-\infty}^t
 (\mathscr K_\var*w^m)'(s)w(s)^m\dd s.
\]
As $\var\downarrow0$, the integral over $(-\infty,t)\times(t,+\infty)$ increases to
$J_m[w](t)$ by monotone convergence.

\[
 \|\mathscr K_\var-\mathscr K\|_{L^1(\R)}\to0.
\]
Since $(w^m)'$ is bounded, we have
\[
 \mathscr K_\var*(w^m)'\to\mathscr K*(w^m)'
 \quad\text{ uniformly on }\, \R.
\]
Together with $w^m\in L^1((-\infty,t))$, this proves
\eqref{simp:flux}.

Integration by parts and \eqref{simp:flux} yield
\[
 \int_{-\infty}^t A_m(w)(s)w'(s)\dd s
 =\frac{(\mathscr K*w^m)(t)w(t)^m-J_m[w](t)}{m}.
\]
Multiply the two equations in \eqref{rad:ode} by
$\mathcal V'$ and $\mathcal U'$, respectively. Add the equations
and integrate over $(-\infty,t)$. Since the profiles and their
first derivatives tend to zero as $t\to-\infty$, we obtain
\be\label{simp:pohoz}
 \mathcal U'\mathcal V'-\alpha\beta\mathcal U\mathcal V
 +\frac{\mathcal U\mathsf f}{q}
 +\frac{\mathcal V\mathsf g}{p}
 =\frac{J_q[\mathcal U]}{q}+\frac{J_p[\mathcal V]}{p}.
\ee

By dominated convergence, any limit of translates in
$C^1_{loc}(\R)$ satisfies \eqref{ex:int} and
\eqref{simp:pohoz}.

Suppose such a limit is a positive constant pair.
Then \eqref{rad:ode} implies
\[
 \mathcal U\mathsf f=\mathcal V\mathsf g
 =\alpha\beta\mathcal U\mathcal V.
\]
For constant profiles, integration by parts yields
\[
 J_q[\mathcal U]
 =\mathcal U^{2q}\int_0^\infty z(-\mathscr K'(z))\dd z
 =\frac{\mathcal U\mathsf f}{2},\quad 
 J_p[\mathcal V]
 =\frac{\mathcal V\mathsf g}{2}.
\]
Substituting these identities into \eqref{simp:pohoz}, we find
\[
 \frac{1}{2q}+\frac{1}{2p}=1.
\]
Since $p,q>1$, the left-hand side is strictly less than $1$.


Differentiating \eqref{ex:int} with respect to the translation
parameter, we find that $(\mathfrak{a},\mathfrak{b})$ solves
\eqref{simp:rel}. The operators $\mathsf P,\mathsf Q,R_{p,\mathcal V},R_{q,\mathcal U}$
map nonnegative functions to nonnegative functions. Moreover,
\[
 \mathsf P1=\mathsf Q1=1,\quad R_{m,w}1=2m-1.
\]
If the integrals converge absolutely, Fubini's theorem implies
\be\label{simp:adj}
 \int_\R\mathcal U(t)\mathsf{f}(t)z_1(t)
       (\mathsf{P}z_2)(t)\dd t=\iint_{\R^2}\mathsf{f}(t)G(t-s)\mathsf{g}(s)
       z_1(t)z_2(s)\dd t\dd s=\int_\R\mathcal V(s)\mathsf{g}(s)z_2(s)
       (\mathsf{Q}z_1)(s)\dd s.
\ee
By the evenness of $\mathscr K$, $R_{p,\mathcal V}$ and $R_{q,\mathcal U}$ are symmetric
with respect to the weights $\mathcal V\mathsf g$ and
$\mathcal U\mathsf f$, respectively, whenever the integrals
converge absolutely.

We next compare the weighted averages $\mathsf{P}R_{p,\mathcal V}z$ and $\mathsf{Q}R_{q,\mathcal U}z$ at different points.
\begin{lem}\label{simp:order}
Let $(\mathcal U,\mathcal V)$ be a bounded positive solution of
\eqref{ex:int} on $\R$. Suppose $z$ is continuous, nonconstant and
nondecreasing, and
\[
 |z(t)|\le C(1+|t|)^k,
 \quad \forall\, t\in\R
\]
for some $C>0$ and $k\ge0$. Then
\[
(\mathsf{P}R_{p,\mathcal V}z)'(t)>0\quad \text{ and }\quad (\mathsf{Q}R_{q,\mathcal U}z)'(t)>0\quad \text{ for }\, t\in\R.
\]
\end{lem}
\begin{proof}
The proof can be found in Appendix \ref{app:technical}.
\end{proof}
By \eqref{simp:cov}, we  have
\[
|(\mathsf{P}F)'(t)|
 \le 2n(\mathsf{P}|F|)(t),\quad
|(\mathsf{Q}F)'(t)|
 \le 2n(\mathsf{Q}|F|)(t).
\]

To study the signs of $\mathfrak{a}'$ and $\mathfrak{b}'$, define
the positive weights
\[
 W_{\mathcal U}
 =\Big(1-\frac{1}{q}\Big)\mathcal U\mathsf f
   +\frac{1}{q}J_q[\mathcal U],\quad
 W_{\mathcal V}
 =\Big(1-\frac{1}{p}\Big)\mathcal V\mathsf g
   +\frac{1}{p}J_p[\mathcal V].
\]
By \eqref{simp:flux} and
$\mathsf f'=\mathsf f R_{q,\mathcal U}\mathfrak{a}$,
$\mathsf g'=\mathsf g R_{p,\mathcal V}\mathfrak{b}$, we have
\be\label{simp:weight}
 W_{\mathcal U}'=\mathcal U\mathsf f',\quad
 W_{\mathcal V}'=\mathcal V\mathsf g'.
\ee

For any $\delta\in(0,\min\{p,q,\hmu/n\})$, we have
\be\label{simp:small}
 W_{\mathcal U}(t)\le C\mathcal U(t)^\delta,\quad
 W_{\mathcal V}(t)\le C\mathcal V(t)^\delta.
\ee
To see this, take $(w,m)=(\mathcal U,q)$ or $(\mathcal V,p)$.
For $t\in(s,r)$, boundedness of $w$ and \eqref{simp:slopes} imply
\[
 w(s)^mw(r)^m\le Cw(t)^\delta e^{n\delta(r-s)}.
\]
By Lemma \ref{simp:kernel}, with $z=r-s$,
\[
 J_m[w](t)
\le Cw(t)^\delta
       \int_0^\infty z e^{n\delta z}|\mathscr K'(z)|\dd z
 \le C'w(t)^\delta.
\]
Also, $\mathscr K*w^m$ is bounded, so
\[
 wA_m(w)\le Cw^m\le C'w^\delta.
\]

We choose functions $x,y$ on $\R$ such that   $x'=|\mathfrak{a}'|$ and $y'=|\mathfrak{b}'|$.
By \eqref{simp:slopebound}, $x\pm\mathfrak{a}$ and $y\pm\mathfrak{b}$
are nondecreasing and grow at most linearly. Lemma \ref{simp:order} applies whenever one of these functions is
nonconstant. Since the operators map constants to constants,
\eqref{simp:rel} implies
\be\label{simp:defects}
D_{\mathcal U}=(\mathsf{P}R_{p,\mathcal V}y)'-|\mathfrak{a}'|\geq 0\quad \text{ and }\quad
D_{\mathcal V}=(\mathsf{Q}R_{q,\mathcal U}x)'-|\mathfrak{b}'|\geq 0.
\ee
If $\mathfrak{b}'$ changes sign, $y+\mathfrak{b}$ and
$y-\mathfrak{b}$ are nonconstant. Lemma \ref{simp:order} then
implies $D_{\mathcal U}>0$ on $\R$. Similarly, if $\mathfrak{a}'$
changes sign, then $D_{\mathcal V}>0$ on $\R$.

We aim to prove $D_{\mathcal U}=D_{\mathcal V}=0$.
Since we do not yet know whether the energies in \eqref{rad:energy}
are finite, we first integrate over $(-\infty,L)$.
\begin{lem}\label{simp:cutlemma}
For $L\in\R$, we define
\be\label{simp:cut}
I(L)=\int_{-\infty}^L(W_{\mathcal U} D_{\mathcal U}+W_{\mathcal V} D_{\mathcal V})(t)\dd t.
\ee
There exists a constant $C>0$, independent of $L$, such that
\[
 I(L)\in[0,C],\quad\forall\, L\in\R.
\]
Moreover, $I(L_j)\to 0$ whenever
$\mathcal U(L_j)+\mathcal V(L_j)\to 0$.
\end{lem}
\begin{proof} We divide the proof into the following steps.

\textbf{Step 1.} Estimates for the weighted averages.

Choose $x(L)=y(L)=0$. By \eqref{simp:slopebound},
\[
 |x(t)|+|y(t)|\le C|t-L|.
\]
We first prove
\begin{align}
 |(R_{p,\mathcal V}y)(s)|&\le C(1+|s-L|+|\ln\mathcal V(s)|),
 \label{simp:one}\\
 |(\mathsf{P}R_{p,\mathcal V}y)(t)|&\le C(1+|t-L|+|\ln\mathcal U(t)|).
 \label{simp:two}
\end{align}

The operator $R_{p,\mathcal V}/(2p-1)$ averages over $r\in\R$ with respect to
the probability measure
\[
 \frac{p-1}{2p-1}\delta_s(\dd r)
 +\frac{p}{2p-1}
 \frac{\mathscr K(s-r)\mathcal V(r)^p}
 {(\mathscr K*\mathcal V^p)(s)}\dd r.
\]
By \eqref{simp:slopes},
\[
 (\mathscr K*\mathcal V^p)(s)\ge c\mathcal V(s)^p,
\]
as we see by restricting the integral to $r\in(s-1,s+1)$.
For sufficiently small $c>0$, the decay of $\mathscr K$ at
infinity implies
\[
 \mathbb E e^{c|r-s|}\le \frac{C}{\mathcal V(s)^p}.
\]
Jensen's inequality and $|y(r)|\le C|r-L|$ now prove
\eqref{simp:one}.

For $\mathsf{P}R_{p,\mathcal V}/(2p-1)$, we first average over $s\in\R$
with density $G(t-s)\mathsf g(s)/\mathcal U(t)$ and then over
$r$ with the probability measure above. Since
\[
 \mathsf g=(\mathscr K*\mathcal V^p)\mathcal V^{p-1}
\]
and $\mathcal V,\mathsf g$ are bounded, we have
\[
 \mathbb E e^{c|r-t|}
 \le \frac{C}{\mathcal U(t)}
 \int_\R G(z)e^{c|z|}\dd z
 \Big(1+\int_\R\mathscr K(z)e^{c|z|}\dd z\Big)
 \le \frac{C'}{\mathcal U(t)}
\]
for sufficiently small $c>0$. Jensen's inequality proves
\eqref{simp:two}. Markov's inequality then implies
\be\label{simp:tail}
 \mathbb P\{|r-t|>z\}
 \le \min\Big\{1,\frac{Ce^{-cz}}{\mathcal U(t)}\Big\},
 \quad \forall\, z\ge0.
\ee
The same estimates hold with $|y|$ in place of $y$.
By \eqref{simp:cov},
\[
 |(\mathsf{P}R_{p,\mathcal V}y)'|\le 2n\mathsf{P}R_{p,\mathcal V}|y|,
\]
so the estimate in \eqref{simp:two} also holds for the derivative.
The same argument applies to $\mathsf{Q}R_{q,\mathcal U}x$.

\textbf{Step 2.} Integration by parts.

The estimates in Step 1 and \eqref{simp:small}, together with
the exponential decay at $-\infty$, justify integration by parts
in \eqref{simp:cut}. By \eqref{simp:weight},
\[
 I(L)=W_{\mathcal U}(L)(\mathsf{P}R_{p,\mathcal V}y)(L)
       +W_{\mathcal V}(L)(\mathsf{Q}R_{q,\mathcal U}x)(L)+\int_{-\infty}^L
 \Big[(x-\mathsf{P}R_{p,\mathcal V}y)\mathcal U\mathsf f'
 +(y-\mathsf{Q}R_{q,\mathcal U}x)\mathcal V\mathsf g'\Big](t)\dd t.
\]
By \eqref{simp:small} and \eqref{simp:two}, the absolute values
of the two boundary terms have sum at most
\[
 C\Big[
 \mathcal U(L)^\delta(1+|\ln\mathcal U(L)|)
 +\mathcal V(L)^\delta(1+|\ln\mathcal V(L)|)
 \Big].
\]

\textbf{Step 3.} Integrals over opposite sides of $L$.

Let $\chi=\ind_{(-\infty,L)}$. The exponential decay of $\mathsf f,\mathsf g$
at $-\infty$, the linear growth of $x,y$ and the exponential decay of
$G,\mathscr K$ at infinity justify Fubini's theorem for each term
with $\chi(t)$ or $\chi(s)$. By \eqref{simp:adj},
$\mathsf{Q}R_{q,\mathcal U}\mathfrak a=\mathfrak b$, and the symmetry of $R_{p,\mathcal V}$
with respect to $\mathcal V\mathsf g$, we have
\begin{align}
 \int_{-\infty}^L
 \Big[\mathcal U\mathsf f'\,\mathsf{P}R_{p,\mathcal V}y
 -\mathcal V\mathsf g'y\Big](t)\dd t
 =&\,\iint_{\R^2}(\chi(t)-\chi(s))
 \mathsf f'(t)G(t-s)\mathsf g(s)(R_{p,\mathcal V}y)(s)
 \dd t\dd s\notag\\
 &\,
 +p\iint_{\R^2}(\chi(t)-\chi(s))
 \mathcal V(t)^p\mathscr K(t-s)\mathcal V(s)^p
 \mathfrak b(t)y(s)\dd t\dd s.
 \label{simp:bulk}
\end{align}
The other two terms in the integral from Step 2 have the same
form after interchanging the profiles.

We translate $t$ and $s$ by $L$. The region of integration is now
\[
 \{(t,s)\in\R^2:ts<0\}.
\]
For $z=|t-s|=|t|+|s|$, \eqref{simp:one} and the boundedness of
$\mathsf g(1+|\ln\mathcal V|)$ show that the two integrands in
\eqref{simp:bulk} are bounded in absolute value by
\[
 C(1+z)e^{-\min\{\alpha,\beta\}z}
 \quad\text{ and }\quad Cz\mathscr K(z),
\]
resp.

For fixed $t-s$, the interval of integration in $s$ has length
$z$. Hence the absolute value of \eqref{simp:bulk} is at most
\[
 C\int_0^\infty
 z\Big((1+z)e^{-\min\{\alpha,\beta\}z}
       +z\mathscr K(z)\Big)\dd z<\infty.
\]
 Together with Step 2 and
the nonnegativity of $D_{\mathcal U},D_{\mathcal V}$, we obtain
\[
 I(L)\in[0,C],\quad\forall\, L\in\R.
\]

Now suppose $\mathcal U(L_j)+\mathcal V(L_j)\to0$.
By \eqref{simp:slopes}, the translated profiles
$\mathcal U(L_j+\cdot)$ and $\mathcal V(L_j+\cdot)$
converge to zero uniformly on compact intervals.
Since $s^{p-1}|\ln s|\to0$ as $s\downarrow0$, and the same holds
with $q$ in place of $p$, the integrands in the translated
version of \eqref{simp:bulk} tend to zero almost everywhere.
The integrable estimate above and dominated convergence show
that the integral terms tend to zero. The boundary terms also
tend to zero by Step 2. Thus $I(L_j)\to0$.
\end{proof}

\begin{proof}[Proof of Proposition \ref{simp:main}] We divide the proof into the following steps.

\textbf{Step 1.} Small values of the profiles.

We first prove
\[
 \liminf_{t\to+\infty}(\mathcal U(t)+\mathcal V(t))=0.
\]
Suppose the contrary. By \eqref{simp:powers}, there is a constant
$c>0$ such that
\[
 \min\{\mathcal U(t),\mathcal V(t)\}\ge c
\]
for all sufficiently large $t$.

Let $L_j\to+\infty$. By \eqref{simp:slopes} and
\eqref{simp:slopebound}, the translated profiles
\[
 (\mathcal U(L_j+\cdot),\mathcal V(L_j+\cdot))
\]
converge in $C^1_{loc}(\R)$ after passing to a subsequence.
The limiting profiles are bounded above and below by positive
constants on $\R$.

By dominated convergence in the convolution integrals, the limits
satisfy \eqref{ex:int} and \eqref{simp:pohoz}. Equation
\eqref{rad:ode} then implies convergence in $C^2_{loc}(\R)$.

By Lemma \ref{simp:cutlemma}, $I(L)$ is nondecreasing and uniformly
bounded. Thus, for any fixed $M>0$,
\[
 \int_{L_j-M}^{L_j+M}
 (W_{\mathcal U}D_{\mathcal U}
  +W_{\mathcal V}D_{\mathcal V})(t)\dd t=I(L_j+M)-I(L_j-M)\to0.
\]

Adding constants to $x,y$ does not change \eqref{simp:defects},
so we choose $x(L_j)=y(L_j)=0$ for each $j$.
By convergence in $C^2_{loc}(\R)$ and \eqref{simp:slopebound},
the translated primitives converge in $C^1_{loc}(\R)$ to the corresponding
primitives for the limiting profiles and grow at most linearly, uniformly in $j$.

To pass to the limit in \eqref{simp:defects}, we use
\eqref{simp:cov}. For fixed $t$, the integrals for
$(\mathsf{P}R_{p,\mathcal V}y)'$ are dominated by the finite measure
\[
 C_tG(t-s)(1+|r|)\dd s
  (\delta_s(\dd r)+\mathscr K(s-r)\dd r ).
\]
For $(\mathsf{Q}R_{q,\mathcal U}x)'$, we use the same estimate with $G(s-t)$
in place of $G(t-s)$.

The quantities in \eqref{simp:defects} and the weights therefore
converge pointwise. Fatou's lemma and positivity of the limiting
weights imply equality to zero almost everywhere for the two
nonnegative functions in \eqref{simp:defects}. By continuity,
\[
 D_{\mathcal U}=D_{\mathcal V}=0
 \quad\text{ on }\, [-M,M]
\]
for the limiting profiles. Since $M>0$ is arbitrary,
the equalities hold on $\R$.

By the argument following \eqref{simp:defects}, each limiting
profile has a monotone logarithmic derivative. The logarithms of
the limiting profiles are bounded on $\R$. A bounded function on
$\R$ with a monotone derivative is constant. Thus the limiting
profiles form a positive constant pair, which is impossible by
\eqref{simp:pohoz}.

\textbf{Step 2.} Strict log-concavity and decay.

By Step 1, we can choose $L_j\to+\infty$ such that
\[
 \mathcal U(L_j)+\mathcal V(L_j)\to0.
\]
For any fixed $L\in\R$, Lemma \ref{simp:cutlemma} implies
\[
 0\le I(L)\le I(L_j)\to0.
\]
 By \eqref{simp:cut} and
\eqref{simp:defects},
\[
 D_{\mathcal U}=D_{\mathcal V}=0.
\]
It follows that $\mathfrak a$ and $\mathfrak b$ are monotone.

Regularity at the origin implies
\[
 \mathfrak a(t)
 =\alpha+\frac{e^tu'(e^t)}{u(e^t)}\to\alpha,\quad 
 \mathfrak b(t)
 =\beta+\frac{e^tv'(e^t)}{v(e^t)}\to\beta\quad 
\quad\text{ as }\, t\to-\infty.
\]
By \eqref{simp:slopes}, $\mathfrak a<\alpha$ and
$\mathfrak b<\beta$ on $\R$. Thus each function is
nonconstant and nonincreasing.

Apply Lemma \ref{simp:order} to $-\mathfrak b$ and
$-\mathfrak a$ in \eqref{simp:rel}. We obtain
\[
 \mathfrak a'(t)<0,\quad \mathfrak b'(t)<0,
 \quad\forall\, t\in\R.
\]
In particular,
\[
 (\ln\mathcal U)''(t)<0,\quad
 (\ln\mathcal V)''(t)<0.
\]

Since $\mathcal U(L_j)+\mathcal V(L_j)\to0$, the profiles
have negative logarithmic derivatives for all sufficiently large
$t$. By monotonicity, there exists $c>0$ such that
$(\ln\mathcal U)'(t),(\ln\mathcal V)'(t)\le -c$ for all sufficiently
large $t$. Integrating on a half-line, we obtain exponential decay as $t\to+\infty$.

Decay as $t\to-\infty$ follows from regularity at the origin.
We conclude that, for some $c,C>0$,
\[
 \mathcal U(t)+\mathcal V(t)\le Ce^{-c|t|}
 \quad\text{for all }t\in\R.
\]
The integrability statements follow from \eqref{rad:energy},
$\mathscr K\in L^1(\R)$ and the change of variables $r=e^t$.

\textbf{Step 3.} Solutions of the linearized system.

Let $(\xi,\eta)$ solve \eqref{simp:rel} and have at most
polynomial growth. For any integer $k\ge1$, \eqref{simp:tail}
implies
\[
 \mathbb E|r-t|^k
 =k\int_0^\infty z^{k-1}
       \mathbb P\{|r-t|>z\}\dd z
 \le C_k(1+|\ln\mathcal U(t)|)^k
 \le C_k'(1+|t|)^k,
\]
where $\mathbb P$ is the probability measure for
$\mathsf{P}R_{p,\mathcal V}/(2p-1)$ used in the proof of
Lemma \ref{simp:cutlemma}, and the last inequality follows from
\eqref{simp:slopes}.

Thus $\mathsf{P}R_{p,\mathcal V}$ and $\mathsf{Q}R_{q,\mathcal U}$ map functions of
polynomial growth to functions of polynomial growth. By
\eqref{simp:cov}, the derivatives of these functions also grow at
most polynomially.

As in Step 1, choose functions $x,y$ satisfying
\[
 x'=|\xi'|,\quad y'=|\eta'|.
\]
The argument used in \eqref{simp:defects} shows that
\[
 (\mathsf{P}R_{p,\mathcal V}y)'-x'\ge0,\quad
 (\mathsf{Q}R_{q,\mathcal U}x)'-y'\ge0.
\]
By Step 2 and \eqref{simp:small}, the weights decay exponentially
as $t\to\pm\infty$. Since $x,y$ grow at most polynomially,
the boundary terms in integration by parts are zero.

We can now repeat the calculation in
Lemma \ref{simp:cutlemma} over $\R$ with $\chi\equiv1$.
The terms containing $\chi(t)-\chi(s)$ in
\eqref{simp:bulk} are zero. Hence
\[
 \int_\R \Big[W_{\mathcal U} ((\mathsf{P}R_{p,\mathcal V}y)'-x' )
 +W_{\mathcal V} ((\mathsf{Q}R_{q,\mathcal U}x)'-y' )
 \Big](t)\dd t=0.
\]

Since each term in the integrand is nonnegative and the weights are positive,
we have $(\mathsf{P}R_{p,\mathcal V}y)'=x'$ and $(\mathsf{Q}R_{q,\mathcal U}x)'=y'$ on $\R$.
The argument following \eqref{simp:defects} now shows that
neither $\xi'$ nor $\eta'$ changes sign.

If one component is constant, \eqref{simp:rel} implies
$\xi=\eta=0$, since
\[
 (2p-1)(2q-1)>1.
\]
Otherwise, Lemma \ref{simp:order} applied to the monotone
components implies
\[
 \xi'(t)\eta'(t)\ne0,
 \quad\forall\,t\in\R.
\]
By translation invariance, $(\mathfrak a,\mathfrak b)$ also solves
\eqref{simp:rel}. Therefore,
\[
 (\xi,\eta)-
 \frac{\xi'(0)}{\mathfrak a'(0)}
 (\mathfrak a,\mathfrak b)
\]
is a solution of the same system. The derivative of the first
component is zero at $t=0$. By the preceding argument,
the difference is identically zero.

We conclude that
\[
 (\xi,\eta)=
 \frac{\xi'(0)}{\mathfrak a'(0)}
 (\mathfrak a,\mathfrak b).
\]
Since
\[
 \mathfrak a=\frac{\mathcal U'}{\mathcal U},\quad
 \mathfrak b=\frac{\mathcal V'}{\mathcal V},
\]
the pair $(\mathcal U\xi,\mathcal V\eta)$ is a constant multiple
of $(\mathcal U',\mathcal V')$.
\end{proof}

\subsection{Continuation on the critical curve}

We use the decay estimates in Section \ref{ex:sec} to extend the
normalized solution in Proposition \ref{prop:conf} from $p=q$ to all
$(p,q)$ on the critical curve \eqref{curve}.

For $(W,m)=(\mathcal U,q)$ or $(\mathcal V,p)$ and $|z|\le CW$,
we have
 \begin{align}
 B_m(W)z
 &:=\partial_\var A_m(W+\var z)\big|_{\var=0}\notag\\
 &=(m-1)(\mathscr K*W^m)W^{m-2}z
   +mW^{m-1}(\mathscr K*(W^{m-1}z)).\label{cont:linop}
 \end{align}
For bounded measurable $z$, we define $B_m(W)z$ by the right-hand side
of \eqref{cont:linop}. We use the directional derivative only for $|z|\le CW$.
Since $\mathscr K$ is even, $B_m(W)$ is symmetric whenever the
integrals converge absolutely. Moreover,
\[
 B_m(W)W=(2m-1)A_m(W).
\]

The linearized system at $(\mathcal U,\mathcal V)$ is
\be\label{cont:linear}
 -\phi''+(\alpha-\beta)\phi'+\alpha\beta\phi
 =B_p(\mathcal V)\psi,\quad 
 -\psi''+(\beta-\alpha)\psi'+\alpha\beta\psi
 =B_q(\mathcal U)\phi.
\ee

We next prove uniqueness of the normalized radial solution and
describe the bounded solutions of the linearized system.
\begin{prop}\label{cont:main}
Let $p,q>1$ satisfy \eqref{curve}.
There exists a unique positive radial classical solution $(u,v)$ of
\eqref{maineq} centered at the origin with $v(0)=1$.
Every positive radial classical solution centered at the origin
has the form
\[
 (\lambda^\alpha u(\lambda x),
      \lambda^\beta v(\lambda x))
\]
for some $\lambda>0$.
For the profiles $(\mathcal U,\mathcal V)$ of any such solution,
every bounded solution $(\phi,\psi)$ of \eqref{cont:linear}
has the form
\[
 (\phi,\psi)=c(\mathcal U',\mathcal V')
\]for some  $c\in\R$.
\end{prop}

For $p\le q$, we use $\beta$ as the parameter on the critical curve
\eqref{curve}. Since $\alpha\in(0,\beta]$ and $p>1$, by
\eqref{intro:ab} we have
\be \label{cont:interval}
 \beta\in\Big[\frac{n}{2},\min\{n,N-\hmu\}\Big),\quad
 \alpha=n-\beta,\quad
 p=\frac{N-\hmu}{\beta},\quad q=\frac{N-\hmu}{\alpha}.
\ee

 We say that $F$ has rates
$(l,r)$ if
\be \label{cont:rates}
 |F(t)|\le Ce^{lt}\quad \text{ for }\, t\le0,\quad
 |F(t)|\le Ce^{-rt}\quad \text{ for }\, t\ge0.
\ee

Suppose $F$ satisfies \eqref{cont:rates}, with $l>-\beta$ and
$r>-\alpha$. Direct integration in \eqref{ex:green} yields
\[
 |(TF)(t)|\le C
\left\{\begin{aligned}
    &(1+|t|\ind_{\{l=\alpha\}})e^{\min\{\alpha,l\}t}
    &&\text{ if }\, t\le0,\\
 &(1+t\ind_{\{r=\beta\}})e^{-\min\{\beta,r\}t}
    &&\text{ if }\, t\ge0. 
\end{aligned}\right.
\]
For $T^*$, we interchange $\alpha$ and $\beta$.
For $\mathscr K*F$, the same estimates hold with $\alpha$ and
$\beta$ replaced by $\hmu$, provided $l,r>0$.

When $r$ is close to $\beta$, we use
\[
 e^{-\beta t}\int_0^t e^{(\beta-r)s}\dd s
 \le te^{-\min\{\beta,r\}t},\quad \forall\, t\ge0.
\]
A similar estimate holds for $t\le0$.
By taking slightly smaller decay rates, we can absorb $1+|t|$
and obtain uniform estimates when the parameters
vary near a fixed point of the critical curve.

Suppose $W>0$ decays exponentially as $t\to\pm\infty$.
If $W$ decays at rate $x>0$ at one end, then $A_m(W)$ decays at
every positive rate below $\Phi_m(x)$ at the same end, where
\[
 \Phi_m(x)=(m-1)x+\min\{\hmu,mx\}.
\]
In particular,
\[
 \Phi_q(\alpha)=\beta+2,\quad \Phi_p(\beta)=\alpha+2.
\]

To estimate $\mathcal V$ in a fixed function space, we first show
\be \label{cont:margin}
 \Phi_q(\min\{\beta,\Phi_p(\alpha)\})>\alpha.
\ee
If $\Phi_p(\alpha)\ge\alpha$, then $\beta\ge\alpha$ implies
\[
 \Phi_q(\min\{\beta,\Phi_p(\alpha)\})
 \ge\Phi_q(\alpha)=\beta+2>\alpha.
\]
If $\Phi_p(\alpha)<\alpha$, then $(2p-1)\alpha>\alpha$ implies
\[
 \Phi_p(\alpha)=(p-1)\alpha+\hmu>\hmu.
\]
By \eqref{cont:interval},
\[
 \Phi_q(\Phi_p(\alpha))-\alpha
 =2p+\hmu(q-p)>0.
\]

Fix $\beta_*$ in the interval \eqref{cont:interval}.
By \eqref{cont:margin} and continuity, we can choose $\gamma>0$
and $\var\in(0,1/2)$ such that
\be \label{cont:strict}
 \gamma\in(0,\min\{\beta,\Phi_p(\alpha)\}),\quad
 \Phi_q(\gamma)>\alpha+4\var
\ee
for all $\beta$ sufficiently close to $\beta_*$.
When $\beta_*=n/2$, we can use the same formulas for $\beta$
on either side of $n/2$, since $\alpha,\beta>0$ and $p,q>1$
still hold in a sufficiently small neighborhood of $n/2$.

The inequalities in \eqref{cont:strict} let us improve the decay rates
of the two profiles uniformly for $\beta$ near $\beta_*$.
\begin{lem}\label{cont:bootstrap}
Let $\beta$ be near $\beta_*$ and satisfy \eqref{cont:strict}.
Suppose $(\mathcal U,\mathcal V)$ is a positive solution of
\eqref{ex:int}, and each profile decays exponentially as
$t\to\pm\infty$.
Then,  $\mathcal U$ has rates
$(\alpha,\gamma)$ and $\mathcal V$ has rates $(\beta,\alpha)$.
Moreover,
\be \label{cont:qsource}
 A_q(\mathcal U)\ \text{has rates}\ (\beta+\var,\alpha+\var).
\ee
The estimates are uniform for $\beta$ near $\beta_*$ if the initial
exponential decay estimates are uniform.
\end{lem}
\begin{proof}
Write $(a,b)$ for the desired rates of $(\mathcal U,\mathcal V)$,
so that
\[
 (a,b)=
\left\{\begin{aligned}
     &(\alpha,\beta)&& \text{ if }\,t\to-\infty,\\
& (\gamma,\alpha)&&\text{ if }\, t\to+\infty.
\end{aligned}\right.
\]
By $\Phi_p(\beta)=\alpha+2$, $\Phi_q(\alpha)=\beta+2$ and
\eqref{cont:strict}, we can choose $\vartheta>0$ uniformly for
$\beta$ near $\beta_*$ such that
\[
 \Phi_p(b)>(1+2\vartheta)a,\quad 
 \Phi_q(a)>(1+2\vartheta)b.
\]
By the assumed exponential decay, we can choose $\delta\in(0,1)$
small enough so that the initial rates are $(\delta a,\delta b)$.
Since $\Phi_m$ is concave and $\Phi_m(0)=0$,
\[
 \Phi_m(\delta x)\ge\delta\Phi_m(x).
\]
Hence
\[
 \Phi_p(\delta b)>(1+2\vartheta)\delta a,\quad 
 \Phi_q(\delta a)>(1+2\vartheta)\delta b.
\]
Thus $A_p(\mathcal V)$ and $A_q(\mathcal U)$ have rates
$(1+3\vartheta/2)\delta a$ and $(1+3\vartheta/2)\delta b$, respectively.
Set $\delta'=\min\{1,(1+\vartheta)\delta\}$. At the end under consideration,
the Green kernels for $T$ and $T^*$ decay at rates at least $a$ and $b$,
respectively. For $d\in\{a,b\}$, we have
\[
 \int_0^{|t|} e^{-d(|t|-s)}e^{-(1+3\vartheta/2)\delta d s}\dd s
 \le \frac{2}{\vartheta\delta d}e^{-\delta'd|t|}.
\]
Hence \eqref{ex:green} and the corresponding formula for $T^*$ yield
the rates $(\delta'a,\delta'b)$ even when the two exponents coincide.
After finitely many steps, we reach $\delta=1$ and obtain
\[
 \mathcal U:\ (\alpha,\gamma),\quad 
 \mathcal V:\ (\beta,\alpha).
\]

Finally, the rates $(\alpha,\gamma)$ for $\mathcal U$,
together with $\Phi_q(\alpha)=\beta+2$ and
\eqref{cont:strict}, imply that $A_q(\mathcal U)$ has rates
$(\beta+\var,\alpha+\var)$.
\end{proof}

To study the decay of $\mathcal V$ as $t\to\pm\infty$, we work in
$\mathcal X=C([-\infty,+\infty])$ with the supremum norm. Set
\[
 \rho_\beta(t)=\frac{e^{\beta t}}{1+e^{nt}},\quad 
 \widehat T_\beta F=\rho_\beta^{-1}T^*F.
\]
By \eqref{ex:green},
\be \label{cont:P}
 n(\widehat T_\beta F)(t)
 =(1+e^{-nt})\int_{-\infty}^t e^{\alpha s}F(s)\dd s+(1+e^{nt})\int_t^\infty e^{-\beta s}F(s)\dd s.
\ee
If $F$ has the rates in \eqref{cont:qsource}, then
\be \label{cont:endvalues}
 n(\widehat T_\beta F)(-\infty)
 =\int_\R e^{-\beta s}F(s)\dd s,\quad 
 n(\widehat T_\beta F)(+\infty)
 =\int_\R e^{\alpha s}F(s)\dd s.
\ee
For $F=A_q(\mathcal U)$, the two integrals are positive.
Thus
\[
 w=\widehat T_\beta F
   =\frac{\mathcal V}{\rho_\beta}
   =(1+e^{nt})v(e^t)
\]
is positive on $[-\infty,+\infty]$. In particular,
\be \label{cont:comparable}
 \mathcal V(t)\in[c\rho_\beta(t),C\rho_\beta(t)],
 \quad  w(-\infty)=v(0).
\ee

To study the dependence of $\widehat T_\beta$ on $\beta$ near
$\beta_*$, we use a fixed space $\mathcal Y$ of continuous functions
on $\R$ with finite norm
\[
 \|F\|_{\mathcal Y}
 =\sup_{t\le0}e^{-(\beta_*+\frac{\var}{2})t}|F(t)|
 +\sup_{t\ge0}e^{(n-\beta_*+\frac{\var}{2})t}|F(t)|.
\]
For $\beta\in(\beta_*-\var/4,\beta_*+\var/4)$, the decay rates in this norm exceed
$\beta$ and $\alpha$, respectively, by at least $\var/4$.
For $\|F\|_{\mathcal Y}\le1$, formula \eqref{cont:P} implies
\[
 |(\widehat T_\beta F)(t)
   -(\widehat T_\beta F)(\pm\infty)|
 \le Ce^{-\var|t|/4},\quad  \pm t\ge0,
\]
where the limits at $\pm\infty$ are given by \eqref{cont:endvalues}.
The same formula yields uniform estimates for the derivatives in $t$
on compact intervals. By the Arzel\`a--Ascoli theorem,
$\widehat T_\beta\colon\mathcal Y\to\mathcal X$ is compact.

Since $\alpha=n-\beta$, differentiation of \eqref{cont:P} with
respect to $\beta$ yields
\[
 \pa_\beta^j(\widehat T_\beta F)
 =\widehat T_\beta(s\mapsto(-s)^jF(s)),\quad  j=1,2,
\]
where the right-hand side is evaluated using \eqref{cont:P}.
The inequality
\[
 1+s^2\le C_{\var}e^{\var|s|/8}
\]
and the decay in the $\mathcal Y$ norm imply
\[
 \|\pa_\beta^j\widehat T_\beta F\|_{\mathcal X}
 \le C\|F\|_{\mathcal Y},\quad  j=1,2.
\]
Hence $\widehat T_\beta$ depends $C^1$ on $\beta$ in operator norm.

We next use Lemma \ref{cont:bootstrap} to study convergence of the
normalized profiles as $\beta$ varies.
\begin{lem}\label{cont:proper}
Let $\beta_j\to\beta_*$ in the interval \eqref{cont:interval}, and
let $\alpha_j,p_j,q_j$ be the corresponding parameters.
For each $j\in\N$, let $(u_j,v_j)$ be a positive radial solution of
\eqref{maineq} with exponents $p_j,q_j$, centered at the origin
and normalized by $v_j(0)=1$.
Then, after passing to a subsequence,
\[
 \frac{\mathcal V_j}{\rho_{\beta_j}}
 \to 
 \frac{\mathcal V}{\rho_{\beta_*}}
 \quad\text{ in }\,\mathcal X,
\]
where $(\mathcal U,\mathcal V)$ are the profiles of a positive radial
solution $(u,v)$ of \eqref{maineq} at $\beta_*$, with $v(0)=1$.
\end{lem}

\begin{proof}
\textbf{Step 1.} Local convergence.

In \eqref{intro:dilation}, take $a=0$ and
$\lam_j=\min\{1,u_j(0)^{-1/\alpha_j}\}$. The rescaled pair
$(\widehat u_j,\widehat v_j)$ satisfies
\[
 \max\{\widehat u_j(0),\widehat v_j(0)\}=1.
\]
By radial monotonicity and \eqref{simp:powers},
\[
 \widehat u_j(r)\le\min\{1,Cr^{-\alpha_j}\},\quad 
 \widehat v_j(r)\le\min\{1,Cr^{-\beta_j}\}.
\]
For $|x|\le R$ and $|y|>2R+1$, we have
\[
 \frac{\widehat u_j(y)^{q_j}+\widehat v_j(y)^{p_j}}
      {|x-y|^\mu}
 \le C|y|^{-\mu-(N-\hmu)}
 =C|y|^{-N-\hmu}.
\]
On $B_{2R+1}$, the kernel $|x-y|^{-\mu}$ is locally integrable.
Splitting the integrals over $B_{2R+1}$ and
$\R^N\setminus B_{2R+1}$, we obtain uniform estimates for the
Hartree potentials on $B_R$.

Integrating the radial equations in \eqref{maineq} yields
\[
 |\widehat u_j'(r)|+|\widehat v_j'(r)|\le C_Rr,
 \quad  r\in[0,R].
\]
After passing to a subsequence, the rescaled pair converges locally
uniformly. The estimates above also imply local uniform convergence
of the Hartree potentials. As in Lemma \ref{ex:ends}, the limit is
a classical solution of \eqref{maineq} at $\beta_*$.

At least one component of the limit equals $1$ at the origin.
By the equations and the strong minimum principle, each component
is positive. In particular,
\[
 \lam_j^{\beta_j}=\widehat v_j(0)
\]
converges to a positive number. Undoing the dilation
\eqref{intro:dilation}, we obtain local uniform convergence of
$(u_j,v_j)$ to a positive solution $(u,v)$ with $v(0)=1$.

\textbf{Step 2.} Uniform exponential decay.

Radial monotonicity and local convergence yield
\[
 \mathcal U_j(t)\le Ce^{\alpha_jt},\quad 
 \mathcal V_j(t)\le Ce^{\beta_jt},\quad  t\le0.
\]
By Proposition \ref{simp:main}, the limiting profile $\mathcal U$
decays at $+\infty$. Choose $t_1<t_2$ such that
$\mathcal U(t_2)<\mathcal U(t_1)$.
Strict log-concavity and local convergence imply that, for all
large $j$ and $t>t_2$,
\[
 \frac{\ln\mathcal U_j(t)-\ln\mathcal U_j(t_2)}{t-t_2}
 \le
 \frac{\ln\mathcal U_j(t_2)-\ln\mathcal U_j(t_1)}{t_2-t_1}
 \le -c<0.
\]
The same argument applies to $\mathcal V_j$.
Thus the two profiles decay exponentially at $+\infty$, with
constants and rates independent of $j$.

Discarding finitely many indices, we obtain from Lemma \ref{cont:bootstrap} that $A_{q_j}(\mathcal U_j)$ has rates
$(\beta_j+\var,\alpha_j+\var)$ uniformly in $j$.
Since $\beta_j\to\beta_*$, the definition of $\mathcal Y$ implies
\[
 \|A_{q_j}(\mathcal U_j)\|_{\mathcal Y}\le C.
\]

\textbf{Step 3.} Convergence in $\mathcal X$.

The operators $\widehat T_{\beta_j}$ converge to
$\widehat T_{\beta_*}$ in operator norm from $\mathcal Y$ to
$\mathcal X$. Since $\widehat T_{\beta_*}$ is compact and
\[
 w_j=\widehat T_{\beta_j}A_{q_j}(\mathcal U_j),
\]
a subsequence of $w_j$ converges in $\mathcal X$.
Local convergence from Step 1 and $\beta_j\to\beta_*$ show that
the limit is $\mathcal V/\rho_{\beta_*}$.
\end{proof}

For the continuation argument and the study of spherical averages,
we need a version of Proposition \ref{simp:main} under a weighted
integral condition instead of a growth assumption.
\begin{lem}\label{cont:bounded}
Let $(\mathcal U,\mathcal V)$ be the profiles of a positive radial
classical solution of \eqref{maineq} centered at the origin.
Suppose $(\xi,\eta)$ is a continuous solution of \eqref{simp:rel}
and
\[
 \int_\R (\mathcal U\mathsf{f}|\xi|
             +\mathcal V\mathsf{g}|\eta|)(t)\dd t<\infty.
\]
Then $\xi$ and $\eta$ are bounded on $\R$. Moreover, for some
$c\in\R$,
\[
 (\mathcal U\xi,\mathcal V\eta)
 =c(\mathcal U',\mathcal V').
\]
\end{lem}

\begin{proof}
By symmetry, we may assume $p\le q$.
Using \eqref{simp:rel} and \eqref{simp:adj}, we obtain
\[
 \eta=\mathcal B\eta,\quad 
 \mathcal B=\mathsf Q R_{q,\mathcal U}\mathsf P R_{p,\mathcal V},\quad 
 \mathcal B^*=R_{p,\mathcal V}\mathsf Q R_{q,\mathcal U}\mathsf P,
\]
where $\mathcal B^*$ is the adjoint with respect to
$\mathcal V(t)\mathsf g(t)\dd t$.
The four operators $\mathsf P,\mathsf Q,R_{p,\mathcal V},R_{q,\mathcal U}$ are positive and
bounded on $L^\infty(\R)$. Write $\dd\nu=\mathcal V\mathsf g\,\dd t$.
For nonnegative inputs, Tonelli's theorem gives \eqref{simp:adj} and the
symmetry identities for $R_{p,\mathcal V}$ and $R_{q,\mathcal U}$ even for infinite integrals.
Since $\mathcal B1=\mathcal B^*1=(2p-1)(2q-1)$, we obtain
\[
 \int_\R \mathcal B h\,\dd\nu=\int_\R\mathcal B^*h\,\dd\nu
 =(2p-1)(2q-1)\int_\R h\,\dd\nu\quad(h\ge0).
\]
Thus both operators are bounded on $L^1(\nu)$, and the adjoint identity
holds in the $L^1(\nu)$--$L^\infty(\nu)$ pairing by absolute convergence.

For $z\ge0$, \eqref{cont:comparable} and \eqref{cont:P} imply
\[
 (\mathsf Qz)(t)
 =\frac{[T^*(A_q(\mathcal U)z)](t)}{\mathcal V(t)}
 \le C\int_\R
 (e^{-\beta s}+e^{\alpha s})A_q(\mathcal U)(s)z(s)\dd s.
\]
By \eqref{cont:qsource}, the weight on the right is integrable on
$\R$.

Set $\chi_R=\ind_{\{|t|>R\}}$. As $R\to\infty$,
$R_{q,\mathcal U}\mathsf P R_{p,\mathcal V}\chi_R$ and $R_{q,\mathcal U}\mathsf P\chi_R$ tend to zero
pointwise and remain uniformly bounded.
The estimate for $\mathsf Q$ and dominated convergence therefore yield
\[
 \|\mathcal B\chi_R\|_{L^\infty(\R)}
 +\|\mathcal B^*\chi_R\|_{L^\infty(\R)}
 \to0
 \quad \text{as }R\to\infty.
\]

By positivity and duality, the operator
$z\mapsto\chi_R\mathcal B(\chi_Rz)$ has norm less than one
on each of the spaces
\[
 L^\infty(\R),\quad 
 L^1(\R,\mathcal V(t)\mathsf g(t)\dd t)
\]
for sufficiently large $R$.

Since $\chi_R^2=\chi_R$ and $\eta=\mathcal B\eta$,
\[
 \chi_R\eta-\chi_R\mathcal B(\chi_R\eta)
 =\chi_R\mathcal B((1-\chi_R)\eta).
\]
The right-hand side is bounded because $\eta$ is continuous on
$[-R,R]$. Moreover, Proposition \ref{simp:main} implies
\[
 \int_\R\mathcal V(t)\mathsf g(t)\dd t<\infty.
\]
The Neumann series converges in each norm, and uniqueness in
$L^1(\R,\mathcal V(t)\mathsf g(t)\dd t)$ implies that
$\chi_R\eta$ is bounded. Since $\eta$ is continuous on $[-R,R]$,
we conclude that $\eta\in L^\infty(\R)$.

By \eqref{simp:rel}, $\xi$ is also bounded.
The conclusion now follows from Proposition \ref{simp:main}.
\end{proof}

To prove the last assertion of Proposition \ref{cont:main}, we apply
Lemma \ref{cont:bounded} to a bounded classical solution
$(\phi,\psi)$ of \eqref{cont:linear}.

By Proposition \ref{simp:main}, the profiles decay exponentially.
Hence $\mathsf f,\mathsf g\in L^1(\R)$. By positivity and symmetry of
$B_p(\mathcal V)$,
\[
 \int_\R \mathcal V(t)|(B_p(\mathcal V)\psi)(t)|\dd t
 \le (2p-1)\int_\R \mathsf g(t)|\psi(t)|\dd t<\infty.
\]

Restricting the integral in \eqref{ex:int} to $[-1,1]$, we obtain
$\mathcal V(s)\ge cG(-s)$. Also,
\[
 \frac{G(t-s)}{\max\{e^{\alpha t},e^{-\beta t}\}}\le G(-s).
\]
For each fixed $s$, the quotient tends to zero as $t\to\pm\infty$.
Dominated convergence therefore yields
\[
(\phi-TB_p(\mathcal V)\psi)(t)
 =o(\max\{e^{\alpha t},e^{-\beta t}\})
 \quad\text{ as }\, t\to\pm\infty.
\]

By \eqref{cont:linear}, $\phi-TB_p(\mathcal V)\psi$ solves the
homogeneous equation and is a linear combination of
$e^{\alpha t}$ and $e^{-\beta t}$. The limits at $+\infty$ and
$-\infty$ show that the two constants are zero. Thus
\[
 \phi=TB_p(\mathcal V)\psi.
\]
Applying the same argument to the second equation, we obtain
\[
 \psi=T^*B_q(\mathcal U)\phi.
\]

It follows that $(\phi/\mathcal U,\psi/\mathcal V)$ solves
\eqref{simp:rel}. Since $\phi$ and $\psi$ are bounded,
\[
 \int_\R \Big(
 \mathcal U\mathsf f\Big|\frac{\phi}{\mathcal U}\Big|
 +\mathcal V\mathsf g\Big|\frac{\psi}{\mathcal V}\Big|
 \Big)(t)\dd t
 =\int_\R(\mathsf f|\phi|+\mathsf g|\psi|)(t)\dd t<\infty.
\]
Lemma \ref{cont:bounded} now implies
\[
 (\phi,\psi)=c(\mathcal U',\mathcal V')
 \quad\text{ for some }\,c\in\R.
\]

To continue the normalized solution in $\beta$, we return to the equation
for $w=\mathcal V/\rho_\beta$. For $w\in\mathcal X$ with
$\min_{[-\infty,+\infty]}w>0$, set
\be \label{cont:map}
 \mathcal V=\rho_\beta w,\quad 
 \mathcal U=TA_p(\mathcal V),\quad 
 \mathcal F(\beta,w)=w-\widehat T_\beta A_q(\mathcal U),
\ee
where $\alpha,p,q$ depend on $\beta$ as in \eqref{cont:interval}.
By Proposition \ref{simp:main}, Lemma \ref{cont:bootstrap} and \eqref{cont:comparable},
a positive radial classical solution centered at the origin with $v(0)=1$ gives such a $w$ satisfying
\[
 \mathcal F(\beta,w)=0,\quad  w(-\infty)=1.
\]
Conversely, at such a zero $\mathcal V=\rho_\beta w$ has rates $(\beta,\alpha)$.
Since $\Phi_p(\beta)=\alpha+2$, \eqref{ex:green} gives
$\mathcal U(t)=O(e^{\alpha t})$ as $t\to-\infty$.
Lemma \ref{ex:ends} thus gives a radial classical solution with $v(0)=w(-\infty)=1$.

To apply the implicit function theorem, we need to show that
$\mathcal F$ is continuously differentiable. When $m\in(1,2)$, the
derivative of $s^{m-1}$ is unbounded as $s\downarrow0$.
\begin{lem}\label{cont:smooth}
Suppose $\mathcal F(\beta_*,w_*)=0$ and
$\min_{[-\infty,+\infty]}w_*>0$.
Then $\mathcal F$ is continuously Fr\'echet differentiable as a map
into $\mathcal X$ near $(\beta_*,w_*)$.
Moreover, $D_w\mathcal F$ is the identity minus a compact operator
on $\mathcal X$.
\end{lem}
\begin{proof}
The proof can be found in Appendix \ref{app:technical}.
\end{proof}

The normalization $w(-\infty)=1$ fixes the translation in \eqref{ex:int}.
\begin{prop}\label{cont:local}
Let $w_*$ be the quotient associated with a normalized solution at $\beta_*$.
For each $\beta$ sufficiently close to $\beta_*$, there exists a unique
normalized quotient $w(\beta)$ in a neighborhood of $w_*$ in $\mathcal X$.
Moreover, $w(\beta)$ is a continuously differentiable function of $\beta$.
\end{prop}

\begin{proof}
\textbf{Step 1. Kernel and range of the derivative.}

Throughout this step, evaluate the profiles at $(\beta_*,w_*)$.
Set $z_0=\mathcal V'/\rho_\beta$. Differentiating
$\mathcal V=T^*\mathsf f$ and using \eqref{cont:endvalues}, we obtain
$z_0\in\mathcal X$ with
\[
 z_0(-\infty)=\beta w(-\infty)=\beta,\quad 
 z_0(+\infty)=-\alpha w(+\infty).
\]

For $z\in\mathcal X$, set
\[
 \psi=\rho_\beta z,\quad  \phi=TB_p(\mathcal V)\psi.
\]
Then
\[
 Lz:=D_w\mathcal F(\beta,w)[z]
 =z-\rho_\beta^{-1}T^*B_q(\mathcal U)\phi.
\]
By \eqref{cont:comparable} and \eqref{cont:linop},
\[
 |\psi|\le C\|z\|_{L^\infty(\R)}\mathcal V,\quad 
 |\phi|\le C\|z\|_{L^\infty(\R)}\mathcal U.
\]
If $Lz=0$, then $(\phi/\mathcal U,\psi/\mathcal V)$ is a bounded
solution of \eqref{simp:rel}. By Proposition \ref{simp:main} and
translation invariance,
\[
 \ker L=\R z_0.
\]
Lemma \ref{cont:smooth} shows that $L$ is the identity minus a
compact operator. Hence the Fredholm alternative implies that
$\operatorname{Ran}L$ is closed and has codimension one.

To describe the range, define
\[
 \ell(z)=\int_\R\mathsf g'(t)\rho_{\beta_*}(t)z(t)\dd t.
\]
The estimates $|\mathsf g'|\le C\mathsf g$ and
$|\mathsf f'|\le C\mathsf f$ show that $\ell$ is continuous and
justify the following integrals. By the symmetry of $B_p(\mathcal V)$
and $B_q(\mathcal U)$, together with
$T\mathsf g'=\mathcal U'$ and $T^*\mathsf f'=\mathcal V'$, we have
\begin{align*}
 \int_\R\mathsf g'(t)(T^*B_q(\mathcal U)\phi)(t)\dd t=&\,\int_\R\mathcal U'(t)(B_q(\mathcal U)\phi)(t)\dd t=\int_\R\mathsf f'(t)(TB_p(\mathcal V)\psi)(t)\dd t\\
=&\,\int_\R\mathcal V'(t)(B_p(\mathcal V)\psi)(t)\dd t=\int_\R\mathsf g'(t)\psi(t)\dd t.
\end{align*}
Therefore,
\[
 \operatorname{Ran}L\subset\ker\ell.
\]
Since $\mathsf g>0$ and $\mathsf g(t)\to0$ as $t\to\pm\infty$,
we can choose $z_1\in C_c^\infty(\R)$ such that $\ell(z_1)>0$.
Now $\ker\ell$ has codimension one, so
\[
 \operatorname{Ran}L=\ker\ell.
\]

\textbf{Step 2.} The normalized equation with an extra parameter.

Consider
\be \label{cont:aug}
 \mathcal F(\beta,w)=\tau z_1,\quad  w(-\infty)=1.
\ee
At $(\beta_*,w_*,0)$, the derivative with respect to $(w,\tau)$
is
\[
 (z,\sigma)\mapsto
(Lz-\sigma z_1,z(-\infty)).
\]
 Given $F\in\mathcal X$,
the equation $Lz-\sigma z_1=F$ implies
\[
 \sigma=-\frac{\ell(F)}{\ell(z_1)}.
\]
With this choice of $\sigma$, we have $F+\sigma z_1\in\operatorname{Ran}L$.
Thus $Lz=F+\sigma z_1$ has a solution, unique up to a multiple of $z_0$.
Since $z_0(-\infty)=\beta_*>0$, prescribing $z(-\infty)$ fixes this
multiple uniquely.

The derivative is therefore an isomorphism. By
Lemma \ref{cont:smooth} and the implicit function theorem,
\eqref{cont:aug} has a unique nearby $C^1$ family
$(w(\beta),\tau(\beta))$ for $\beta$ near $\beta_*$.
After restricting the neighborhood if necessary,
\[
 \min_{[-\infty,+\infty]}w(\beta)>0.
\]

\textbf{Step 3.} The extra parameter is zero.

For $(w(\beta),\tau(\beta))$, equations \eqref{cont:map} and
\eqref{cont:aug} imply
\[
 \mathcal U=T\mathsf g,\quad 
 \mathcal V-T^*\mathsf f=\tau\rho_\beta z_1.
\]
Since $|(T^*\mathsf f)'|\le nT^*\mathsf f$ and $z_1$ has compact
support, we have
\[
 |\mathcal V'|\le C\rho_\beta\le C'\mathcal V.
\]
Similarly, $|\mathcal U'|\le n\mathcal U$.

The decay estimates in the proof of Lemma \ref{cont:smooth} justify
integration by parts and differentiation under the integral sign.
Using $T\mathsf g'=\mathcal U'$, we obtain
\[
 \tau\int_\R\mathsf g'(t)\rho_\beta(t)z_1(t)\dd t
 =\int_\R\mathsf g'(t)
     (\mathcal V-T^*\mathsf f)(t)\dd t=-\int_\R
(A_p(\mathcal V)\mathcal V'
     +A_q(\mathcal U)\mathcal U')(t)\dd t=0.
\]
The last equality follows by differentiating the energy in
\eqref{rad:energy} under translations in $t$. In general,
\[
 2m\int_\R A_m(W)(t)W'(t)\dd t=0
\]
for $(m,W)=(p,\mathcal V)$ or $(q,\mathcal U)$.

As $\beta\to\beta_*$, $\mathcal V$ and $\mathsf g$ converge locally uniformly. Hence
\[
 \int_\R\mathsf g'(t)\rho_\beta(t)z_1(t)\dd t
 =-\int_\R\mathsf g(t)(\rho_\beta z_1)'(t)\dd t
 \to \ell(z_1)>0.
\]
It follows that $\tau(\beta)=0$ for $\beta$ near $\beta_*$.

By the estimates in the proof of Lemma \ref{cont:smooth}, we also have
\[
 \mathcal U(t)=O(e^{\alpha t}),\quad 
 \mathcal V(t)=O(e^{\beta t})
 \quad\text{ as }\,t\to-\infty.
\]
By Lemma \ref{ex:ends} and \eqref{cont:comparable}, the profiles
therefore correspond to a positive radial classical solution with
$v(0)=1$.

Any nearby normalized solution satisfies \eqref{cont:aug} with
$\tau=0$. The uniqueness in Step~2 completes the proof.
\end{proof}

\begin{proof}[Proof of Proposition \ref{cont:main}]
We first consider $p\le q$.

Fix $\beta_*$ in the interval \eqref{cont:interval}.
By Lemma \ref{cont:proper}, the set of normalized quotients at
$\beta_*$ is compact. By Proposition \ref{cont:local}, each quotient
is isolated. Hence the set is finite.

Choose disjoint neighborhoods of the normalized quotients at
$\beta_*$. By Proposition \ref{cont:local}, each neighborhood contains
exactly one normalized quotient for $\beta$ near $\beta_*$.
If additional quotients existed for a sequence $\beta\to\beta_*$,
Lemma \ref{cont:proper} would imply the existence of a subsequence converging to a
normalized quotient at $\beta_*$. This contradicts the choice of
the neighborhoods. The same compactness argument applies when there
is no normalized quotient at $\beta_*$.

Thus the number of normalized solutions is locally constant in
$\beta$. Since \eqref{cont:interval} is an interval, the number is
constant throughout the interval.

At $\beta=n/2$, we have $p=q$.
By Proposition \ref{prop:conf}, the normalization
$A_0\lam^{n/2}=1$ determines a unique solution.
Hence there exists  exactly one normalized solution for any
$\beta$ in \eqref{cont:interval}.

For any positive radial solution centered at the origin, we have by
\eqref{intro:dilation}
\[
 v_{\lam,0}(0)=\lam^\beta v(0).
\]
The unique scale for which $v_{\lam,0}(0)=1$ is
\[
 \lam=v(0)^{-1/\beta}.
\]

For $p>q$, interchange the two components and normalize the
original second component by \eqref{intro:dilation}.
The assertion about bounded solutions of \eqref{cont:linear}
follows from the linearized argument above and the same
interchange when $p>q$.
\end{proof}

\begin{proof}[Proof of Theorem~\ref{thm:existence}]
By Proposition \ref{cont:main}, there exists a unique positive radial
classical solution $(U,V)$ centered at the origin with $V(0)=1$.
\end{proof}

\section{Radial symmetry and local uniqueness}\label{sy:section}
In this section, we prove radial symmetry under two energy conditions.
We also study local uniqueness.

By Propositions~\ref{simp:main} and~\ref{cont:main} and the scaling
formulas in the appendix, all positive radial solutions of
\eqref{maineq} have the same finite energy for fixed $p,q$.

In the rescaling argument for the main theorem, the limiting
Hartree potentials may contain nonnegative constants
$\beta_p$ and $\beta_q$. We therefore consider
\be\label{plus}
	\begin{aligned}
	 u(x)&=\int_{\R^N}\G(x-y)g(y)\dd y,
	 &v(x)&=\int_{\R^N}\G(x-y)f(y)\dd y,
	\end{aligned}
	\ee
    where 	 $g(x)=B(x)v(x)^{p-1}$, and  $f(x)=A(x)u(x)^{q-1}$, with 
	 $B(x)=\beta_p+K_{\mu,p}^v(x)$, and $A(x)=\beta_q+K_{\mu,q}^u(x)$. 

	\subsection{Energy conditions for radial symmetry}
As in Section~\ref{sec:intro}, set
\[
 m_q=uf,\quad m_p=vg,\quad
 \E(R)=\int_{B_R}(m_q+m_p)(x)\dd x.
\]
The next proposition shows that finite energy implies radial
symmetry.
\begin{prop}\label{sy:main}
		Let $(u,v)$ be a positive classical solution of \eqref{plus} with finite potentials. Suppose at least one of the following conditions holds.
		\begin{enumerate}
			\item[(i)] $\displaystyle\int_{\R^N}u(x)f(x)\dd x<+\infty$;
			\item[(ii)] $u,v$ are bounded and $\E(R)=o(R)$ as $R\to+\infty$.
		\end{enumerate}
		Then $u$ and $v$ are radially symmetric about the same point $x_0\in\R^N$ and strictly decreasing in $|x-x_0|$. Moreover, \textup{(i)} implies $\beta_q=\beta_p=0$.
	\end{prop}

The interval comparison of Guo, Hu, Peng and Yuan \cite{GHPY2026}
uses $u(a)=u(b)$ for each superlevel interval $(a,b)$ of $u$.
For \eqref{plus}, however, $f(a)=f(b)$ does not imply $u(a)=u(b)$,
because $A$ may vary. To apply the same comparison,
we write the Hartree kernel as a convolution
and consider the superlevel intervals of $u$ and the inner potential
separately.

For $\ellmu=(N+\mu)/2$ and $\ve\in\S^{N-1}$, define
\[
 \cL(x)=|x|^{-\ellmu}
 \Big(\int_{\R^N}|\ve-y|^{-\ellmu}|y|^{-\ellmu}\dd y\Big)^{-\frac12},
 \quad \forall\,x\neq0.
\]
Since $\ellmu\in(N/2,N)$, the integral is finite near $0$, near $\ve$
and at infinity. By rotation invariance, the integral is independent
of $\ve$. Translation and scaling then yield
\be \label{sy:L}
 \int_{\R^N}\cL(x-y)\cL(y-z)\dd y
 =|x-z|^{N-2\ellmu}
 =\frac{1}{|x-z|^\mu},\quad \forall\, x\neq z.
\ee

Using \eqref{sy:L}, we define the inner potentials
\be \label{sy:P}
 P(x)=\int_{\R^N}\cL(x-y)u(y)^q\dd y,\quad
 Q(x)=\int_{\R^N}\cL(x-y)v(y)^p\dd y.
\ee
We first show that $P,Q\in C^1_{loc}(\R^N)$.
Near $y=x$, a smooth cutoff lets us differentiate $u^q$ and $v^p$
after a change of variables in the integrals. Away from $y=x$,
the integrals and their first derivatives converge absolutely.
Indeed, $A(0)+B(0)<\infty$ and
\[
 \cL(x-y)+|\nabla\cL(x-y)|
 \le C|y|^{-\mu},
 \quad |x|\le S,\quad S\in[1,|y|/2).
\]

By Tonelli's theorem and \eqref{sy:L}, the original potentials
can be written as
\be \label{sy:potentials}
 A(x)=\beta_q+\int_{\R^N}\cL(x-y)P(y)\dd y,\quad 
 B(x)=\beta_p+\int_{\R^N}\cL(x-y)Q(y)\dd y.
\ee
Combining \eqref{sy:P} and \eqref{sy:potentials} with \eqref{plus},
we obtain the energy identities
\begin{align}
 \int_{\R^N}(P^2+\beta_q u^q)(x)\dd x
 &=\int_{\R^N}u(x)f(x)\dd x\notag\\
 &=\iint_{\R^N\times\R^N}
     f(x)\G(x-y)g(y)\dd x\dd y\notag\\
 &=\int_{\R^N}v(x)g(x)\dd x\notag\\
 &=\int_{\R^N}(Q^2+\beta_p v^p)(x)\dd x.
 \label{sy:energy}
\end{align}
In particular, symmetry of $\cL$ and Tonelli's theorem imply
\[
 \int_{\R^N}u(x)^q(A(x)-\beta_q)\dd x
 =\int_{\R^N}P(x)^2\dd x,\quad 
 \int_{\R^N}v(x)^p(B(x)-\beta_p)\dd x
 =\int_{\R^N}Q(x)^2\dd x.
\]
As in \eqref{intro:tonelli}, the identities in \eqref{sy:energy}
remain valid when the energy is infinite.

For almost every line in $\R^N$, every positive superlevel interval
of $u,v,P,Q$ is bounded.

Fix $a>0$ and $\ve\in\S^{N-1}$, and set
\[
 T_{\ve,a}=\{z+s\ve:z\in\ve^\perp,\ |z|<a,\ s\in\R\}.
\]
For $|x|>2a$, the directions $\ve$ for which $x\in T_{\ve,a}$
form two spherical caps of angular radius at most $2a/|x|$.
Hence
\be \label{sy:cap}
 \operatorname*{avg}_{\ve\in\S^{N-1}}\ind_{T_{\ve,a}}(x)
 \le C\min\Big\{1,\Big(\frac{a}{|x|}\Big)^{N-1}\Big\},
 \quad \forall\, x\ne0.
\ee

Since $A(0)+B(0)<\infty$, equations \eqref{plus} and
\eqref{sy:potentials} imply
\[
 \int_{\R^N}\Big(
 |x|^{-\ellmu}(P(x)+Q(x))
 +|x|^{-\mu}(u(x)^q+v(x)^p)\Big)\dd x<\infty.
\]
Therefore, for $S\ge1$,
\[
 \int_{B_S}(P+Q+u^q+v^p)(x)\dd x\le CS^{\ellmu}.
\]

Applying \eqref{sy:cap} on each dyadic annulus, we obtain
\[
 \frac1S\operatorname*{avg}_{\ve\in\S^{N-1}}
 \int_{B_S\cap T_{\ve,a}}(P+Q+u^q+v^p)(x)\dd x\le
 \frac{C_a}{S}\Big(1+\sum_{j=0}^{\lfloor\log_2 S\rfloor}
 2^{j(\ellmu-N+1)}\Big)=o(1)
 \quad\text{ as }\,S\to\infty,
\]
where the last limit follows from $\ellmu<N$.

Writing $x=z+s\ve$ and applying Fatou's lemma, we find that
for almost every $(\ve,z)$ with $z\in\ve^\perp$ and $|z|<a$,
\[
 \liminf_{\substack{S\to\infty\\S\in\N}}
 \frac1S\int_{\{s\in\R:\,|z+s\ve|<S\}}
 (P+Q+u^q+v^p)(z+s\ve)\dd s=0.
\]

If any positive superlevel interval of $u,v,P$ or $Q$ were
unbounded, it would contain a ray on which
$P+Q+u^q+v^p$ is bounded below by a positive constant.
Taking $a\in\N$ proves the claim for almost every line.

We call $\ve$ admissible if, on almost every line parallel to $\ve$,
all positive superlevel intervals of $u,v,P,Q$ are bounded.
For measurability, we fix a finite atlas and choose the first
local orthonormal frame of $\ve^\perp$ defined at $\ve$.
It is enough to consider positive rational levels.
We omit exceptional directions and lines below.

For an admissible direction $\ve$, write
\[
 u_z(s)=u(z+s\ve),\quad z\in\ve^\perp,\quad s\in\R,
\]
and use the same notation for $v,P,Q$.

For $w\in\ve^\perp$ and $\tau>0$, let
$\operatorname{Comp}\{P_w>\tau\}$ denote the family of connected
components of $\{s\in\R:P_w(s)>\tau\}$.
Each component $J=(c_-,c_+)$ is bounded. By continuity,
\[
 P_w(c_-)=P_w(c_+)=\tau.
\]

For any bounded interval $I=(a,b)$, set $m_I=(a+b)/2$.
For $z,w\in\ve^\perp$ with $z\ne w$, set
\[
 \cL_{z,w}(s-s')=\cL(z-w+(s-s')\ve),\quad
 W(s)=\int_J\cL_{z,w}(s-s')\dd s'.
\]
Since $\cL$ is radial, $W$ is symmetric about $m_J$ and
$W(s)\to0$ as $|s|\to\infty$:
\[
 W(m_J+s)=W(m_J-s).
\]
Moreover, $\cL$ is strictly decreasing in the distance from the origin.
Thus, for $s>m_J$,
\[
 W'(s)=\cL_{z,w}(s-c_-)-\cL_{z,w}(s-c_+)<0.
\]

For $r>0$, set
\[
 D_r=D_r(J)=(m_J-r,m_J+r),\quad
 \omega_J(r)=-W'(m_J+r)>0.
\]
By symmetry and the decay of $W$ at infinity,
\be \label{sy:layers}
 W(s)=\int_{|s-m_J|}^{+\infty}\omega_J(r)\dd r
 =\int_0^{+\infty}\ind_{D_r}(s)\omega_J(r)\dd r,
\ee
where $W$ and $\omega_J$ depend on $\ve,z,w$ and $J$.

For $t>0$, $I\in\operatorname{Comp}\{u_z>t\}$ and $r>0$, consider
each nonempty intersection $\IB=I\cap D_r(J)$, where
$J\in\operatorname{Comp}\{P_w>\tau\}$ for some $\tau>0$.
We record the full tuple $(z,w,t,\tau,r,I,J)$.
With $z_\IB=z$ and $J_\IB=J$, the interval $\IB$ is on the line
$\{z+s\ve:s\in\R\}$, while $J_\IB$ is on
$\{w+s\ve:s\in\R\}$.

For the constant term $\beta_q$ in \eqref{plus}, we also record
the tuple $(z,t,I)$ with $\IB=I$ and $z_\IB=z$.
No interval $J$ is associated with this tuple.

Let $\mathscr I_\ve$ be the disjoint union of the interval data
for $f$ and $g$, including the data for the constant terms.
Each measure below is zero on the family associated with the
other component. We use $\IB$ and $\IC$ for the interval data in
measure integrals and for the corresponding intervals in ordinary integrals.

For any nonnegative measurable function $\Psi$ on $\mathscr I_\ve$,
define $\nu_{f,\ve}$ by
\be\label{sy:lineweights}
\begin{aligned}
 \int_{\mathscr I_\ve}\Psi(\IB)\dd\nu_{f,\ve}(\IB)
 &=
 \int_{\ve^\perp}
 \int_{\ve^\perp\setminus\{z\}}
 \int_0^\infty
 \sum_{J\in\operatorname{Comp}\{P_w>\tau\}}
 \int_0^\infty \omega_J(r)\\
 &\quad{}\times\int_0^\infty
 \sum_{\substack{I\in\operatorname{Comp}\{u_z>t\}\\
                  I\cap D_r\ne\varnothing}}
 \Psi(I\cap D_r)\dd(t^{q-1})\dd r\dd\tau\dd w\dd z,
\end{aligned}
\ee
where $\Psi(I\cap D_r)$ denotes the value of $\Psi$ at the full
tuple $(z,w,t,\tau,r,I,J)$.
Distinct tuples are counted separately, even when their intervals
coincide. 

To include the constant term $\beta_q$, define
\[
\int_{\mathscr I_\ve}\Psi(\IB)\dd\widehat\nu_{f,\ve}(\IB)=
 \int_{\mathscr I_\ve}\Psi(\IB)\dd\nu_{f,\ve}(\IB)\\
+\beta_q
 \int_{\ve^\perp}\int_0^\infty
 \sum_{I\in\operatorname{Comp}\{u_z>t\}}
 \Psi(I)\dd(t^{q-1})\dd z.
\]
In the last integral, $\Psi(I)$ refers to the tuple $(z,t,I)$.

For $(v,p,Q,\beta_p)$, we define $\nu_{g,\ve}$ and
$\widehat\nu_{g,\ve}$ in the same way.
The measures $\widehat\nu_{f,\ve}$ and $\widehat\nu_{g,\ve}$ include
the intervals for the constant terms. These intervals have no
associated $J$.

To prove measurability in \eqref{sy:lineweights}, fix an enumeration
of $\mathbb Q$ and label each component by the first rational number
in the enumeration that belongs to it. For example, two rationals
$a<b$ belong to the same component of $\{u_z>t\}$ if and only if
\[
 \inf_{s\in[a,b]\cap\mathbb Q}u_z(s)>t.
\]
For each component $I$, we have $\inf I=\inf(I\cap\mathbb Q)$ and
$\sup I=\sup(I\cap\mathbb Q)$. Thus the label of $I$, $\inf I$ and
$\sup I$ are measurable in all variables, including $\ve$.

The component labels are countable, and the densities in
\eqref{sy:lineweights} are finite for $z\ne w$.
Hence each measure is $\sigma$-finite. In product integrals,
pairs of intervals on the same line form a set of measure zero
by Fubini's theorem, since the transverse variables are integrated
with respect to Lebesgue measure.

For any nonnegative measurable function $\Phi$ on $\R^N$,
the measure $\widehat\nu_{f,\ve}$ satisfies
\be \label{sy:rep}
 \int_{\mathscr I_{\ve}}\int_{\IB}
 \Phi(z_\IB+s\ve)\dd s\dd\widehat\nu_{f,\ve}(\IB)
 =\int_{\R^N}\Phi(x)f(x)\dd x.
\ee

To verify \eqref{sy:rep}, first integrate in $t$ in
\eqref{sy:lineweights}. Since the components of $\{u_z>t\}$
are disjoint,
\[
\int_0^\infty
 \sum_{\substack{I\in\operatorname{Comp}\{u_z>t\}\\
                  I\cap D_r\ne\varnothing}}
 \ind_{I\cap D_r}(s)\dd(t^{q-1})=u_z(s)^{q-1}\ind_{D_r}(s).
\]
Next, integration in $r$ and \eqref{sy:layers} yield
\[
 \int_0^\infty \ind_{D_r}(s)\omega_J(r)\dd r=W(s).
\]

For fixed $z$ and $s$, we integrate in $\tau$ and $w$ to obtain
\[
 \int_{\ve^\perp\setminus\{z\}}\int_0^\infty
 \sum_{J\in\operatorname{Comp}\{P_w>\tau\}}
 W(s)\dd\tau\dd w=\int_{\R^N}\cL(z+s\ve-y)P(y)\dd y=A(z+s\ve)-\beta_q,
\]
where the last equality follows from \eqref{sy:potentials}.

The contribution from $\nu_{f,\ve}$ therefore has density
$u_z(s)^{q-1}(A(z+s\ve)-\beta_q)$ in the variables $(z,s)$.
The constant term in $\widehat\nu_{f,\ve}$ adds
$\beta_q u_z(s)^{q-1}$. Their sum is
\[
 u_z(s)^{q-1}A(z+s\ve)=f(z+s\ve).
\]
All integrands are nonnegative, so
Tonelli's theorem justifies the changes in the order of integration.

The same calculation with $(v,p,Q,\beta_p)$ in place of
$(u,q,P,\beta_q)$ yields
\[
 \int_{\mathscr I_{\ve}}\int_{\IB}
 \Phi(z_\IB+s\ve)\dd s\dd\widehat\nu_{g,\ve}(\IB)
 =\int_{\R^N}\Phi(x)g(x)\dd x.
\]

For the representation \eqref{sy:rep}, take $\IB=(b_-,b_+)$ from
$\widehat\nu_{f,\ve}$ and $\IC=(d_-,d_+)$ from
$\widehat\nu_{g,\ve}$ on two distinct lines.

Set
\[
 x=z_\IB+s\ve,\quad y=z_\IC+\sigma\ve,
\]
and define
\[
 k(s,\sigma)=\G(x-y),\quad
 T(\IB,\IC)=\int_\IB\int_\IC\pa_s k(s,\sigma)\dd\sigma\dd s.
\]

For fixed $\IB$ and $\IC$, the function
\[
 s\mapsto\int_\IC k(s,\sigma)\dd\sigma
\]
is symmetric about $m_\IC$ and strictly decreasing in
$|s-m_\IC|$, as in \eqref{sy:layers}.
Moreover,
\[
 T(\IB,\IC)
 =\int_\IC\big(k(b_+,\sigma)-k(b_-,\sigma))\dd\sigma.
\]
Since
\[
 |b_+-m_\IC|^2-|b_--m_\IC|^2
 =2|\IB|(m_\IB-m_\IC),
\]
we have
\be \label{sy:delta}
 \Delta(\IB,\IC)=(m_\IC-m_\IB)T(\IB,\IC)\ge0,
\ee
with equality if and only if $m_\IB=m_\IC$.

We define the averages
\[
 k_\IB(\sigma)=\frac{k(b_-,\sigma)+k(b_+,\sigma)}2,\quad
 k_\IC(s)=\frac{k(s,d_-)+k(s,d_+)}2.
\]
The Newtonian kernel satisfies
\[
 \pa_\sigma k=-\pa_s k
 =n\frac{s-\sigma}{|x-y|^2}k.
\]
For $\xi\ne0$, we set $\Theta_\ve(\xi)=(\xi\cdot\ve)^2/|\xi|^2$.
Then
\[
(s-m_\IB)\pa_s k+(\sigma-m_\IC)\pa_\sigma k=-n\Theta_\ve(x-y)k
       +(m_\IC-m_\IB)\pa_s k.
\]

Integrating over $\IB\times\IC$ and using integration by parts
on the left, we obtain the interval identity of
\cite{GHPY2026}
\be \label{sy:identity}
\int_\IB\int_\IC
(2k(s,\sigma)-k_\IB(\sigma)-k_\IC(s))\dd\sigma\dd s
+\Delta(\IB,\IC)
 =n\int_\IB\int_\IC
 \Theta_\ve(x-y)k(s,\sigma)\dd\sigma\dd s.
\ee
	
By \eqref{sy:delta}, $\Delta(\IB,\IC)=0$ if and only if $m_\IB=m_\IC$.
\begin{lem}\label{sy:rigid}
Suppose that, for almost every $\ve\in\S^{N-1}$,
\[
 \Delta(\IB,\IC)=0
\]
for $\widehat\nu_{f,\ve}\otimes\widehat\nu_{g,\ve}$-almost every
pair $(\IB,\IC)$.
Then $u$ and $v$ are radially symmetric about the same point
$x_0\in\R^N$ and strictly decreasing in $|x-x_0|$.
\end{lem}
	
\begin{proof}
Fix an admissible direction $\ve$ satisfying the hypothesis.
By \eqref{sy:rep}, neither $\widehat\nu_{f,\ve}$ nor
$\widehat\nu_{g,\ve}$ is zero.
The equality case of \eqref{sy:delta} and Fubini's theorem imply
that $m_\IB=m_\IC=c_\ve$ for some $c_\ve\in\R$ and almost every pair
of intervals for $f$ and $g$.

For any $z\in\ve^\perp$, by \eqref{plus} and \eqref{sy:rep}, we have
\[
 u_z(s)=\int_{\mathscr I_{\ve}}\int_\IC
 \G(z-z_\IC+(s-\sigma)\ve)
 \dd\sigma\dd\widehat\nu_{g,\ve}(\IC).
\]
For almost every $\IC$, we have $z_\IC\ne z$ and $m_\IC=c_\ve$.
As in \eqref{sy:layers}, the inner integral is symmetric about
$c_\ve$ and strictly decreasing in $|s-c_\ve|$.
Hence $u_z$ has the same symmetry and strict decrease.
The same argument applies to $v_z$.

We choose an orthonormal basis of admissible directions satisfying
the hypothesis. Indeed, under a uniform random rotation of a fixed
orthonormal basis, each vector is uniformly distributed on $\S^{N-1}$.
Let $x_0$ be the intersection of the $N$ planes
\[
 x\cdot\ve=c_\ve
\]
corresponding to the chosen basis.

For any $x\ne x_0$, replace the coordinates of $x$ in this basis
one at a time by the corresponding coordinates of $x_0$.
On each such line, $u$ and $v$ strictly increase as the coordinate
approaches the corresponding coordinate of $x_0$.
Thus $x_0$ is the unique maximum point of each function.

For any direction $\ve$ satisfying the hypothesis, reflection across
$x\cdot\ve=c_\ve$ leaves $u$ and $v$ unchanged.
Uniqueness of the maximum implies that
\[
 x_0\cdot\ve=c_\ve.
\]
The directions satisfying the hypothesis are dense in $\S^{N-1}$.
By continuity, $u$ and $v$ are therefore symmetric about every
plane through $x_0$.

Strict decrease on a line through $x_0$ in any chosen basis direction
implies strict decrease in $|x-x_0|$.
\end{proof}

For fixed $\IB$ and $s\in\IB$, \eqref{sy:rep} implies
\[
\int_{\mathscr I_\ve}\int_\IC
(k(s,\sigma)-k_\IB(\sigma))
 \dd\sigma\dd\widehat\nu_{g,\ve}(\IC)
 =u_{z_\IB}(s)-\overline u_{\pa\IB},
\]
where
\[
 \overline u_{\pa\IB}
 =\frac{u_{z_\IB}(b_-)+u_{z_\IB}(b_+)}2.
\]
For local estimates, we use a weighted version of the same identity.

In \eqref{sy:lineweights}, let $\chi(J)\in[0,1]$ be a measurable
weight depending only on $\ve,w,\tau$ and $J$.
For $y=w+s'\ve$ and $\tau\in(0,P(y))$, let $J^P_{\ve,y,\tau}$ be the
component of $\{P_w>\tau\}$ containing $s'$.
Define
\[
 P_\chi(y)=\int_0^{P(y)}\chi(J^P_{\ve,y,\tau})\dd\tau.
\]
For $\tau\in(0,Q(y))$, let $J^Q_{\ve,y,\tau}$ be the component of
$\{Q_w>\tau\}$ containing $s'$, and define
\[
 Q_\chi(y)=\int_0^{Q(y)}\chi(J^Q_{\ve,y,\tau})\dd\tau.
\]
We omit $\ve$ from the notation for $P_\chi$ and $Q_\chi$.

By the calculation in \eqref{sy:rep} with the additional weight
$\chi(J)$, we obtain
\be\label{sy:weightedmass}
\int_{\mathscr I_\ve}\chi(J_\IB)
   \int_\IB u_{z_\IB}(s)\dd s\dd\nu_{f,\ve}(\IB)=\int_{\R^N}\int_{\R^N}
   u(x)^q\cL(x-y)P_\chi(y)\dd x\dd y=\int_{\R^N}P(y)P_\chi(y)\dd y,
\ee
where last equality follows from \eqref{sy:P} and Tonelli's theorem.

We next compare \eqref{sy:weightedmass} with the contribution from $\overline u_{\pa\IB}$.
	\begin{lem}\label{sy:weighted}
		Suppose $\int_{\R^N}P(y)P_\chi(y)\dd y<+\infty$. Then the two terms in
		\[
		A_{f,\chi}(\ve)=\int_{\mathscr I_{\ve}}\chi(J_\IB)\int_\IB
		(u_{z_\IB}(s)-\overline u_{\pa  \IB})\dd s\dd\nu_{f,\ve}(\IB)
		\]
		are absolutely integrable, and
		\be\label{sy:lower}
			qA_{f,\chi}(\ve)
			\geq\iint_{\R^N\times\R^N}(2-\ellmu\Theta_{\ve}(x-y))u(x)^q\cL(x-y)P_\chi(y)\dd x\dd y-\int_{\R^N}\int_0^{P(y)}\tau\chi(J^P_{\ve,y,\tau})\dd\tau\dd y.		
		\ee
For $A_{g,\chi}(\ve)$, we assume $\int_{\R^N}Q(y)Q_\chi(y)\dd y<+\infty$.
The same conclusions hold with $(f,q,u,P,\nu_{f,\ve})$ replaced by $(g,p,v,Q,\nu_{g,\ve})$.
	\end{lem}
	\begin{proof}
	The proof can be found in Appendix \ref{app:technical}.
	\end{proof}

\begin{proof}[Proof of Proposition \ref{sy:main}\textup{(i)}]
By \eqref{sy:energy} and assumption \textup{(i)}, $P,Q\in L^2(\R^N)$ and
\[
 \int_{\R^N}m_q(x)\dd x=\int_{\R^N}m_p(x)\dd x<\infty.
\]

For an interval $I$ associated with $\beta_q$, we have $u_z=t$
on $\pa I$. Replacing $\nu_{f,\ve}$ by
$\widehat\nu_{f,\ve}$ in $A_{f,1}$ adds
\[
 \int_{\R^N}\int_0^\infty
 \beta_q(u(x)-t)_+\dd(t^{q-1})\dd x
 =\frac1q\int_{\R^N}\beta_q u(x)^q\dd x.
\]

Next, take $\chi=1$ in \eqref{sy:lower}. Then
$P_\chi=P$ and $Q_\chi=Q$, so the last integral in
\eqref{sy:lower} equals
\[
 \frac12\int_{\R^N}P(x)^2\dd x.
\]
For $\xi\ne0$, the spherical average of $\Theta_\ve(\xi)$ is $1/N$.
Averaging \eqref{sy:lower} over $\ve\in\S^{N-1}$ and using
\[
 \frac32-\frac{\ell_\mu}{N}=\frac{q\alpha}{N}
\]
from \eqref{intro:ab}, we obtain
\[
 \operatorname*{avg}_{\ve\in\S^{N-1}}A_{f,1}(\ve)
 +\frac1q\int_{\R^N}\beta_q u(x)^q\dd x\ge
 \frac{\alpha}{N}\int_{\R^N}m_q(x)\dd x
 +\frac{\hmu}{Nq}\int_{\R^N}\beta_q u(x)^q\dd x.
\]
Interchanging $(f,q,u,\alpha)$ and $(g,p,v,\beta)$, we obtain
\[
 \operatorname*{avg}_{\ve\in\S^{N-1}}A_{g,1}(\ve)
 +\frac1p\int_{\R^N}\beta_p v(x)^p\dd x\ge
 \frac{\beta}{N}\int_{\R^N}m_p(x)\dd x
 +\frac{\hmu}{Np}\int_{\R^N}\beta_p v(x)^p\dd x.
\]

By \eqref{sy:rep} and \eqref{sy:energy}, the integral of $k$
over all interval pairs equals
\[
 \int_{\R^N}m_q(x)\dd x.
\]
By Lemma \ref{sy:weighted}, the terms involving $k_\IB$ and $k_\IC$
in \eqref{sy:identity} are integrable.

We now integrate \eqref{sy:identity} against
$\widehat\nu_{f,\ve}\otimes\widehat\nu_{g,\ve}$ and average over
$\ve\in\S^{N-1}$. By \eqref{sy:energy}, the averaged right-hand side
equals
\[
 \frac{n}{N}\int_{\R^N}m_q(x)\dd x.
\]
Adding the two estimates above and using $\alpha+\beta=n$,
we obtain
\[
\operatorname*{avg}_{\ve\in\S^{N-1}}
 \iint_{\mathscr I_\ve^2}
 \Delta(\IB,\IC)
 \dd\widehat\nu_{f,\ve}(\IB)\dd\widehat\nu_{g,\ve}(\IC)\le
 -\frac{\hmu}{N}\int_{\R^N}
 \Big(\frac{\beta_q}{q}u(x)^q+\frac{\beta_p}{p}v(x)^p\Big)\dd x.
\]

By \eqref{sy:delta}, the left-hand side is nonnegative.
Since $u,v>0$ and $\beta_q,\beta_p\ge0$, we must have
\[
 \beta_q=\beta_p=0.
\]
Moreover, $\Delta(\IB,\IC)=0$ for
$\widehat\nu_{f,\ve}\otimes\widehat\nu_{g,\ve}$-almost every pair
in almost every direction $\ve$.
Lemma \ref{sy:rigid} now proves radial symmetry and strict decrease.
\end{proof}

Under $\E(R)=o(R)$, the integrals in \eqref{sy:energy} may be infinite.
We therefore compare $m_\IB$ and $m_\IC$ using a cutoff that is
constant on each line parallel to $\ve$.

\begin{proof}[Proof of Proposition \ref{sy:main}\textup{(ii)}] The proof is divided into the following steps.

\textbf{Step 1.} Estimates on balls.

For any $x_0\in\R^N$ and $R>0$, we first prove
\be \label{sy:mass}
 \int_{B_R(x_0)}f(x)\dd x\leq CR^\alpha,\quad
 \int_{B_R(x_0)}g(x)\dd x\leq CR^\beta.
\ee
For $x,y\in B_R(x_0)$, we have
$\G(x-y)\geq cR^{-n}$ and $|x-y|^{-\mu}\geq(2R)^{-\mu}$.
By \eqref{plus},
\[
 \inf_{B_R(x_0)}u\geq cR^{-n}\int_{B_R(x_0)}g(y)\dd y,\quad
 \inf_{B_R(x_0)}A\geq (2R)^{-\mu}\int_{B_R(x_0)}u(y)^q\dd y.
\]
Integrating $f=Au^{q-1}$ over $B_R(x_0)$ and using
$\alpha+\beta=n$ and $2q\alpha=2N-\mu$ from
\eqref{curve} and \eqref{intro:ab}, we obtain
\[
 R^{-\alpha}\int_{B_R(x_0)}f(x)\dd x
 \geq c\Big(R^{-\beta}\int_{B_R(x_0)}g(x)\dd x\Big)^{2q-1}.
\]
Similarly, by interchanging $(f,\alpha,q)$ and $(g,\beta,p)$,
\[
 R^{-\beta}\int_{B_R(x_0)}g(x)\dd x
 \geq c\Big(R^{-\alpha}\int_{B_R(x_0)}f(x)\dd x\Big)^{2p-1}.
\]
Since $(2q-1)(2p-1)>1$, the two inequalities imply
\eqref{sy:mass}.

For $B_\rho(x)\subset B_{2S}$, \eqref{plus} also implies
\[
 (2\rho)^{-\mu}\Big(\int_{B_\rho(x)}u(y)^q\dd y\Big)^2
 \leq\int_{B_\rho(x)}u(y)f(y)\dd y
 \leq\E(2S).
\]
To estimate $A(x)$, we take $S=1+|x|$ and split the Hartree
integral into three regions. On $B_1(x)$, the integral is at most
$C\|u\|_{L^\infty(\R^N)}^q$. For $|x-y|\geq S$, we have
$|y|\leq2|x-y|$, so the integral is at most $2^\mu A(0)$.
On $B_S(x)\setminus B_1(x)$, we use the preceding estimate
with $\rho=2^{-j}S$ and obtain
\[
 \int_{B_S(x)\setminus B_1(x)}
       \frac{u(y)^q}{|x-y|^\mu}\dd y
 \leq C\E(2S)^{1/2}
       \sum_{j=0}^{\lfloor\log_2 S\rfloor}(2^{-j}S)^{-\hmu}\leq C\E(2S)^{1/2}.
\]
The same argument applies to $B(x)$. Since $u,v$ are bounded and
$\E(2S)=o(S)$,
\[
 f(x)+g(x)\leq C(1+|x|)^{1/2}.
\]

By \eqref{sy:mass},
\[
 \int_{\R^N\setminus B_1(x)}
       |\nabla\G(x-y)|(f(y)+g(y))\dd y
 \leq C\sum_{j=0}^\infty
       2^{-j(N-1)}(2^{j\alpha}+2^{j\beta})\leq C.
\]
Since $\nabla\G$ is locally integrable, we may differentiate
\eqref{plus}. The estimate for $f+g$ on $B_1(x)$ then implies
\be \label{sy:grad}
 |\nabla u(x)|+|\nabla v(x)|
 \leq\int_{\R^N}|\nabla\G(x-y)|(f(y)+g(y))\dd y
 \leq C(1+|x|)^{1/2}.
\ee

\textbf{Step 2.} Integrals on infinite cylinders.

We first prove
\be \label{sy:pbound}
 \int_{B_S}(P^2+Q^2)(x)\dd x=o(S)
 \quad\text{as }\, S\to+\infty.
\ee
We split the integral defining $P$ in \eqref{sy:P} into
$B_{2S}$ and $\R^N\setminus B_{2S}$. By Tonelli's theorem and
\eqref{sy:L}, the integral over $B_{2S}$ satisfies
\[
 \int_{\R^N}
 \Big(\int_{B_{2S}}\cL(x-y)u(y)^q\dd y\Big)^2\dd x
 \leq\E(2S)=o(S).
\]
For $x\in B_S$, we use the estimate from Step 1 on balls of radius
$2^{j+1}S$ to obtain
\[
 \begin{aligned}
 \int_{\R^N\setminus\overline{B_{2S}}}
       \cL(x-y)u(y)^q\dd y&\leq C\sum_{j=1}^\infty
       (2^jS)^{-N/2}\E(2^{j+1}S)^{1/2}\\
       &\leq CS^{-(N-1)/2}
       \Big(\sup_{T\geq S}\frac{\E(T)}{T}\Big)^{1/2}
       =o(S^{-(N-1)/2}).
 \end{aligned}
\]
Squaring and integrating over $B_S$ yields
$\int_{B_S}P(x)^2\dd x=o(S)$.
The same calculation for $Q$ proves \eqref{sy:pbound}.

For any fixed $a\geq1$, \eqref{sy:cap} and \eqref{sy:mass} imply
\[
\operatorname*{avg}_{\ve\in\S^{N-1}}
 \int_{T_{\ve,a}}(1+|x|)^{1/2}(f+g)(x)\dd x\leq C_a\Big(
 1+\sum_{j=1}^\infty
 2^{-j(N-3/2)}(2^{j\alpha}+2^{j\beta})\Big)<\infty,
\]
where we used $\alpha,\beta<N-2$.
Similarly, \eqref{sy:pbound} and $\E(R)=o(R)$ yield
 \begin{align}
 &\,\operatorname*{avg}_{\ve\in\S^{N-1}}
 \int_{T_{\ve,2R}}(m_q+m_p+P^2+Q^2)(x)\dd x\nonumber\\
\leq&\, C\sum_{j=0}^\infty2^{-j(N-1)}
 \int_{B_{2^{j+2}R}}(m_q+m_p+P^2+Q^2)(x)\dd x\nonumber\\
=&\,o(R),  \label{sy:tube}
 \end{align}
thanks to $\sum_{j=0}^\infty2^{-j(N-2)}<\infty$.

For almost every $\ve$, the cylinder integrals above are finite
for all positive integer radii, and hence for all positive radii
by inclusion.

\textbf{Step 3.} Comparing $m_\IB$ and $m_\IC$.

For $R\geq1$ and $M>0$, we set
\[
 \zeta_R(z)=\min\{1,(2-|z|/R)_+\},\quad
 \theta(s)=\max\{-M,\min\{s,M\}\}.
\]
We fix an admissible direction $\ve$ for which the estimates in
Step 2 hold and define
\[
 S_f=-\iint_{\mathscr I_\ve^2}
 \zeta_R(z_\IB)\theta(m_\IB)T(\IB,\IC)
 \dd\widehat\nu_{f,\ve}(\IB)
 \dd\widehat\nu_{g,\ve}(\IC).
\]
By \eqref{sy:rep}, \eqref{sy:grad} and Step 2, the integral
converges absolutely, since
\[
 M\int_{T_{\ve,2R}}\int_{\R^N}
 f(x)|\nabla\G(x-y)|g(y)\dd y\dd x<\infty.
\]

For a fixed $\IB=(b_-,b_+)$, by \eqref{plus} and \eqref{sy:rep},
we have
\[
 \int_{\mathscr I_\ve}T(\IB,\IC)\dd\widehat\nu_{g,\ve}(\IC)
 =u_z(b_+)-u_z(b_-)
 =\int_\IB u_z'(s)\dd s,\quad z=z_\IB.
\]
For an interval $I$ added for $\beta_q$, we have
$u_z(b_+)=u_z(b_-)=t$.

For $\IB=I\cap D_r$, suppose first that
$u_z(b_+)>u_z(b_-)$. Then $u_z(b_+)>t$, so
$b_+=m_J+r$ and $m_\IB\geq m_J$.
If $u_z(b_-)>u_z(b_+)$, the same argument shows
$m_\IB\leq m_J$.
Since $\theta$ is nondecreasing and $m_J$ is independent of $I$,
\[
 \begin{aligned}
 -\sum_{\substack{I\in\operatorname{Comp}\{u_z>t\}\\
                   I\cap D_r\ne\varnothing}}
 \theta(m_\IB)\int_\IB u_z'(s)\dd s&\leq
 -\theta(m_J)\sum_{I\in\operatorname{Comp}\{u_z>t\}}
       \int_{I\cap D_r}u_z'(s)\dd s\\
 &=
 -\theta(m_J)\int_{D_r}
       \ind_{\{u_z>t\}}(s)u_z'(s)\dd s.
 \end{aligned}
\]

To justify integration over the intervals, we use
\[
 \sum_{I\in\operatorname{Comp}\{u_z>t\}}
 \Big|\int_{I\cap D_r}u_z'(s)\dd s\Big|
 \leq\int_{D_r}\ind_{\{u_z>t\}}(s)|u_z'(s)|\dd s.
\]
After multiplication by $M\zeta_R(z)$, integration as in
\eqref{sy:lineweights} yields at most
\[
 M\int_{T_{\ve,2R}}f(x)|\nabla u(x)|\dd x<\infty
\]
by \eqref{sy:grad} and Step 2.

We may therefore integrate first in $t$ and then in $r$,
as in \eqref{sy:rep}. Using \eqref{sy:layers}, we obtain
\[
 S_f\leq -\frac1q
 \int_{\ve^\perp}\int_{\ve^\perp\setminus\{z\}}
 \int_0^\infty
 \sum_{J\in\operatorname{Comp}\{P_w>\tau\}}
 \zeta_R(z)\theta(m_J)
 \Big(\int_\R W(s)(u_z^q)'(s)\dd s\Big)
 \dd\tau\dd w\dd z.
\]

\textbf{Step 4.} Replacing $\zeta_R(z)$ by $\zeta_R(w)$.

For fixed $z\ne w$ and $J$, by \eqref{sy:layers}, we have
\[
 \int_\R|W'(s)|\dd s=2W(m_J),\quad
 W(s)=O(|s|^{-\ellmu})\quad\text{ as }\, |s|\to\infty.
\]
Since $u$ is bounded and $\ellmu>3/2$, \eqref{sy:grad} implies
$W(u_z^q)'\in L^1(\R)$. Integration by parts yields
\[
 \int_\R W(s)(u_z^q)'(s)\dd s
 =-\int_\R W'(s)u_z(s)^q\dd s.
\]
By Step 3, the integral on the left is absolutely integrable
in $z,w,\tau,J$ with weight $\zeta_R(z)$.

Differentiating $\cL$ directly, we find
\[
 |z-w||W'(s)|\leq\ellmu W(s).
\]
The cutoff satisfies
\[
 |\zeta_R(z)-\zeta_R(w)|
 \leq\frac{C|z-w|}{R}
 \Big(\ind_{\{|z|<2R\}}+\ind_{\{|w|<2R\}}\Big).
\]
Summing over $J$ as in \eqref{sy:rep} and using
\eqref{sy:potentials}, we estimate the error
by
\[
 \frac{CM}{R}\int_{T_{\ve,2R}}
      (u^q(A-\beta_q)+P^2)(x)\dd x\leq\frac{CM}{R}
       \int_{T_{\ve,2R}}(m_q+P^2)(x)\dd x<\infty.
\]
We integrate in $s$ first. By Step~3 and the last estimate,
$\zeta_R(w)\theta(m_J)\int_\R u_z(s)^q W'(s)\dd s$
is absolutely integrable in $(z,w,\tau,J)$.
For fixed $w,\tau,J$, the endpoint formula for $W'$ and \eqref{sy:P} give
\[
 \int_{\ve^\perp\setminus\{w\}}\int_\R u_z(s)^q|W'(s)|\dd s\dd z
 \le P_w(c_-)+P_w(c_+)=2\tau<\infty.
\]
Hence we may integrate in $(s,z)$ for these fixed data, obtaining
\[
\int_{\ve^\perp\setminus\{w\}}\int_\R
       u_z(s)^qW'(s)\dd s\dd z=P_w(c_-)-P_w(c_+)=0,
\]
because $P_w(c_-)=P_w(c_+)=\tau$.
Thus the integral with cutoff
$\zeta_R(w)$ is zero by Fubini's theorem.

Combining the last two estimates, we obtain
\[
 S_f\leq\frac{CM}{R}
 \int_{T_{\ve,2R}}(m_q+P^2)(x)\dd x.
\]

\textbf{Step 5.} Removing the cutoffs.

For $v$, the same argument as in Steps 3 and 4, together with
$\pa_\sigma k=-\pa_s k$, yields
\[
 \iint_{\mathscr I_\ve^2}
 \zeta_R(z_\IC)\theta(m_\IC)T(\IB,\IC)
 \dd\widehat\nu_{f,\ve}(\IB)
 \dd\widehat\nu_{g,\ve}(\IC)\leq\frac{CM}{R}
 \int_{T_{\ve,2R}}(m_p+Q^2)(x)\dd x.
\]
Adding the estimate for $S_f$, we replace the two cutoffs by
\[
 \frac{\zeta_R(z_\IB)+\zeta_R(z_\IC)}{2}.
\]
The multiplier of $T(\IB,\IC)$ changes by at most
$M|\zeta_R(z_\IC)-\zeta_R(z_\IB)|$.
Since
\[
 |z_\IB-z_\IC||T(\IB,\IC)|
 \leq n\int_\IB\int_\IC k(s,\sigma)\dd\sigma\dd s,
\]
the integrated error is at most
\[
 \frac{CM}{R}\int_{T_{\ve,2R}}(m_q+m_p)(x)\dd x
\]
by \eqref{sy:rep} and the cutoff estimate in Step 4.

By \eqref{sy:delta} and the monotonicity of $\theta$, we conclude
 \begin{align*}
 0&\leq
 \iint_{\mathscr I_\ve^2}
 \frac{\zeta_R(z_\IB)+\zeta_R(z_\IC)}{2}
(\theta(m_\IC)-\theta(m_\IB))T(\IB,\IC)
 \dd\widehat\nu_{f,\ve}(\IB)
 \dd\widehat\nu_{g,\ve}(\IC)\\
 &\leq\frac{CM}{R}
 \int_{T_{\ve,2R}}(m_q+m_p+P^2+Q^2)(x)\dd x.
 \end{align*}

For fixed $M$, we average over $\ve\in\S^{N-1}$ and let
$R\to\infty$. By \eqref{sy:tube} and monotone convergence,
\[
(\theta(m_\IC)-\theta(m_\IB))T(\IB,\IC)=0
\]
for $\widehat\nu_{f,\ve}\otimes\widehat\nu_{g,\ve}$-almost every
pair $(\IB,\IC)$ in almost every direction $\ve$.
The equality holds simultaneously for all $M\in\N$.
Letting $M\to\infty$ and using \eqref{sy:delta}, we obtain
\[
 \Delta(\IB,\IC)=0
\]
for almost every pair in almost every direction.
Lemma \ref{sy:rigid} now proves \textup{(ii)}.
\end{proof}

For later use, we localize \eqref{sy:identity} without assuming either
energy condition in Proposition \ref{sy:main}.

In \eqref{sy:lineweights}, $\IB=I\cap D_r$ is associated with a
superlevel interval $J_\IB$ of $P$. Similarly, $\IC$ is associated with
a superlevel interval $J_\IC$ of $Q$.
For an open set $\Omega\subset\R^N$, we say that $(\IB,\IC)$ is
\emph{inside} $\Omega$ if $\Omega$ contains the closures of
$\IB,\IC,J_\IB,J_\IC$ on their respective lines.
The inclusion is open in the line coordinates and in $m_J,|J|$ for each
of the four intervals, hence measurable. We define
\be \label{sy:D}
 D(\Omega)=\operatorname*{avg}_{\ve\in\S^{N-1}}
 \iint_{\substack{(\IB,\IC)\in\mathscr I_\ve^2\\
                   (\IB,\IC)\text{ inside }\Omega}}
 \Delta(\IB,\IC)
 \dd\nu_{f,\ve}(\IB)\dd\nu_{g,\ve}(\IC).
\ee
When the solution $(u,v)$ varies, we write $D_{u,v}(\Omega)$.
Only $\nu_{f,\ve}$ and $\nu_{g,\ve}$ appear in \eqref{sy:D}.
The intervals added for the constant terms in \eqref{plus} are
therefore excluded.

Let
\[
 \eta_R(x)=\eta_0(x/R),
\]
where $\eta_0\colon\R^N\to[0,1]$ is smooth and radial, with
\[
 \eta_0=1\quad\text{ on }\,B_1,\quad 
 \eta_0=0\quad\text{ on }\,\R^N\setminus B_2.
\]
For an interval $J$ on the line through $w$, we set
\[
 \chi_R(J)=\inf_{s'\in J}\eta_R(w+s'\ve).
\]
We use the weights
\[
 \gamma_\IB=\chi_R(J_\IB),\quad 
 \gamma_\IC=\chi_R(J_\IC).
\]
For intervals added for the constant terms, we set the weights
equal to zero. For any pair integrated in $D(B_R)$, we have
\[
 \gamma_\IB=\gamma_\IC=1.
\]

	In the kernel integrals,
$\eta_R(x)$ and $\eta_R(y)$ may differ. On a superlevel interval of
$P$ or $Q$, the value of $\eta_R$ at a point may differ from its
infimum on the interval.

To estimate the errors, we set
\begin{equation}
\label{sy:errors}
\begin{gathered}
 C_{\G}(R)
 =\iint_{\R^N\times\R^N}
 |\eta_R(x)-\eta_R(y)|f(x)\G(x-y)g(y)\dd x\dd y,
 \\
 C_{\cL}(R)
 =\iint_{\R^N\times\R^N}
 |\eta_R(x)-\eta_R(y)|\cL(x-y)
\times [u^q(x)P(y)+v^p(x)Q(y)]\dd x\dd y,
 \\
 L_P(R)
 =\operatorname*{avg}_{\ve\in\S^{N-1}}
 \int_{\R^N}P(y)\int_0^{P(y)}
 [\eta_R(y)-\chi_R(J^P_{\ve,y,\tau})]\dd\tau\dd y.
\end{gathered}
\end{equation}
We define $L_Q(R)$ by replacing $P$ and $J^P_{\ve,y,\tau}$ in
\eqref{sy:errors} with $Q$ and $J^Q_{\ve,y,\tau}$, respectively.

All four errors are finite. Indeed, for the kernel integrals,
\[
 |\eta_R(x)-\eta_R(y)|\leq\eta_R(x)+\eta_R(y).
\]
For $\tau\in(0,P(y))$, by the definition of $\chi_R$, we have
\[
 \chi_R(J^P_{\ve,y,\tau})\in[0,\eta_R(y)].
\]
By \eqref{plus} and \eqref{sy:P}--\eqref{sy:potentials},
\[
 C_{\G}(R)+C_{\cL}(R)+L_P(R)+L_Q(R)\leq
 2\int_{\R^N}\eta_R(x)
 (m_q+m_p+P^2+Q^2)(x)\dd x<\infty.
\]

The four errors in \eqref{sy:errors}, together with the terms
involving $\beta_q$ and $\beta_p$ in \eqref{plus}, will be used
to estimate $D(B_R)$.

\begin{prop}\label{sy:localized}
Let $(u,v)$ be a positive classical solution of \eqref{plus}.
For any $R>0$, we have
\be \label{sy:cut}
 D(B_R)\leq C\Big[
 C_{\G}(R)+C_{\cL}(R)+L_P(R)+L_Q(R)
 +\int_{B_{2R}}(\beta_q u^q+\beta_p v^p)(x)\dd x
 \Big],
\ee
where $C>0$ depends only on $N,\mu,p,q$.

For any family $\{\Omega_j\}_{j\in\mathcal J}$ of pairwise disjoint
open subsets of $B_R$,
\[
 \sum_{j\in\mathcal J}D(\Omega_j)\leq D(B_R).
\]

For $x_0\in\R^N$ and $\lam>0$, take $a=-x_0/\lam$ in
\eqref{intro:dilation}. Since $\lam(x-a)=x_0+\lam x$, we have
\[
 D_{u_{\lam,a},v_{\lam,a}}(\Omega)
 =D_{u,v}(x_0+\lam\Omega).
\]

Now fix $N,\mu,p,q$, and let $(u_j,v_j)$ and $(u,v)$ be positive
classical solutions of \eqref{plus}. The additive constants may depend
on $j$. If
\[
 (u_j,v_j,P_j,Q_j)\to(u,v,P,Q)
 \quad\text{ in }\,  C^1_{loc}(\R^N),
\]
then, for any open set $\Omega\subset\R^N$,
\[
 D_{u,v}(\Omega)
 \leq\liminf_{j\to+\infty}D_{u_j,v_j}(\Omega).
\]

If
\[
 D(B_R)=0,\quad\forall\, R>0,
\]
then $u$ and $v$ are radially symmetric about the same point
$x_0\in\R^N$ and strictly decreasing in $|x-x_0|$.
\end{prop}
	\begin{proof} The proof is divided into the following steps.
    
\textbf{Step 1.} A weighted interval comparison.

Set $\gamma=\min\{\gamma_\IB,\gamma_\IC\}$.
By \eqref{sy:delta} and \eqref{sy:D},
\[
 D(B_R)\leq
 \operatorname*{avg}_{\ve\in\S^{N-1}}
 \iint_{\mathscr I_\ve^2}
 \gamma\Delta(\IB,\IC)
 \dd\widehat\nu_{f,\ve}(\IB)\dd\widehat\nu_{g,\ve}(\IC).
\]
Multiplying \eqref{sy:identity} by $\gamma$ and using
\[
 k_\IB,k_\IC\geq0,\quad
 \gamma_\IB+\gamma_\IC-2\gamma
 =|\gamma_\IB-\gamma_\IC|,
\]
we obtain
\begin{align}
 &\,\int_\IB\int_\IC
 \big[\gamma_\IB(k(s,\sigma)-k_\IB(\sigma))
       +\gamma_\IC(k(s,\sigma)-k_\IC(s))\big]
 \dd\sigma\dd s
 +\gamma\Delta(\IB,\IC)\notag\\
\leq&\,
 \int_\IB\int_\IC
 \big[n\gamma\Theta_\ve(x-y)
      +|\gamma_\IB-\gamma_\IC|\big]
 k(s,\sigma)\dd\sigma\dd s.
 \label{sy:pairweight}
\end{align}
We integrate \eqref{sy:pairweight} against
$\widehat\nu_{f,\ve}\otimes\widehat\nu_{g,\ve}$.
Since
\[
 P_{\chi_R}\leq\eta_R P,\quad Q_{\chi_R}\leq\eta_R Q,
\]
the terms involving $k_\IB$ and $k_\IC$ are absolutely integrable by
\eqref{sy:weightedmass} and Lemma \ref{sy:weighted}.
For the term $k-k_\IB$, we first integrate over $\IC$.
For $k-k_\IC$, we first integrate over $\IB$.
By \eqref{sy:rep}, the two terms equal
\[
 A_{f,\chi_R}(\ve)+A_{g,\chi_R}(\ve).
\]
On the right-hand side of \eqref{sy:pairweight}, the integrand is at most
$(n+1)(\gamma_\IB+\gamma_\IC)k$, which is integrable by
\eqref{sy:weightedmass}.

In \eqref{sy:lower} with $\chi=\chi_R$, the last integral is at most
\[
 \frac12\int_{\R^N}\eta_R(y)P(y)^2\dd y,
\]
because $\chi_R(J^P_{\ve,y,\tau})\leq\eta_R(y)$.
By \eqref{sy:P}, replacing $P_{\chi_R}$ by $\eta_R P$ in the first
integral changes the value by at most
\[
 (2+\ellmu)\int_{\R^N}
 P(y)\big(\eta_R(y)P(y)-P_{\chi_R}(y))\dd y.
\]
The average of this error over $\ve$ is $(2+\ellmu)L_P(R)$
by \eqref{sy:errors}.

We now average \eqref{sy:lower} for $f$ and $g$ over
$\ve\in\S^{N-1}$. Since
\[
 \operatorname*{avg}_{\ve\in\S^{N-1}}\Theta_\ve(\xi)=\frac1N
 \quad(\xi\ne0),\quad 
 \frac32-\frac{\ellmu}{N}
 =\frac{q\alpha}{N}=\frac{p\beta}{N},
\]
we obtain
\begin{align}
 \operatorname*{avg}_{\ve\in\S^{N-1}}A_{f,\chi_R}(\ve)
 &\geq\frac{\alpha}{N}\int_{\R^N}\eta_R(y)P(y)^2\dd y
       -CL_P(R),\notag\\
 \operatorname*{avg}_{\ve\in\S^{N-1}}A_{g,\chi_R}(\ve)
 &\geq\frac{\beta}{N}\int_{\R^N}\eta_R(y)Q(y)^2\dd y
       -CL_Q(R).
 \label{sy:localend}
\end{align}

\textbf{Step 2.} Comparing the two cutoffs.

For $x=z_\IB+s\ve$, set
\[
 Z_f=\operatorname*{avg}_{\ve\in\S^{N-1}}
 \int_{\mathscr I_\ve}\int_\IB
 |\gamma_\IB-\eta_R(x)|u(x)\dd s\dd\widehat\nu_{f,\ve}(\IB).
\]
We define $Z_g$ by replacing $(\IB,s,x,u,\widehat\nu_{f,\ve})$ with
$(\IC,\sigma,y,v,\widehat\nu_{g,\ve})$.

For intervals added for $\beta_q$, we have $\gamma_\IB=0$.
For all other intervals, $\gamma_\IB=\chi_R(J_\IB)$.
At fixed $x$ and $J_\IB$, the difference
$|\gamma_\IB-\eta_R(x)|$ is independent of $r,t,I$.
As in \eqref{sy:rep}, we integrate over the intervals to obtain
\[
 Z_f
 =\int_{\R^N}\eta_R(x)\beta_q u(x)^q\dd x+
 \operatorname*{avg}_{\ve\in\S^{N-1}}
 \iint_{\R^N\times\R^N}
 u^q(x)\cL(x-y)
 \int_0^{P(y)}
 |\chi_R(J^P_{\ve,y,\tau})-\eta_R(x)|\dd\tau\dd x\dd y.
\]
Since $\chi_R(J^P_{\ve,y,\tau})\leq\eta_R(y)$,
\[
 |\chi_R(J^P_{\ve,y,\tau})-\eta_R(x)|
 \leq|\eta_R(x)-\eta_R(y)|+\eta_R(y)-\chi_R(J^P_{\ve,y,\tau}).
\]
Using \eqref{sy:P} and the corresponding estimate for $Z_g$, we find
\be \label{sy:Z}
 Z_f+Z_g\leq C_{\cL}(R)+L_P(R)+L_Q(R)
 +\int_{\R^N}\eta_R(x)(\beta_q u^q+\beta_p v^p)(x)\dd x.
\ee

On the right-hand side of \eqref{sy:pairweight}, we use
$2\gamma\leq\gamma_\IB+\gamma_\IC$ and compare the two weights
with $\eta_R(x)$ and $\eta_R(y)$.
Since $\Theta_\ve\leq1$, the average error is at most
$(1+n/2)(Z_f+Z_g)$.
Applying \eqref{sy:rep} to each interval integral and averaging
$\Theta_\ve$ over $\ve\in\S^{N-1}$, we obtain
 \begin{align}
 &\,D(B_R)+\operatorname*{avg}_{\ve\in\S^{N-1}}
  (A_{f,\chi_R}(\ve)+A_{g,\chi_R}(\ve))\nonumber\\
\leq&\,
 \frac{n}{2N}\int_{\R^N}\eta_R(x)(m_q+m_p)(x)\dd x+C_{\G}(R)+\Big(1+\frac n2\Big)(Z_f+Z_g).\label{sy:localpair}
 \end{align}

\textbf{Step 3.} Comparing the energy integrals.

By \eqref{plus} and \eqref{sy:errors},
\[
 \Big|\int_{\R^N}\eta_R(x)(m_q-m_p)(x)\dd x \Big|=
 \Big|\iint_{\R^N\times\R^N}
 (\eta_R(x)-\eta_R(y))f(x)\G(x-y)g(y)\dd x\dd y \Big|\leq C_{\G}(R).
\]
Similarly, by \eqref{sy:P} and \eqref{sy:potentials},
 \begin{align*}
 &\,\Big|\int_{\R^N}\eta_R(x)(m_q-P^2)(x)\dd x\Big|+
 \Big|\int_{\R^N}\eta_R(x)(m_p-Q^2)(x)\dd x\Big|\\
\leq&\, C_{\cL}(R)
 +\int_{\R^N}\eta_R(x)(\beta_q u^q+\beta_p v^p)(x)\dd x.
 \end{align*}
Thus, in \eqref{sy:localend}, we may replace $P^2,Q^2$ by
$m_q,m_p$ with the errors estimated above.

Since $n=\alpha+\beta$, the remaining energy terms in
\eqref{sy:localpair} satisfy
 \begin{align*}
 \int_{\R^N}\eta_R(x)
 \Big(\frac{n}{2N}(m_q+m_p)
       -\frac{\alpha m_q+\beta m_p}{N}\Big)(x)\dd x
 &=
 \frac{\beta-\alpha}{2N}
 \int_{\R^N}\eta_R(x)(m_q-m_p)(x)\dd x\\
 &\leq\frac{|\beta-\alpha|}{2N}C_{\G}(R).
 \end{align*}
Combining the preceding estimates with \eqref{sy:Z} and
$\eta_R\leq\ind_{B_{2R}}$ proves \eqref{sy:cut}.

\textbf{Step 4.} Disjoint sets and rescaling.

Since the sets $\Omega_j$ are pairwise disjoint, each pair in
\eqref{sy:D} occurs in at most one $D(\Omega_j)$.
By \eqref{sy:delta},
\[
 \sum_{j\in\mathcal J}D(\Omega_j)\leq D(B_R).
\]

For the rescaling, we write $(f_{\lam,a},g_{\lam,a},P_{\lam,a},Q_{\lam,a})$
for the functions associated with $(u_{\lam,a},v_{\lam,a})$.
Take $a=-x_0/\lam$ in \eqref{intro:dilation}.
By \eqref{sy:P} and $q\alpha=p\beta=N-\hmu$,
\[
 P_{\lam,a}(x)=\lam^{N/2}P(x_0+\lam x),\quad
 Q_{\lam,a}(x)=\lam^{N/2}Q(x_0+\lam x).
\]
Let $\IB',\IC'$ denote the interval data corresponding to
$\IB,\IC$ under $x\mapsto x_0+\lam x$.
Changing variables in \eqref{sy:lineweights} and \eqref{sy:layers},
we obtain
 \begin{align*}
 \dd\nu_{f_{\lam,a},\ve}(\IB)
 &=\lam^{-2(N-1)+N/2+\ellmu-1+\alpha(q-1)}
   \dd\nu_{f,\ve}(\IB')=\lam^{1-\alpha}\dd\nu_{f,\ve}(\IB'),\\
 \dd\nu_{g_{\lam,a},\ve}(\IC)
 &=\lam^{1-\beta}\dd\nu_{g,\ve}(\IC').
 \end{align*}
In \eqref{sy:delta}, the terms $\pa_s k$, $\dd\sigma\dd s$ and
$m_\IC-m_\IB$ scale by $\lam^{n+1}$, $\lam^{-2}$ and $\lam^{-1}$,
respectively. Hence the total power of $\lam$ in
\[
 \Delta(\IB,\IC)
 \dd\nu_{f_{\lam,a},\ve}(\IB)\dd\nu_{g_{\lam,a},\ve}(\IC)
\]
is
\[
 (n+1)-2-1+(1-\alpha)+(1-\beta)=0.
\]
The condition that the intervals are inside $\Omega$ becomes the
condition that the corresponding intervals are inside $x_0+\lam\Omega$.
Therefore, by \eqref{sy:D},
\[
 D_{u_{\lam,a},v_{\lam,a}}(\Omega)=D_{u,v}(x_0+\lam\Omega).
\]

\textbf{Step 5.} Lower semicontinuity.

Suppose
\[
 (u_j,v_j,P_j,Q_j)\to(u,v,P,Q)
 \quad\text{ in }\, C^1_{loc}(\R^N).
\]
By Tonelli's theorem, we may first sum over the intervals in
\eqref{sy:lineweights}. For almost every choice of direction,
lines, levels and radii, the four lines are distinct and all relevant
intervals are bounded. By the one-dimensional Sard theorem and
Fubini's theorem, almost every level is regular for the corresponding
limit function on its line.

Consider
\[
 J=(c_-,c_+)\in\operatorname{Comp}\{P_w>\tau\}.
\]
If $\tau$ is a regular level, then
\[
 P_w'(c_-)>0,\quad  P_w'(c_+)<0.
\]
Since $(P_j)_w\to P_w$ in $C^1_{loc}(\R)$, for large $j$ the function
$(P_j)_w$ crosses $\tau$ once near $c_-$ and once near $c_+$.
Between the two crossings, $(P_j)_w>\tau$.
Thus a component $J_j$ of $\{(P_j)_w>\tau\}$ satisfies
$\inf J_j\to c_-$ and $\sup J_j\to c_+$.

The same argument applies to $u,v,Q$. For any finite collection of
distinct components, the corresponding components remain distinct
for large $j$.

Since $m_{J_j}\to m_J$, we have $\inf D_r(J_j)\to m_J-r$ and $\sup D_r(J_j)\to m_J+r$.
The infimum and supremum of each nonempty intersection also converge
by continuity of $\max$ and $\min$.
If the limit intervals are inside $\Omega$, the corresponding
intervals are inside $\Omega$ for large $j$, by compact containment.

For fixed distinct lines, $\omega_J(r)$ and $\Delta(\IB,\IC)$ vary
continuously with the interval endpoints.
Each finite sum in the limit is therefore at most the lower limit
of the full sums for $(u_j,v_j)$.
Taking the supremum over finite sums and applying Fatou's lemma to
the remaining integrals, we obtain
\[
 D_{u,v}(\Omega)\leq
 \liminf_{j\to+\infty}D_{u_j,v_j}(\Omega).
\]

\textbf{Step 6.} Radial symmetry when $m_\IB=m_\IC$.

Suppose $D(B_R)=0$ for any $R>0$.
By \eqref{sy:D}, \eqref{sy:delta} and monotone convergence,
\[
 \Delta(\IB,\IC)=0
\]
for $\nu_{f,\ve}\otimes\nu_{g,\ve}$-almost every pair in almost
every direction $\ve$.
Since the integral terms in \eqref{sy:potentials} are positive,
neither measure is zero. As in Lemma \ref{sy:rigid}, there exists
$c_\ve\in\R$ such that $m_\IB=m_\IC=c_\ve$ for almost every pair
for $f$ and $g$.

To include the intervals added for the constants $\beta_q,\beta_p$,
we apply Fubini's theorem to \eqref{sy:lineweights}.
Since $\omega_J(r)>0$, for almost every $(z,t)$ and every
$I\in\operatorname{Comp}\{u_z>t\}$, we have
\[
 m_{I\cap D_r}=c_\ve
 \quad\text{for almost every }(w,\tau,J,r)
 \text{ with }w\ne z,\ I\cap D_r\ne\varnothing.
\]
Since $P>0$, we may choose $w,\tau,J$ so that the equality holds
for almost every such $r$.
For sufficiently large $r$, we have $I\cap D_r=I$.
It follows that $m_I=c_\ve$.

The same argument for $v$ proves $m_\IB=m_\IC=c_\ve$ for
$\widehat\nu_{f,\ve}\otimes\widehat\nu_{g,\ve}$-almost every pair.
Lemma \ref{sy:rigid} now implies that $u$ and $v$ are radially
symmetric about the same point $x_0\in\R^N$ and strictly decreasing
in $|x-x_0|$.
\end{proof}

	\subsection{Solutions of the linearized system}
	
	By Proposition \ref{sy:localized}, a rescaled limit solving \eqref{plus} is radial if
$D(B_R)=0$ for all $R>0$.
To recover symmetry of the original solution, we study the linearized system
at the radial limit. In the local uniqueness argument, passage to the limit may add
a constant to each Newtonian and Hartree potential.
	
	For a positive radial solution $(u,v)$ of \eqref{maineq}, we write $A=K_{\mu,q}^u$ and $B=K_{\mu,p}^v$. For $z\in C_c^\infty(\R^N)$, the linearization of $A u^{q-1}$ at $u$ in the direction $z$ is
	\[
	(\mathcal D_u z)(x)=(q-1)A(x)u(x)^{q-2}z(x)
	+qu(x)^{q-1}\int_{\R^N}\frac{u(y)^{q-1}z(y)}{|x-y|^\mu}\dd y.
	\]
	Absolute convergence suffices to define $\mathcal D_u z$ by the same formula.
Replacing $(u,q,A)$ by $(v,p,B)$ defines $\mathcal D_v$.
Each operator is symmetric on $C_c^\infty(\R^N)$ and maps nonnegative
functions to nonnegative functions. For $\beta_q=\beta_p=0$,
\eqref{plus} implies $\mathcal D_u u=(2q-1)f$ and
$\mathcal D_v v=(2p-1)g$.

	In the local uniqueness argument, only the negative parts of $\phi,\psi$ are known a priori to satisfy pointwise estimates.
	\begin{prop}\label{ang:main}
		Let $(u,v)$ be a positive radial classical solution of \eqref{maineq} centered at the origin. Suppose $\phi,\psi\in C(\R^N)$ satisfy $\phi\geq-Cu$, $\psi\geq-Cv$ and
		\begin{align}
			\phi(x)=&\,c_u+\int_{\R^N}\G(x-y)\dot g(y)\dd y,\\
			\psi(x)=&\,c_v+\int_{\R^N}\G(x-y)\dot f(y)\dd y,
			\label{ang:eq}
		\end{align}
		where $\dot g=\mathcal D_v\psi+k_v v^{p-1}$,  $\dot f=\mathcal D_u\phi+k_u u^{q-1}$, $c_u,c_v,k_u,k_v\geq 0$ and all integrals are finite. Then $c_u=c_v=k_u=k_v=0$, and $(\phi,\psi)$ is a linear combination of the pairs
		\be\label{ang:directions}
		(\alpha u+x\cdot\nabla u,\beta v+x\cdot\nabla v),\quad
		(\pa_i u,\pa_i v),\quad i\in\{1,\ldots,N\}.
		\ee
		Here $\pa_i=\pa_{x_i}$. Conversely, each pair $(\phi,\psi)$ in \eqref{ang:directions} solves \eqref{ang:eq} with all four constants equal to zero and satisfies $|\phi|\leq Cu$ and $|\psi|\leq Cv$.
	\end{prop}
	
	\begin{proof}
		\textbf{Step 1.} Integrability and $c_u=c_v=k_u=k_v=0$.
		
		By symmetry, we may assume $p\leq q$.
By Proposition \ref{simp:main} and \eqref{cont:comparable},
$uf,vg\in L^1(\R^N)$ and $v\leq C'\G$. In Step 1 we omit terms with zero multipliers.
We choose $C$ with $\phi+Cu,\psi+Cv\geq0$. Then
\[
\dot g+C(2p-1)g=\mathcal D_v(\psi+Cv)+k_v v^{p-1}\geq0,
\quad \dot f+C(2q-1)f\geq0.
\]
By \eqref{intro:int} and finiteness of $A,B$, all integrals in \eqref{ang:eq}
therefore converge absolutely. At $x=0$, the first equation and $v\leq C'\G$ yield
\[
\int_{\R^N}v(x)(\dot g+C(2p-1)g)(x)\dd x
=(2p-1)\int_{\R^N}g(x)(\psi+Cv)(x)\dd x+k_v\int_{\R^N}v(x)^p\dd x<\infty,
\]
by Tonelli's theorem and symmetry of $\mathcal D_v$.
Multiplying the second equation of \eqref{ang:eq} by $g$ and
integrating over $\R^N$, we obtain
\begin{align*}
\infty>&\,\int_{\R^N}g(x)(\psi+C(2q-1)v)(x)\dd x
=c_v\int_{\R^N}g(x)\dd x+\int_{\R^N}u(x)(\dot f+C(2q-1)f)(x)\dd x\\
=&\,c_v\int_{\R^N}g(x)\dd x+(2q-1)\int_{\R^N}f(x)(\phi+Cu)(x)\dd x+k_u\int_{\R^N}u(x)^q\dd x.
\end{align*}
Multiplying the first equation by $f$ and integrating, we obtain
$c_u\int_{\R^N}f(x)\dd x<\infty$.
Together with $uf,vg\in L^1(\R^N)$, the preceding estimates imply
\be \label{ang:class}
		\int_{\R^N}(f|\phi|+g|\psi|+u|\dot f|+v|\dot g|)(x)\dd x<+\infty.
		\ee
		
We denote by $(Z_u,Z_v)$ the dilation pair in \eqref{ang:directions}.
By \eqref{simp:slopes}, $|Z_u|\leq Cu$ and $|Z_v|\leq Cv$, hence
$|\mathcal D_u Z_u|\leq Cf$ and $|\mathcal D_v Z_v|\leq Cg$.
Integrating \eqref{simp:slopes} between $\ln r$ and $\ln(\lam r)$ in \eqref{intro:dilation} yields
\[
 u_{\lam,0}+|\pa_\lam u_{\lam,0}|\leq Cu,\quad
 v_{\lam,0}+|\pa_\lam v_{\lam,0}|\leq Cv\quad \text{for }\,\lam\in[1/2,2].
\]
By dominated convergence, we can differentiate \eqref{intro:int} at $\lam=1$ to obtain
$Z_u=\G*(\mathcal D_v Z_v)$ and $Z_v=\G*(\mathcal D_u Z_u)$.

Multiply the first equation of \eqref{ang:eq} by $\mathcal D_u Z_u$
and integrate over $\R^N$. By symmetry, we find
\[
 \int_{\R^N}(\phi\,\mathcal D_u Z_u-\psi\,\mathcal D_v Z_v)(x)\dd x
 =c_u\int_{\R^N}(\mathcal D_u Z_u)(x)\dd x+k_v\int_{\R^N}v(x)^{p-1}Z_v(x)\dd x
\]
and a second identity upon interchanging the components. Fubini's theorem applies by
\eqref{ang:class}, $\G*|\mathcal D_u Z_u|\leq Cv$, $\mathcal D_v|Z_v|\leq Cg$
and the corresponding estimates for $u$.
Under \eqref{intro:dilation}, the integrals of $f,g,u^q,v^p$, when finite,
scale by $\lam^{-\alpha},\lam^{-\beta},\lam^{-\hmu},\lam^{-\hmu}$, respectively.
After adding the identities, we evaluate the derivatives at $\lam=1$ and reverse signs to obtain
\[
0=\alpha c_u\int_{\R^N}f(x)\dd x+\beta c_v\int_{\R^N}g(x)\dd x
+\frac{\hmu}{q}k_u\int_{\R^N}u(x)^q\dd x+\frac{\hmu}{p}k_v\int_{\R^N}v(x)^p\dd x .
\]
Since $u,v,f,g>0$ and all four constants are nonnegative, $c_u=c_v=k_u=k_v=0$.

\textbf{Step 2.} Spherical means.
		
Radial symmetry of $u,v$ makes the operators in \eqref{ang:eq} commute with rotations.
To justify spherical averaging by Tonelli's theorem, we write
\[
 \G*\mathcal D_v(\psi+Cv)=\phi+C(2p-1)u,\quad
 \G*\mathcal D_u(\phi+Cu)=\psi+C(2q-1)v .
\]
Subtracting the added terms after averaging proves \eqref{ang:eq} for
$(\overline\phi,\overline\psi)$ with zero constants.

We set $r=e^t$, $\xi(t)=\overline\phi(r)/u(r)$ and $\eta(t)=\overline\psi(r)/v(r)$.
To derive \eqref{simp:rel} without assuming boundedness of $\xi,\eta$, we use
the mean value property, interchanging $r,s$ if necessary, to write
\be\label{ang:shell}
\int_{\S^{N-1}}\G(r\ve-s\theta)\dd S(\theta)
=\frac{1}{n\max\{r,s\}^n}
\quad (|\ve|=1,\ r,s\geq0,\ r\ne s).
\ee
In logarithmic coordinates,
$e^{(\alpha+2)t}(\mathcal D_v\overline\psi)(e^t)=A_p(\mathcal V)(t)(R_{p,\mathcal V}\eta)(t)$.
As in the derivation of \eqref{ex:int}, \eqref{ang:shell} now yields
\[
\mathcal U\xi=T(A_p(\mathcal V)R_{p,\mathcal V}\eta),\quad
\mathcal V\eta=T^*(A_q(\mathcal U)R_{q,\mathcal U}\xi).
\]
Division by $\mathcal U,\mathcal V$ recovers \eqref{simp:rel}. Since
$(\mathcal U\mathsf{f})(t)=e^{Nt}m_q(e^t)$ and $(\mathcal V\mathsf{g})(t)=e^{Nt}m_p(e^t)$,
polar integration and \eqref{ang:class} imply
\[
|\S^{N-1}|\int_\R(\mathcal U\mathsf{f}|\xi|+\mathcal V\mathsf{g}|\eta|)(t)\dd t
\leq\int_{\R^N}(f|\phi|+g|\psi|)(x)\dd x<\infty.
\]
By Lemma \ref{cont:bounded}, $(\mathcal U\xi,\mathcal V\eta)$ is a multiple of
$(\mathcal U',\mathcal V')$, or equivalently $(\overline\phi,\overline\psi)$ is a
multiple of $(Z_u,Z_v)$. Now $\phi\geq-Cu$, $\psi\geq-Cv$ and \eqref{simp:slopes} imply
\be \label{ang:average}
		\overline{|\phi|}\leq\overline\phi+2Cu\leq C'u,\quad \overline{|\psi|}\leq\overline\psi+2Cv\leq C'v.
		\ee

		\textbf{Step 3.} Kernels on the sphere.
		
		For any real spherical harmonic $Y$ of degree $j\in\N_0$ with $\int_{\S^{N-1}}Y(\theta)^2\dd S(\theta)=1$, we set
		\[
		\phi_Y(r)=\int_{\S ^{N-1}}\phi(r\theta)Y(\theta)\dd S(\theta),\quad
		\psi_Y(r)=\int_{\S ^{N-1}}\psi(r\theta)Y(\theta)\dd S(\theta).
		\]
		For $\mathcal T=\G$ or $\mathcal T=\K$, the Funk--Hecke formula implies
		\[
		\int_{\S ^{N-1}}\mathcal T(r\theta-s\theta')Y(\theta')\dd S(\theta')
		=\mathcal T_j(r,s)Y(\theta)\quad \text{ for }\, \theta\in\S^{N-1},\ r,s>0,\ r\neq s.
		\]
		For $\theta,\theta'\in\S^{N-1}$ and $\sigma\in\{n,\mu\}$, we write
\[
|r\theta-s\theta'|^{-\sigma}
=\frac1{\Gamma(\sigma/2)}\int_0^\infty \tau^{\sigma/2-1}
e^{-\tau(r^2+s^2)}e^{2\tau rs\theta\cdot\theta'}\dd\tau .
\]
For $r\ne s$, the product of exponentials is at most $e^{-\tau(r-s)^2}$.
To compare $\mathcal T_j(r,s)$ across degrees, we consider the eigenvalues $L_j(z)$
of $e^{z\theta\cdot\theta'}$ for $z>0$. The Funk--Hecke formula and $j$
integrations by parts in Rodrigues' formula yield
\[
L_j(z)=\frac{2\pi^{(N-1)/2}(z/2)^j}{\Gamma(j+(N-1)/2)}
\int_{-1}^1 e^{zt}(1-t^2)^{j+(N-3)/2}\dd t>0.
\]
After one more integration by parts, we find
\[
\frac{L_{j+1}(z)}{L_j(z)}
=\frac{\int_{-1}^1 te^{zt}(1-t^2)^{j+(N-3)/2}\dd t}
{\int_{-1}^1 e^{zt}(1-t^2)^{j+(N-3)/2}\dd t}<1.
\]
Taking $z=2\tau rs$ and integrating in $\tau$ yields
$0<\mathcal T_{j+1}(r,s)<\mathcal T_j(r,s)=\mathcal T_j(s,r)$.
Near $s=r$, convergence follows from
$\int_{r/2}^{2r}\mathcal T_0(r,s)s^{N-1}\dd s\leq\int_{B_{3r}}\mathcal T(y)\dd y<\infty$.

\textbf{Step 4.} Spherical harmonics of positive degree.
		
		For a mode $z(r)Y(\theta)$ of degree $j\in\N$, we define
		\[
		(\mathcal D_{u,j}z)(r)=(q-1)A(r)u(r)^{q-2}z(r)+qu(r)^{q-1}\int_0^\infty \K_j(r,s)u(s)^{q-1}z(s)\,s^{N-1}\dd s.
		\]
		Replacing $(u,q,A)$ by $(v,p,B)$ defines $\mathcal D_{v,j}$. By Step 3, the projections of \eqref{ang:eq} onto $Y$ satisfy
		\be\label{ang:modes}
			\phi_Y(r)=\int_0^\infty\G_j(r,s)(\mathcal D_{v,j}\psi_Y)(s)\,s^{N-1}\dd s,\quad 
			\psi_Y(r)=\int_0^\infty\G_j(r,s)(\mathcal D_{u,j}\phi_Y)(s)\,s^{N-1}\dd s.		
		\ee
	By \eqref{ang:average} and $|Y|\leq\|Y\|_{L^\infty(\S^{N-1})}$, the absolute integrals are at most
constant multiples of $\G*\mathcal D_v v=(2p-1)u$ and $\G*\mathcal D_u u=(2q-1)v$.

By \eqref{simp:slopes} and regularity at zero, $|\nabla\ln u|+|\nabla\ln v|\leq C$.
Integration on the segment from $x$ to $x-a$ yields
$u(x-a)\leq Cu(x)$ and $v(x-a)\leq Cv(x)$ for $|a|\leq1$.
Dominated convergence thus justifies differentiation of the translated equations
\eqref{intro:int} at $a=0$. Since
$(\pa_i u,\pa_i v)(r\theta)=(u'(r),v'(r))\theta_i$ for $i\in\{1,\ldots,N\}$,
$(u',v')$ solves \eqref{ang:modes} for $j=1$.
Since $-u',-v'>0$ for $r>0$ by the radial equations, Step 3 implies
\[
 0<-f'=\mathcal D_{u,1}(-u')\leq Cf,\quad
 0<-g'=\mathcal D_{v,1}(-v')\leq Cg.
\]
For $j\geq1$, Step 3 and symmetry of $\G_1,\mathcal D_{v,1}$ imply
\begin{align*}
\int_0^\infty |f'(r)\phi_Y(r)|r^{N-1}\dd r
&\leq\int_0^\infty\int_0^\infty |f'(r)|\G_1(r,s)
(\mathcal D_{v,1}|\psi_Y|)(s)s^{N-1}r^{N-1}\dd s\dd r\\
&=\int_0^\infty |v'(s)|(\mathcal D_{v,1}|\psi_Y|)(s)s^{N-1}\dd s
=\int_0^\infty |g'(s)\psi_Y(s)|s^{N-1}\dd s .
\end{align*}
Tonelli's theorem applies, and the first and last integrals are finite by
\eqref{ang:class}. Interchanging the components proves the reverse inequality,
hence equality. For $j>1$, $\psi_Y\not\equiv0$ would imply strict inequality, since
$\G_j<\G_1$ off the diagonal and $(p-1)Bv^{p-2}|\psi_Y|>0$ on some interval.
Thus $\phi_Y=\psi_Y=0$ for $j>1$.

For $j=1$, a sign change of $\psi_Y$ would make the images of $(\psi_Y)_+$
and $(\psi_Y)_-$ under the first operator in \eqref{ang:modes} strictly positive
for $r>0$, contradicting equality in the triangle inequality.
Thus any nonzero continuous solution of \eqref{ang:modes} with $j=1$ and
$|\phi_Y|\le Cu$, $|\psi_Y|\le Cv$ has components of the same strict sign on $(0,\infty)$.
These bounds follow from \eqref{ang:average} and persist after subtracting
$(\phi_Y(1)/u'(1))(u',v')$, since $|u'|\le Cu$ and $|v'|\le Cv$.
In particular, the two weighted integrals above remain finite by $uf,vg\in L^1(\R^N)$.
The difference vanishes in its first component at $r=1$, so it must be zero. Hence
\[
 (\phi_Y,\psi_Y)=\frac{\phi_Y(1)}{u'(1)}(u',v')\quad (j=1).
\]

Since $\theta_1,\ldots,\theta_N$ span the degree-one harmonics, Step 2,
completeness and continuity yield precisely the combinations in \eqref{ang:directions}.
Differentiation in Steps~1 and~4 also proves the converse.
\end{proof}

\subsection{Local uniqueness near a radial solution}

The conditions $v_j(0)=1$ and $\nabla v_j(0)=0$ fix the scale and
center, respectively. Hence the dilation and translation directions in
\eqref{ang:directions} are excluded.

\begin{prop}\label{iso}
 Suppose $p\leq q$. Let $(u,v)$ be a positive radial solution of
 \eqref{maineq} centered at the origin, with $v(0)=1$.
 Let $\{(u_j,v_j)\}_{j\in\N}$ be a sequence of positive classical
 solutions of \eqref{plus} with constants
 $\beta_{p,j},\beta_{q,j}\geq0$.
 Assume that
 \[
 (u_j,v_j)\to(u,v)\quad\text{ in }\,C^2_{loc}(\R^N),
 \quad v_j(0)=1,\quad \nabla v_j(0)=0.
 \]
 Then, for all sufficiently large $j$,
 \[
 (u_j,v_j)=(u,v)\quad\text{ in }\, \R^N,\quad
 \beta_{q,j}=\beta_{p,j}=0.
 \]
\end{prop}
	
For $(u,v)$ and $(u_j,v_j)$, we use $A,B,f,g$ and $A_j,B_j,f_j,g_j$
for the quantities in \eqref{plus}, resp.
By positivity and convergence in $C^2_{loc}(\R^N)$,
\eqref{plus} implies
\be \label{iso:pot}
 A_j=\frac{-\Delta v_j}{u_j^{q-1}}\to A,\quad
 B_j=\frac{-\Delta u_j}{v_j^{p-1}}\to B
 \quad\text{locally uniformly in }\R^N.
\ee
Following \cite[Theorem 2.5]{GHPY2026}, we measure the difference
between $v_j$ and $v$ by $\sup_{\R^N}(1-v_j/v)_+$.

\begin{proof}[Proof of Proposition \ref{iso}]
 \textbf{Step 1.} Comparing $v_j$ and $v$.

 By \eqref{cont:comparable}, $v(r)\asymp(1+r)^{-n}$.
 From \eqref{intro:int} and \eqref{ang:shell},
 \[
 \int_0^r s^{N-1}f(s)\dd s\leq nr^nv(r)\leq C.
 \]
 Hence $f\in L^1(\R^N)$.
 Applying \eqref{ang:shell} again, we obtain, for $R\geq1$,
 \be \label{iso:outer}
 \sup_{x\in\R^N}\frac{1}{v(x)}
 \int_{\R^N\setminus\overline{B_R}}\G(x-y)f(y)\dd y
 \leq C\int_R^\infty s^{N-1}f(s)\dd s
 \to0\quad\text{as }R\to+\infty.
 \ee

 Set
 \[
 \var_j=\sup_{\R^N}(1-v_j/v)_+.
 \]
 On each fixed $B_R$, positivity and \eqref{iso:pot} imply
 $f_j\geq(1-o_j(1))f$.
 Using \eqref{plus} and \eqref{iso:outer}, we obtain
 \[
 0\leq\var_j\leq o_j(1)
 +C\int_R^\infty s^{N-1}f(s)\dd s.
 \]
 First let $j\to\infty$ and then $R\to\infty$.
 Since $f\in L^1(\R^N)$, we have $\var_j\to0$.

 If $\var_j=0$, then $v_j\geq v$.
 By \eqref{plus}, we have successively
 \[
 B_j\geq B,\quad g_j\geq g,\quad u_j\geq u,\quad
 A_j\geq A,\quad f_j\geq f.
 \]
 Since $v_j(0)=v(0)=1$,
 \[
 \int_{\R^N}\G(y)(f_j-f)(y)\dd y
 =v_j(0)-v(0)=0.
 \]
 Thus $f_j=f$. Since $f_j=A_ju_j^{q-1}$, $f=Au^{q-1}$,
 $A_j\geq A$ and $u_j\geq u$, we obtain $u_j=u$ and $A_j=A$.
 Equation \eqref{plus} then implies
 \[
 v_j=v,\quad \beta_{p,j}=\beta_{q,j}=0.
 \]
 Therefore, if the proposition fails, we may pass to a subsequence
 such that $\var_j\in(0,1/2)$.

 \textbf{Step 2.} Normalized differences.

 For each quantity $W$, set
 \[
 \delta_j W=\frac{W_j-W}{\var_j}.
 \]
 We count the components separately in all sums below, even when
 the limiting functions coincide.
 Since $v_j\geq(1-\var_j)v$, \eqref{plus} implies
 \[
 u_j\geq(1-\var_j)^{2p-1}u,\quad
 f_j\geq(1-\var_j)^{(2p-1)(2q-1)}f.
 \]
 Applying
 $1-(1-\var_j)^\vartheta\leq C_\vartheta\var_j$
 for fixed $\vartheta>0$,
 we obtain
 \be \label{iso:low}
 \delta_j W\geq-CW
 \quad\text{ for }\,W=u,v,A,B,f,g,u^q,v^p.
 \ee

 We next prove that, for any $R>0$,
 \be \label{iso:local}
 \sup_{j\in\N}\int_{B_R}|\delta_j W(x)|\dd x<+\infty
 \quad\text{ for }\,W=u,v,A,B,f,g,u^q,v^p.
 \ee
 Since $\delta_j v(0)=0$, \eqref{plus} and \eqref{iso:low} imply
 \[
 c_R\int_{B_R}|\delta_j f(y)|\dd y
 \leq\int_{\R^N}\G(y)|\delta_j f(y)|\dd y=2\int_{\R^N}\G(y)(\delta_j f)_-(y)\dd y\leq Cv(0).
 \]

 To estimate $\delta_j A$ and $\delta_j u$, we use
 \[
 \delta_j f
=u_j^{q-1}\delta_j A+(q-1)A\,\delta_j u
 \int_0^1((1-t)u+tu_j)^{q-2}\dd t.
 \]
 On $B_R$, the two multipliers of $\delta_j A$ and $\delta_j u$
 are bounded above and below by positive constants, even when $q\in(1,2)$.
 By \eqref{iso:low},
 \[
 (\delta_j A)_-+(\delta_j u)_-\leq C_R.
 \]
 Hence
 \[
 |\delta_j A|+|\delta_j u|\leq C_R(1+|\delta_j f|)
 \quad\text{ on }\, B_R.
 \]

 For $\delta_j g$, we integrate $\delta_j u=\G*\delta_j g$
 over $B_1$. Since
 \[
 \int_{B_1}\G(x-y)\dd x\geq c_R>0,
 \quad\forall\,\, y\in B_R,
 \]
 \eqref{iso:low} implies
 \[
 c_R\int_{B_R}(\delta_j g)_+(y)\dd y
 \leq\int_{B_1}(\delta_j u+Cu)(x)\dd x
 \leq C_R.
 \]
 The negative part of $\delta_j g$ is bounded by \eqref{iso:low}.
 The same mean value argument applied to $g=Bv^{p-1}$ proves the local
 estimates for $\delta_j B$ and $\delta_j v$.
 The estimates for $\delta_j(u^q)$ and $\delta_j(v^p)$ follow
 from the mean value formula.

 \textbf{Step 3.} Weighted integral estimates.

 For $\sigma\in\{n,\mu\}$, local integrability of $|x|^{-\sigma}$
 and comparison for $|y|>2$ imply
 \[
 \int_{B_1}|x-y|^{-\sigma}\dd x
 \asymp(1+|y|)^{-\sigma}.
 \]
 We integrate the four equations in \eqref{plus} over $B_1$.
 For example,
 \[
 \delta_j A=\K*\delta_j(u^q)+\frac{\beta_{q,j}}{\var_j}.
 \]
 By \eqref{iso:low} and \eqref{iso:local},
 \[
\int_{B_1}\Big[
 (\K*(\delta_j(u^q))_+)(x)+\frac{\beta_{q,j}}{\var_j}
 \Big]\dd x\leq\int_{B_1}(|\delta_j A|+CA)(x)\dd x\leq C.
 \]
 Since $\beta_{q,j},\beta_{p,j}\geq0$, we can apply the same
 argument to the other three equations.
 Using \eqref{iso:low} for the negative parts, we obtain
 \be \label{iso:tail}
 \int_{\R^N}
 \frac{|\delta_j f(x)|+|\delta_j g(x)|}{(1+|x|)^n}\dd x+
 \int_{\R^N}
 \frac{|\delta_j(u^q)(x)|+|\delta_j(v^p)(x)|}
 {(1+|x|)^\mu}\dd x
 +\frac{\beta_{q,j}+\beta_{p,j}}{\var_j}\leq C.
 \ee

 \textbf{Step 4.} Convergence on fixed balls.

 On $B_{2R}$, \eqref{iso:pot} and Step 2 imply that each density
 in \eqref{iso:tail} is bounded in absolute value by
 \[
 C_R\sum_{W=u,v,A,B}|\delta_j W|.
 \]
 For $x\in B_R$ and $R\geq1$, the integrals over
 $\R^N\setminus B_{2R}$ are $O_R(1)$ by \eqref{iso:tail}.
 The same estimate holds after one derivative in $x$.

 Combining the local and exterior estimates, we obtain
 \[
 \sum_{W=u,v,A,B}|\delta_j W(x)|\leq C_R\Big(
 1+\int_{B_{2R}}
 (|x-y|^{-n}+|x-y|^{-\mu})
 \sum_{W=u,v,A,B}|\delta_j W(y)|\dd y
 \Big).
 \]
 Fix $s\in(1,N/\max\{n,\mu\})$.
 Since
 \[
 |\cdot|^{-n}+|\cdot|^{-\mu}\in L^s(B_{3R}),
 \]
 Young's inequality yields
 \[
 \begin{aligned}
 \sum_{W=u,v,A,B}\|\delta_j W\|_{L^b(B_R)}
 \leq C_R\Big(
 1+\sum_{W=u,v,A,B}
 \|\delta_j W\|_{L^\ell(B_{2R})}\Big),
 \end{aligned}
 \]
 where $1/b=1/\ell-(1-1/s)>0$.

 Starting with $\ell=1$ in \eqref{iso:local} on a sufficiently
 large ball, we replace $\ell$ by $b$ and halve the radius at each
 step. After finitely many steps, $\ell\geq s/(s-1)$.
 We then apply H\"older's inequality to obtain a uniform $L^\infty(B_R)$ estimate
 for $\delta_j u,\delta_j v,\delta_j A,\delta_j B$.

 For the integrals over $B_{2R}$, continuity of translations in
 $L^1(\R^N)$ for the kernels multiplied by $\ind_{B_{3R}}$
 implies equicontinuity.
 The same argument applies to $\nabla\G$, since $n+1<N$.
 For $|x|\leq R$ and $|y|>2R$,
 \[
 |\nabla^2\G(x-y)|\leq C_R(1+|y|)^{-n}.
 \]
 Thus \eqref{iso:tail} controls the exterior integrals and their
 derivatives.

 By the Arzel\`a--Ascoli theorem, after passing to a subsequence,
 \[
 (\delta_j u,\delta_j v)\to(\phi,\psi)
 \quad \text{ in }\, C^1_{loc}(\R^N),\quad 
 (\delta_j A,\delta_j B)\to(\dot A,\dot B)
\quad \text{ in }\, C^0_{loc}(\R^N).
 \]
 In particular,
 \[
 \psi(0)=0,\quad \nabla\psi(0)=0.
 \]
 By the mean value formula, we have the locally uniform limits
 \[
 \begin{aligned}
 \delta_j f&\to\dot f=(q-1)Au^{q-2}\phi+u^{q-1}\dot A,\\
 \delta_j g&\to\dot g=(p-1)Bv^{p-2}\psi+v^{p-1}\dot B,\\
 \delta_j(u^q)&\to qu^{q-1}\phi,\quad
 \delta_j(v^p)\to pv^{p-1}\psi.
 \end{aligned}
 \]

 \textbf{Step 5.} Constants in the limiting equations.

 For
 \[
 (H,W)\in\{(u,g),(v,f),(A,u^q),(B,v^p)\},
 \]
 write $H=\mathcal T*W$, where
 $(\mathcal T,\sigma)=(\G,n)$ or $(\K,\mu)$.
 By \eqref{plus},
 $\delta_j H-\mathcal T*\delta_j W$ is a nonnegative constant.
 Denote the limits from Step 4 by $\dot H,\dot W$.

 By \eqref{iso:low}, $\delta_j W+CW\geq0$.
 Fatou's lemma yields
 \[
 \mathcal T*(\dot W+CW)
 \leq\liminf_{j\to\infty}\mathcal T*(\delta_j W+CW)
 \leq\dot H+CH.
 \]
 Therefore $\mathcal T*\dot W$ converges absolutely and
 \[
 \dot H-\mathcal T*\dot W\geq0.
 \]

 Subtract the equations at $x$ and $0$.
 For $|x|\leq S$ and $R>2S+2$, the mean value theorem and
 \eqref{iso:tail} imply
 \[
 \int_{\R^N\setminus\overline{B_R}}
 |\mathcal T(x-y)-\mathcal T(-y)|\,|\delta_j W(y)|\dd y
\leq\frac{CS}{R}
 \int_{\R^N}\frac{|\delta_j W(y)|}{(1+|y|)^\sigma}\dd y
 \leq\frac{C'S}{R}.
 \]
 On $B_R$, we can pass to the limit by local uniform convergence.
 Letting $j\to\infty$ and then $R\to\infty$, we obtain
 \[
 \dot H(x)-\dot H(0)
 =(\mathcal T*\dot W)(x)-(\mathcal T*\dot W)(0).
 \]
 Thus $\dot H-\mathcal T*\dot W$ is constant.

 For $(H,W)=(u,g),(v,f),(A,u^q),(B,v^p)$, denote these
 nonnegative constants by $c_u,c_v,k_u,k_v$, respectively.
 Substituting the limits from Step 4 into the four equations
 we obtain \eqref{ang:eq}.

 \textbf{Step 6.} Using the conditions at the origin.

 By \eqref{iso:low},
 \[
 \phi\geq-Cu,\quad \psi\geq-Cv.
 \]
 Proposition \ref{ang:main} implies
 $c_u=c_v=k_u=k_v=0$ and states that $(\phi,\psi)$ is a
 linear combination of the pairs in \eqref{ang:directions}.
 In particular,
 \[
 \psi=a_0(\beta v+x\cdot\nabla v)+b\cdot\nabla v,
 \quad a_0\in\R,\quad b\in\R^N.
 \]
 Since $v$ is radial and $-\Delta v=f$,
 \[
 \nabla v(0)=0,\quad D^2v(0)=-\frac{f(0)}{N}\mathrm{Id}.
 \]
 Using the limits in Step 4 and $v(0)=1$, we obtain
 \[
 0=\psi(0)=a_0\beta,\quad
 0=\nabla\psi(0)=-\frac{f(0)}{N}b.
 \]
 Since $\beta,f(0)>0$, we have $a_0=0$ and $b=0$.
 Hence \eqref{ang:directions} and \eqref{ang:eq} imply
 \[
 \phi=\psi=0,\quad \dot f=0.
 \]

 For fixed $R>0$, Step 4 and $\min_{\overline{B_R}}f>0$ imply
 \[
 (\delta_j f)_-\leq o_j(1)f\quad\text{ on }\, B_R.
 \]
 On $\R^N\setminus B_R$, \eqref{iso:low} implies
 $(\delta_j f)_-\leq Cf$.
 By the definition of $\var_j$, \eqref{plus} and \eqref{iso:outer},
 \[
 \begin{aligned}
 1&=\sup_{x\in\R^N}\frac{(\delta_j v)_-(x)}{v(x)}\\
 &\leq\sup_{x\in\R^N}\frac{1}{v(x)}
 \int_{\R^N}\G(x-y)(\delta_j f)_-(y)\dd y\\
 &\leq o_j(1)+C\int_R^\infty s^{N-1}f(s)\dd s.
 \end{aligned}
 \]
 Letting $j\to+\infty$ and then $R\to+\infty$ yields a contradiction,
 since $f\in L^1(\R^N)$.
\end{proof}

\section{Rescaling and local energy estimates}\label{compact}
	\subsection{Limits of rescaled solutions}
	
	Following \cite{GNTW2026}, we set
	\be \label{sel:m}
	M(x)=\sqrt{\frac{-\Delta u(x)}{u(x)}}+\sqrt{\frac{-\Delta v(x)}{v(x)}},\quad\forall\, x\in\R^N.
	\ee
By \eqref{plus}, $-\Delta u=g$ and $-\Delta v=f$, so $M>0$.
For $a,b,r>0$, replacing $(u,v)$ by $(au(y+rx),bv(y+rx))$
changes $M(x)$ to $rM(y+rx)$.
	
	To choose a center, we use the doubling argument of Pol\'a\v{c}ik, Quittner and Souplet \cite{PQS2007}. Given $z\in\R^N$ and $j>0$, one can find $y\in\R^N$ satisfying
	\be \label{sel:double}
	M(y)\geq M(z),\quad |y-z|\leq\frac{2j}{M(z)},\quad M(x)\leq 2M(y)\quad \text{ for }\, |x-y|<\frac{j}{M(y)}.
	\ee

The next lemma shows when the scaling \eqref{intro:dilation} alone suffices.
	
	\begin{lem}\label{limit}
Let $(u_j,v_j)$ be positive classical solutions of \eqref{plus} with
$\beta_{q,j},\beta_{p,j}\geq0$, and let $M_j$ be as in \eqref{sel:m}.
For each $j\in\N$, we choose $y_j$ by \eqref{sel:double} with $M=M_j$
and $z=z_j\in\R^N$. We set $l_j=1/M_j(y_j)$ and
\[
 \begin{aligned}
 \widetilde u_j(x)&=l_j^\alpha u_j(y_j+l_jx),&
 U_j(x)&=\frac{\widetilde u_j(x)}{\widetilde u_j(0)},\\
 \widetilde v_j(x)&=l_j^\beta v_j(y_j+l_jx),&
 V_j(x)&=\frac{\widetilde v_j(x)}{\widetilde v_j(0)}.
 \end{aligned}
\]
		After passing to a subsequence, we have
		\[
		(U_j,V_j)\to(u,v)\quad \text{ in }\, C^2_{loc}(\R^N),
		\]
		where $u,v>0$, $u(0)=v(0)=M(0)=1$ and $M\leq 2$ in $\R^N$. For some $\beta_q,\beta_p,d_q,d_p\geq0$, the limit satisfies
\be\label{mix}
 u(x)=\int_{\R^N}\G(x-y)g(y)\dd y,\quad
 v(x)=\int_{\R^N}\G(x-y)f(y)\dd y
\ee
for any $x\in\R^N$, where
\[
\begin{gathered}
 g(x)=-\Delta u(x)=B(x)v(x)^{p-1},\quad
 f(x)=-\Delta v(x)=A(x)u(x)^{q-1},\\
 B(x)=\beta_p+d_p K_{\mu,p}^v(x),\quad
 A(x)=\beta_q+d_q K_{\mu,q}^u(x).
\end{gathered}
\] When $d_p=0$ or $d_q=0$, we omit the corresponding
		integral, which need not be finite. In \eqref{mix}, $A(x),B(x)\in(0,+\infty)$ and
		$u,v,f,g$ are bounded in $\R^N$.
		
If $d_q,d_p>0$, then on the same subsequence
$(\widetilde u_j,\widetilde v_j)$ converges in $C^2_{loc}(\R^N)$
to a solution of \eqref{plus}, possibly with different nonnegative
constants. Again $M(0)=1$ and $M\leq2$ in $\R^N$ for the limiting pair.
For $(\widetilde u_j,\widetilde v_j)$, the potentials in \eqref{plus} are
\[
 \widetilde A_j=l_j^{\hmu}\beta_{q,j}+K_{\mu,q}^{\widetilde u_j},\quad
 \widetilde B_j=l_j^{\hmu}\beta_{p,j}+K_{\mu,p}^{\widetilde v_j}.
\]
Together with the potentials in \eqref{sy:P} for the same pair, $\widetilde A_j,\widetilde B_j$ converge
in $C^1_{loc}(\R^N)$ to the corresponding potentials of the limit.
		\end{lem}
		
		\begin{proof}The proof is divided into the following steps.
        
		\textbf{Step 1.} Local estimates.
		
By \eqref{sel:m} and \eqref{sel:double}, we obtain
\[
 \frac{-\Delta U_j(x)}{U_j(x)},\frac{-\Delta V_j(x)}{V_j(x)}\in[0,4],\quad\forall\,   |x|<j.
\]
Since $U_j(0)=V_j(0)=1$, Harnack's inequality yields
$U_j(x),V_j(x)\in[C_S^{-1},C_S]$ on $B_{2S}$, $S\in[1,j/4)$.
By interior $W^{2,s}(B_S)$ estimates with $s>N$, a subsequence converges
in $C^1_{loc}(\R^N)$ to a positive pair $(u,v)$.

For the separately normalized pair $(U_j,V_j)$, we write
\eqref{plus} as
\begin{gather}
 -\Delta V_j=\widehat A_j U_j^{q-1},\quad
 \widehat A_j=l_j^{\hmu}\beta_{q,j}
 \frac{\widetilde u_j(0)^{q-1}}{\widetilde v_j(0)}
 +d_{q,j}K_{\mu,q}^{U_j},
 \label{sel:cq}\\
 -\Delta U_j=\widehat B_j V_j^{p-1},\quad
 \widehat B_j=l_j^{\hmu}\beta_{p,j}
 \frac{\widetilde v_j(0)^{p-1}}{\widetilde u_j(0)}
 +d_{p,j}K_{\mu,p}^{V_j},
 \label{sel:cp}
\end{gather}
where
\[
 d_{q,j}=\frac{\widetilde u_j(0)^{2q-1}}{\widetilde v_j(0)},
 \quad
 d_{p,j}=\frac{\widetilde v_j(0)^{2p-1}}{\widetilde u_j(0)}.
\]
Evaluating \eqref{sel:m} at $x=0$ and restricting the integrals in
\eqref{sel:cq}--\eqref{sel:cp} to $B_1$, we find
\[
 \sqrt{\widehat A_j(0)}+\sqrt{\widehat B_j(0)}=1,\quad
 cd_{q,j}\leq\widehat A_j(0),\quad cd_{p,j}\leq\widehat B_j(0).
\]
After passing to a further subsequence, $\widehat A_j(0)$ and $\widehat B_j(0)$
converge, with $d_{q,j}\to d_q$ and $d_{p,j}\to d_p$ as well.

\textbf{Step 2.} Limits of the potentials.

For $R>2S$, we split the integral in \eqref{sel:cq} using $\eta_R$
from \eqref{sy:errors}. Differentiating $\eta_R U_j^q$ in the
convolution proves convergence of the local part in $C^1(\overline B_S)$,
since $\mu<N$. On $B_S$ the gradient of the remaining part has magnitude at most
\[
 Cd_{q,j}\int_{\R^N\setminus\overline{B_R}}|y|^{-\mu-1}U_j(y)^q\dd y
 \leq CR^{-1}\widehat A_j(0)\leq C/R.
\]
Thus $\nabla\widehat A_j$ is uniformly Cauchy on $B_S$. Since
$\widehat A_j(0)$ converges, $\widehat A_j\to A$ in $C^1_{loc}(\R^N)$.

For $d_q>0$, Fatou's lemma implies
$\beta_q:=A(0)-d_q K_{\mu,q}^{u}(0)\geq0$.
For $x\in B_S$, the term with $1-\eta_R$ in
$\widehat A_j(x)-\widehat A_j(0)$ has absolute value at most $CS/R$.
Letting $j\to\infty$ and then $R\to\infty$, we obtain
\[
 A(x)=
\left\{\begin{aligned}
 &\beta_q+d_q K_{\mu,q}^{u}(x)&& \text{ if }\,d_q>0,\\
 &A(0)=\beta_q&& \text{ if }\,d_q=0.
 \end{aligned}\right.
\]
An analogous argument for \eqref{sel:cp} proves the formula for $B$ in \eqref{mix}.
Interior Schauder estimates imply convergence in $C^2_{loc}(\R^N)$, so
\eqref{sel:m}--\eqref{sel:double} imply $M(0)=1$ and $M\leq2$.

\textbf{Step 3.} Positivity and the Newtonian representation.

No positive function $w$ on $\R^N$ satisfies $-\Delta w\geq c>0$,
since its spherical mean would satisfy
$\overline w(r)\leq w(0)-cr^2/(2N)$.
If $A(x_0)=0$, then $\beta_q=d_q=0$, so $v\equiv1$ by Liouville's
theorem. Since $K_{\mu,p}^{v}(0)=\infty$ for $v\equiv1$ and $\mu<N$, finiteness of
$B(0)$ implies $d_p=0$. Now \eqref{sel:m} at $x=0$ yields $B\equiv1$
and $-\Delta u=1$, a contradiction.
Hence $A>0$ and, by symmetry, $B>0$.

Green's formula on expanding balls
shows that $u-\G*g$ and $v-\G*f$ are nonnegative constants.
If $u-\G*g=c>0$, then $u\geq c$, hence
\[
 A(0)=\infty\quad(d_q>0),\quad
 -\Delta v\geq\beta_q c^{q-1}>0\quad(d_q=0).
\]
Thus $u=\G*g$ and, by symmetry, $v=\G*f$.
		
		\textbf{Step 4.} Global estimates.
		
		To estimate $g$ and $f$ from below, we set
\be\label{sel:powers}
 r_p=p-1+p\ind_{\{d_p>0\}},\quad r_q=q-1+q\ind_{\{d_q>0\}}.
\ee
Since $M\leq2$, Harnack's inequality on $B_2(x)$ implies
$\inf_{B_1(x)}v\geq cv(x)$. For $d_p>0$, integration over $B_1(x)$
in \eqref{mix} yields $B(x)\geq cv(x)^p$. For $d_p=0$, $B=\beta_p>0$.
Applying the same argument to $A$ and using \eqref{sel:m}, we obtain
\be\label{sel:global}
 g(x)\in[cv(x)^{r_p},4u(x)],\quad f(x)\in[cu(x)^{r_q},4v(x)].
\ee
Combining the two estimates in \eqref{sel:global}, we find
$g(x)\in[cu(x)^{r_pr_q},4u(x)]$ and $f(x)\in[cv(x)^{r_pr_q},4v(x)]$.
If $r_pr_q<1$, then $\inf_{\R^N}u>0$ and $-\Delta u\geq c'>0$,
contrary to Step 3. If $r_pr_q=1$, we multiply $-\Delta u\geq cu$
by the positive first Dirichlet eigenfunction on $B_R$ and integrate.
Since the outward normal derivative of the eigenfunction is negative,
Green's formula yields $c\leq\lam_1(B_R)=R^{-2}\lam_1(B_1)\to0$ as
$R\to\infty$. Hence $r_pr_q>1$, so $u,v$ are bounded, as are $f,g$
by \eqref{sel:global}.

\textbf{Step 5.} The critical scaling.

Suppose $d_q,d_p>0$. Taking logarithms in \eqref{sel:cq}--\eqref{sel:cp}
and using $(2q-1)(2p-1)-1>0$, we obtain
$\widetilde u_j(0)\to X>0$ and $\widetilde v_j(0)\to Y>0$.
By definition of $U_j,V_j$,
$(\widetilde u_j,\widetilde v_j)\to(Xu,Yv)$ in $C^2_{loc}(\R^N)$.
By Step 2 and $X^{2q-1}=d_qY$, we find
\[
 \widetilde A_j=\frac{\widetilde v_j(0)}{\widetilde u_j(0)^{q-1}}\widehat A_j
 \to YX^{1-q}\beta_q+K_{\mu,q}^{Xu}\quad\text{ in }\,  C^1_{loc}(\R^N).
\]
Similarly, $\widetilde B_j\to XY^{1-p}\beta_p+K_{\mu,p}^{Yv}$.
Thus $(Xu,Yv)$ solves \eqref{plus} by \eqref{mix}, with $M$ unchanged
by \eqref{sel:m}.

For \eqref{sy:P}, as in Step 2, we differentiate the cutoff density
$\eta_R\widetilde u_j^q$ in the local convolution, using $\ellmu<N$. To estimate the remaining
integral, we take $|x|\leq S$ and $S\in[1,R/2)$. Then we have
\[
 \int_{\R^N\setminus\overline{B_R}}(\cL(x-y)+|\nabla\cL(x-y)|)\widetilde u_j(y)^q\dd y
 \leq CR^{\mu-\ellmu}\widetilde A_j(0)\leq CR^{\mu-\ellmu}.
\]
Since $\ellmu>\mu$ and the same estimate holds for $\widetilde v_j^p$,
the auxiliary potentials converge in $C^1_{loc}(\R^N)$ without additional constants.
\end{proof}
	
	\subsection{Energy estimates on balls}\label{balls:mass}
	
We consider a solution $(u,v)$ of \eqref{mix} with $u,v,A,B>0$, $A,B$ finite and
$M\leq2$ on $\R^N$. By Step 4 of the proof of Lemma \ref{limit},
$r_pr_q>1$ for the exponents in \eqref{sel:powers}, and \eqref{sel:global} holds.
We choose $\sigma,\tau$ to satisfy
\[
 r_p\tau-\sigma=2+(N-\mu)\ind_{\{d_p>0\}},\quad
 r_q\sigma-\tau=2+(N-\mu)\ind_{\{d_q>0\}}.
\]
Since $r_pr_q>1$, all entries of the inverse matrix are positive, so
$\sigma,\tau>0$. For $d_p>0$, integration over $B_t(z)$ in \eqref{mix}
yields $B(x)\geq ct^{N-\mu}(\inf_{B_t(z)}v)^p$ for $x\in B_t(z)$.
For $d_p=0$, $B=\beta_p>0$. Restricting the remaining integrals
in \eqref{mix} to $B_t(z)$, we obtain
	\[
	t^\sigma\inf_{B_t(z)}u
	\geq c\Big(t^\tau\inf_{B_t(z)}v\Big)^{r_p}
	\geq c\Big(t^\sigma\inf_{B_t(z)}u\Big)^{r_pr_q}.
	\]
Hence $t^\sigma\inf_{B_t(z)}u+t^\tau\inf_{B_t(z)}v\leq C$.
For distinct $x,y\in B_t(z)$, $\G(x-y)\geq ct^{-n}$, so \eqref{mix} implies
\be\label{mixmass}
 \int_{B_t(z)}g(x)\dd x\leq Ct^n\inf_{B_t(z)}u\leq Ct^{n-\sigma},\quad
 \int_{B_t(z)}f(x)\dd x\leq Ct^n\inf_{B_t(z)}v\leq Ct^{n-\tau}.
\ee
Since the integrals in \eqref{mixmass} are positive and nondecreasing
in $t$, letting $t\to\infty$ shows $\sigma,\tau\leq n$.
We set
	\be \label{sel:delta}
	\delta=\sigma+\tau-n.
	\ee
For $d_pd_q>0$, $(\sigma,\tau)=(\alpha,\beta)$ by \eqref{intro:ab}
and $\delta=0$. For $d_pd_q=0$, we claim $\delta>0$.
Otherwise $\sigma+\tau\leq n$ and
	\[
	q\sigma-\frac{(N-\hmu)(\sigma+\tau)}{n}=\left\{
	\begin{aligned}
		&\frac{N+2-\mu}{2}\Big(1-\frac{\sigma+\tau}{n}\Big)\geq 0 && \text{ if }\, d_q>0,\\
		&2-(2-\hmu)\frac{\sigma+\tau}{n}>0 && \text{ if }\, d_q=0.
	\end{aligned}
	\right.
	\]
An analogous inequality holds for $p\tau$. Since $d_pd_q=0$, at least
one inequality is strict. Dividing by $q$ and $p$ and adding, we obtain
a contradiction to \eqref{curve}.

Following \cite{GNTW2026}, we define
\be\label{sel:measures}
\begin{gathered}
 \dd\Pi(x,y)=f(x)\G(x-y)g(y)\dd x\dd y,\\
 \dd\nu_q(x,y)=d_q u(x)^q\K(x-y)u(y)^q\dd x\dd y,\\
 \dd\nu_p(x,y)=d_p v(x)^p\K(x-y)v(y)^p\dd x\dd y.
\end{gathered}
\ee
By \eqref{mix} and Tonelli's theorem, $\Pi$ has marginal densities
$m_q,m_p$ in $x,y$, respectively. For $\nu_q$ each marginal has density
$m_q-\beta_qu^q$, and for $\nu_p$ each has density $m_p-\beta_pv^p$.
Thus for
$\mathcal A_R=(B_R\times\R^N)\cup(\R^N\times B_R)$, we have
	\[ \max\{\Pi(\mathcal A_R),\nu_q(\mathcal A_R),\nu_p(\mathcal A_R)\}\leq 2\E(R). \]
	
For fixed $C_0>0$,
all $R>0$ and $\rho\in(0,1]$, we claim
	\be \label{pi:far}
	\Pi\{(x,y)\in\mathcal A_{C_0R}:|x-y|>\rho R\}
	\leq CR^{-\delta}(\rho^{-\sigma}+\rho^{-\tau}).
	\ee
Indeed, summing \eqref{mixmass} over $|x-y|\in(2^j\rho R,2^{j+1}\rho R]$, $j\geq0$, we find
\[
 \int_{\R^N\setminus\overline{B_{\rho R}(x)}}\G(x-y)g(y)\dd y
 \leq C\sum_{j=0}^\infty(2^j\rho R)^{-\sigma}\leq C(\rho R)^{-\sigma}.
\]
Integration against $f$ on $B_{C_0R}$ contributes at most
$C(\rho R)^{-\sigma}R^{n-\tau}=C\rho^{-\sigma}R^{-\delta}$ by
\eqref{mixmass}--\eqref{sel:delta}. Interchanging $f$ and $g$
accounts for the second term in \eqref{pi:far}.

To compare energies at different radii, we choose
$\gamma_0\in(\max\{n-\sigma,n-\tau\},N-1)$ and set
	\be \label{gauss:size}
	\envM(R)=\sup_{T\geq R}\Big(\frac{R}{T}\Big)^{\gamma_0}(1+\E(T))\quad \text{ for }\, R\geq 1.
	\ee
	Since $u,v$ are bounded, \eqref{mixmass} yields $\E(T)\leq C(T^{n-\sigma}+T^{n-\tau})$, so $\envM(R)<\infty$. Writing $T=sR$ in \eqref{gauss:size} and using monotonicity of $\E$, we obtain
	\be \label{half:envelope}
	1+\E(R)\leq \envM(R)\leq \envM(S)\leq\Big(\frac{S}{R}\Big)^{\gamma_0} \envM(R)\quad \text{ for }\, S\geq 1,\ R\in[1,S].
	\ee
	
	For any fixed $R\geq 1$, we set
	\[
	\envM=\envM(R),\quad \rho=(R^\delta \envM)^{-\frac{1}{4N}}.
	\]
	With $R^{-\delta}=\envM\rho^{4N}$ and $\sigma,\tau\in(0,N-2]$, \eqref{pi:far} becomes
	\[
	\Pi\{(x,y)\in\mathcal A_{C_0R}:|x-y|>\rho R\}\leq C\envM\rho.
	\]
	
	An analogous estimate for $\nu_p+\nu_q$ also accounts for the constant terms in \eqref{mix}.
	\begin{prop}\label{gauss:prop}
		Let $(u,v)$ be a positive classical solution of \eqref{mix} with $\beta_q,\beta_p,d_q,d_p\geq0$,
finite positive potentials and $M\leq 2$ in $\R^N$. For some $C,\var>0$ independent of $R$, we have
		\be \label{gauss:target}
		\int_{B_{4R}}(\beta_q u(x)^q+\beta_p v(x)^p)\dd x+(\nu_p+\nu_q)\{(x,y)\in B_{4R}\times\R^N:|x-y|>R\rho^\var\}\leq C\envM\rho^\var
		\ee
		for any $R\geq 1$. In particular, $d_q,d_p>0$ in Lemma \ref{limit}.
	\end{prop}

	\subsection{Estimates with Gaussian kernels}\label{app:height}\label{sec:far}
	
	To prove Proposition \ref{gauss:prop}, we use the Gaussian representation of the kernels and the comparison argument of \cite{GNTW2026}.

For $t>0$ and $h\geq0$, we take $\mathsf M,E_1,E_2,\ldots$ to be mutually
independent random variables, with $\mathsf M$ Poisson of mean $h/t$
and each $E_i$ exponential of mean $t$. We write $Z=\sum_{i=1}^{\mathsf M}E_i$.
Let $Y$ be Gaussian with mean zero and variance $t$, independent of
$(\mathsf M,E_1,E_2,\ldots)$. We denote their joint law by
$\mathbb P_{t,h}$ and expectation by $\mathbb E_{t,h}$.
For bounded or nonnegative measurable $H$, we set
$(\mathcal B_tH)(h)=\mathbb E_{t,h}[H(Z)]$, with $Z=0$ if $\mathsf M=0$.
For $a\geq0$, conditioning on $\mathsf M$ yields
	\be \label{eq:lift-transform}
	\mathcal B_t(e^{-a\,\cdot})(h)=e^{-\frac{h}{t}}\sum_{j=0}^\infty\frac{\Big(\frac{h}{t}\Big)^j}{j!}(1+at)^{-j}=e^{-\frac{ah}{1+at}}.
	\ee
	
	For bounded measurable $F$ on $\R\times[0,+\infty)$, we define
	\be \label{eq:combined-average}
	(P_tF)(s,h)=\mathbb E_{t,h}[F(s+Y,Z)]=\int_\R\frac{e^{-\frac{y^2}{2t}}}{\sqrt{2\pi t}}(\mathcal B_t[F(s+y,\cdot)])(h)\dd y.
	\ee
We set $P_0F=F$ and $\mathcal B_0H=H$.
	\begin{lem}\label{lem:propagation}
		Let $F$ be positive, bounded and continuous on $\R\times[0,+\infty)$, and nonincreasing in $h$. Suppose
		\[
		(s,\zeta)\mapsto\ln F\Big(s,\zeta-\frac{s^2}{2}\Big)
		\]
		is convex in $\{(s,\zeta):\zeta\geq s^2/2\}$. Then $P_tF$ has the same properties for any $t>0$.
	\end{lem}
	\begin{proof}
	The proof can be found in Appendix \ref{app:technical}.
	\end{proof}

To compare averages at two points, we use the identity
\[
 t\pa_h\mathbb P_{t,h}(\mathsf M=j)
 =\mathbb P_{t,h}(\mathsf M=j-1)-\mathbb P_{t,h}(\mathsf M=j),\quad j\in\N_0.
\]
Here $\mathbb P_{t,h}(\mathsf M=-1)=0$.
For bounded $H$, the differentiated series converges locally uniformly.
With $Z_1=Z+E_{\mathsf M+1}$, we obtain
	\be \label{eq:poisson-diff}
	\pa_h(\mathcal B_tH)(h)=\frac{1}{t}\mathbb E_{t,h}[H(Z_1)-H(Z)].
	\ee
We write $F_x(h)=F(x,h)$ and $F(x)=F(x,0)$.
At $h=0$, $\pa_h$ denotes the right derivative. For $F,G$ as in
Lemma \ref{lem:propagation}, $Z_1\geq Z$ and \eqref{eq:poisson-diff} imply
	\[
	-\pa_h\Big(\mathcal B_{\frac{1}{\kappa}}G_y\Big)(h)\in[0,\kappa G_y(0)]\quad \text{ for }\, \kappa>0.
	\]
	
	For $\kappa>0$, we define
	\be \label{eq:height-pair}
	J_\kappa(F_x,G_y)=\int_0^\infty F(x,h)\Big[-\pa_h\Big(\mathcal B_{\frac{1}{\kappa}}G_y\Big)(h)\Big]\dd h.
	\ee
Monotonicity in $h$ and $(\mathcal B_{1/\kappa}G_y)(0)=G(y,0)$
imply $J_\kappa(F_x,G_y)\in[0,F(x,0)G(y,0)]$.
After symmetrization, a sharper integral estimate involves $|x-y|$.
\begin{lem}\label{lem:edge}
	Let $F,G$ satisfy the hypotheses of Lemma \ref{lem:propagation}. For $\kappa>0$, we set $k_\kappa(x,y)=e^{-\kappa(x-y)^2/2}$. Then for any $0\leq\varphi\in C_c^2(\R)$, we have
	\begin{align}
		&\,\iint_{\R^2}k_\kappa(x,y)\varphi(x)[J_\kappa(F_x,G_y)+J_\kappa(G_y,F_x)]\dd x\dd y\notag\\
		\leq&\,\iint_{\R^2}k_\kappa(x,y)F(x,0)G(y,0)
		\Big(\kappa(x-y)^2\varphi(x)+2|x-y|\,|\varphi'(x)|+\frac{|\varphi''(x)|}{\kappa}\Big)\dd x\dd y.
		\label{eq:edge}
	\end{align}
\end{lem}
\begin{proof}
The proof can be found in Appendix \ref{app:technical}.
\end{proof}

In \eqref{eq:edge}, $\kappa(x-y)^2$ cannot be replaced by $c\kappa(x-y)^2$ with $c<1$.

To extend \eqref{mix} to $h>0$, we write $L(x)=c_L|x|^{-\gamma}$
for $(L,\gamma)=(\G,n)$ or $(\K,\mu)$. The gamma integral yields
	\be \label{ht:freq}
	\dd\lam _L(\kappa)=\frac{c_L\kappa^{\frac{\gamma}{2}-1}}{2^{\frac{\gamma}{2}}\Gamma(\frac{\gamma}{2})}\dd \kappa,\quad
	L(x)=\int_0^\infty e^{-\frac{\kappa|x|^2}{2}}\dd\lam _L(\kappa)\quad \text{ for }\, x\neq 0.
	\ee
	For $x\neq y$, normalizing \eqref{ht:freq} at $x-y$ defines a probability measure on $(0,+\infty)$,
	\[
	\dd\mathbb P^L_{\kappa\mid x,y}(\kappa)=\frac{e^{-\frac{\kappa|x-y|^2}{2}}}{L(x-y)}\dd\lam _L(\kappa).
	\]
As in \cite[(4.2)]{GNTW2026}, the law of $X=\kappa|x-y|^2$ is
independent of $x,y$. Its density and the expectation of $X^b$ are
	\be \label{ht:law}
	\frac{t^{\frac{\gamma}{2}-1}e^{-\frac{t}{2}}}{2^{\frac{\gamma}{2}}\Gamma(\frac{\gamma}{2})}\quad \text{ for }\, t>0,\quad
	\mathbb E^L_{\kappa\mid x,y}[X^b]=2^b\frac{\Gamma(\frac{\gamma}{2}+b)}{\Gamma(\frac{\gamma}{2})}\quad \text{ for }\, b>-\frac{\gamma}{2}.
	\ee
In particular, $\mathbb E^L_{\kappa\mid x,y}[X]=\gamma$.
	
	For a nonnegative measurable function $F$ on $\R^N\times[0,+\infty)$,
	we define
	\[
	(L^\uparrow F)(x,h)=\int_{\R^N}\int_0^\infty e^{-\frac{\kappa|x-y|^2}{2}}\Big(\mathcal B_{\frac{1}{\kappa}}F_y\Big)(h)\dd\lam _L(\kappa)\dd y.
	\]
By \eqref{ht:freq}, $(L^\uparrow F)(x,0)=(L*F(\cdot,0))(x)$.
If $F$ is nonincreasing in $h$, so is $L^\uparrow F$ by \eqref{eq:poisson-diff}
for $\min\{F,j\}$ and monotone convergence.
To obtain $m_q,m_p\to0$ as $h\to\infty$, we multiply each density by $e^{-\ell h}$.
	\begin{lem}\label{ht:extension}
		Let $u,v,f,g$ be positive, bounded and continuous on $\R^N$ and satisfy \eqref{mix} with $\beta_q,\beta_p,d_q,d_p\geq0$. Assume $A,B$ are finite, positive and continuous. For any $\ell>0$, $u,v,A,B,f,g$ admit positive continuous extensions to $\R^N\times[0,+\infty)$, nonincreasing in $h$ and satisfying
\be\label{ht:fields}
\left\{
\begin{aligned}
 u&=\G^\uparrow g,&
 v&=\G^\uparrow f,\\
 A&=\beta_q+d_q\K^\uparrow\rho_q,&
 B&=\beta_p+d_p\K^\uparrow\rho_p,
\end{aligned}
\right.
\ee
where
\[
 f=e^{-\ell h}Au^{q-1},\quad
 g=e^{-\ell h}Bv^{p-1},\quad
 \rho_q=e^{-\ell h}u^q,\quad
 \rho_p=e^{-\ell h}v^p.
\]
As in \eqref{mix}, we omit the integral for $i=p,q$ if $d_i=0$.
The identities $g=-\Delta u$ and $f=-\Delta v$ in \eqref{mix} refer to $h=0$.
On each line $x=x_0+s\ve$ with $|\ve|=1$ and $x_0\perp\ve$,
$f,g,\rho_q,\rho_p$ satisfy the hypotheses of Lemma \ref{lem:propagation}
in $(s,h)$. Hence \eqref{eq:edge} applies to any pair of restrictions.
For $h\geq0$, we set $m_q=uf=A\rho_q$ and $m_p=vg=B\rho_p$.
For any fixed $x\in\R^N$, we take the derivatives in $h$ almost
everywhere on $(0,\infty)$ and obtain
	\be\label{ht:eq}
\begin{gathered}
 m_q(x,0)=\int_0^\infty
 \Big(\ell m_q(x,h)-qf(x,h)\pa_h u(x,h)
 -\rho_q(x,h)\pa_h A(x,h)\Big)\dd h,\\
 m_p(x,0)=\int_0^\infty
 \Big(\ell m_p(x,h)-pg(x,h)\pa_h v(x,h)
 -\rho_p(x,h)\pa_h B(x,h)\Big)\dd h.
\end{gathered}
\ee
		
For $(L,F,H)=(\G,f,g),(\G,g,f),(\K,\rho_q,\rho_q)$ or
$(\K,\rho_p,\rho_p)$, the integrals involving $\pa_h$ in
\eqref{ht:eq} can be evaluated via \eqref{eq:height-pair} as follows.
\be \label{ht:representation}
 \int_0^\infty F(x,h)(-\pa_h L^\uparrow H)(x,h)\dd h
 =\int_{\R^N}\int_0^\infty e^{-\frac{\kappa|x-y|^2}{2}}
 J_\kappa(F_x,H_y)\dd\lam _L(\kappa)\dd y.
\ee
For $L=\K$ and $F=H=\rho_i$, $i=p,q$, we multiply \eqref{ht:representation}
by $d_i$ and omit the identity if $d_i=0$.
	\end{lem}
	
	\begin{proof}
		\textbf{Step 1.} Construction by iteration.
		
For $W=u,v,A,B$, we start with $W^{[0]}(x,h)=W(x,0)\ind_{\{h=0\}}$,
using the values from \eqref{mix}. At each iteration of \eqref{ht:fields},
we compute $H^{[j]}$ for $H=f,g,\rho_q,\rho_p$ before updating $W^{[j+1]}$.
Positivity of the kernels, monotonicity in $h$ and $p,q>1$ yield
\[
 W^{[j]}(x,h)\leq W^{[j+1]}(x,h),\quad
 W^{[j]}(x,0)=W(x,0),\quad H^{[j]}(x,h)\leq e^{-\ell h}H(x,0)
\]
for $j\in\N_0$. Each iterate is nonincreasing in $h$ by
\eqref{eq:poisson-diff}. By monotone convergence, the limits solve \eqref{ht:fields}.

\textbf{Step 2.} Positivity and continuity at $h=0$.

Since $H^{[0]}(y,h)=0$ for $h>0$, only $\mathsf M=0$ contributes
to the first iteration. Hence we obtain
\[
 (L^\uparrow H^{[0]})(x,h)=\int_{\R^N}\int_0^\infty
 e^{-\kappa(\frac{|x-y|^2}{2}+h)}
 H(y,0)\dd\lam _L(\kappa)\dd y.
\]
In particular, $0<W^{[1]}(x,h)\leq W^{[j]}(x,h)\leq W(x,h)\leq W(x,0)$
for $j\geq1$. As $(x_i,h_i)\to(x,0)$, Fatou's lemma and continuity
of $W(\cdot,0)$ imply
\[
 W(x,0)\leq\liminf_{i\to\infty}W^{[1]}(x_i,h_i)
 \leq\limsup_{i\to\infty}W(x_i,h_i)\leq W(x,0).
\]

\textbf{Step 3.} Convexity on each line.

On $x=x_0+s\ve$, we set $\zeta=h+s^2/2$. Since
\[
 \frac{|x-y|^2}{2}+h=\zeta+s(x_0-y)\cdot\ve+\frac{|x_0-y|^2}{2}
\]
is affine in $(s,\zeta)$, we apply H\"older's inequality to the integral
in Step 2 to prove log-convexity of $W^{[1]}$. Products and positive
powers of log-convex functions are log-convex, as is
$e^{-\ell h}=e^{-\ell\zeta+\ell s^2/2}$. Hence $H^{[1]}$ is log-convex
by \eqref{ht:fields}.

We now assume log-convexity at step $j\geq1$. Here we write $H^{[j]}(s',h)$ for the
restriction to $y=y_0+s'\ve$, $y_0\perp\ve$. Then \eqref{eq:combined-average} yields
		\[
		\int_\R e^{-\frac{\kappa(s-s')^2}{2}}\Big(\mathcal B_{\frac{1}{\kappa}}[H^{[j]}(s',\cdot)]\Big)(h)\dd s'
		=\Big(\frac{2\pi}{\kappa}\Big)^{\frac{1}{2}}\Big(P_{\frac{1}{\kappa}}H^{[j]}\Big)(s,h).
		\]
By Step 1, $H^{[j]}$ is bounded. Continuity follows from convexity
of $\ln H^{[j]}$ for $h>0$ and from Step 2 at $h=0$.
Lemma \ref{lem:propagation} therefore applies. Integration against
$e^{-\kappa|x_0-y_0|^2/2}\dd\lam_L(\kappa)\dd y_0$ on
$(0,\infty)\times\ve^\perp$ and H\"older's inequality prove
log-convexity at step $j+1$ and hence in the limit.
Since $h+|x|^2/2=\zeta+|x_0|^2/2$
on each line, $\ln W$ is convex on every segment in the variables
$(x,h+|x|^2/2)$. In particular, $W$ is jointly continuous for $h>0$.

\textbf{Step 4.} Integration in $h$.

For fixed $x$ and $T>0$, $W(x,\cdot)$ is convex and continuous
on $[0,T]$ by Steps~2--3, hence absolutely continuous there.
From \eqref{ht:fields}, we have
\[
 -\pa_h m_q=\ell m_q-qf\pa_h u-\rho_q\pa_h A,\quad
 m_q(x,h)\leq e^{-\ell h}m_q(x,0).
\]
Integration over $(0,\infty)$ proves the first identity in \eqref{ht:eq}.
The second follows by symmetry.

For $h_1\in[0,h_2)$, \eqref{eq:poisson-diff} and Tonelli's theorem imply
\[
 (L^\uparrow H)(x,h_1)-(L^\uparrow H)(x,h_2)
=\int_{h_1}^{h_2}\int_{\R^N}\int_0^\infty
 e^{-\frac{\kappa|x-y|^2}{2}}
 \Big[-\pa_h\Big(\mathcal B_{\frac{1}{\kappa}}H_y\Big)(h)\Big]
 \dd\lam _L(\kappa)\dd y\dd h.
\]
Equality on each interval determines $-\pa_h(L^\uparrow H)$
almost everywhere. Multiplication by $F(x,h)$ and another application
of Tonelli's theorem yield \eqref{ht:representation} by \eqref{eq:height-pair}.
\end{proof}

For the extensions in Lemma \ref{ht:extension}, we choose
	\be \label{gauss:scales}
	\ell=\frac{1}{\rho R^2}.
	\ee
For each $R$, we choose a smooth cutoff $\eta\colon\R^N\to[0,1]$, equal to one on $B_{4R}$ and supported
in $B_{8R}$, with $R|\nabla\eta|+R^2|\nabla^2\eta|\leq C$.
For $|x-y|\leq\rho R$, $|\eta(x)-\eta(y)|\leq C\rho$.
For $|x-y|>\rho R$, we apply \eqref{pi:far}. Since $\Pi(\mathcal A_{8R})\leq C\envM$
by \eqref{half:envelope}, the marginal identities for \eqref{sel:measures} imply
	\be \label{gauss:balance}
	\Big|\int_{\R^N}\eta(x)(m_q(x,0)-m_p(x,0))\dd x\Big|
	\leq\iint_{\R^N\times\R^N}|\eta(x)-\eta(y)|\dd\Pi(x,y)\leq C\envM\rho.
	\ee
Only $\operatorname{supp}\eta\subset B_{8R}$ and $|\eta|+R|\nabla\eta|\leq C$
enter \eqref{gauss:balance}, so the estimate also holds for $\eta_R$ in \eqref{sy:errors}.

We begin with the terms $\ell m_q,\ell m_p$ in \eqref{ht:eq}.
	\begin{lem}\label{lem:damp}
		Under the assumptions of Proposition \ref{gauss:prop}, we extend $u,v,f,g$ as in Lemma \ref{ht:extension}, with $\ell$ as in \eqref{gauss:scales}. For the cutoff $\eta$ above and some $C>0$, $\var\in(0,1/4]$ independent of $R$, we have
		\be \label{gauss:damp}
		\ell\int_{\R^N}\eta(x)\int_0^\infty(m_q(x,h)+m_p(x,h))\dd h\dd x\leq C\envM\rho^\var.
		\ee
	\end{lem}
	\begin{proof}
	The proof can be found in Appendix \ref{app:technical}.
	\end{proof}

	For the $h$-derivatives in \eqref{ht:eq}, we apply \eqref{eq:edge} with
	\[
	(L,F,G)=(\G,f,g),\quad (\K,\rho_q,\rho_q),\quad (\K,\rho_p,\rho_p).
	\]
For $i=p,q$, we omit the term for $\rho_i$ if $d_i=0$. With
$\dd\omega(x,y)=L(x-y)F(x,0)G(y,0)\dd x\dd y$, we set
	\[
	\mathcal J_L(F,G)=\iint_{\R^N\times\R^N}\int_0^\infty e^{-\frac{\kappa|x-y|^2}{2}}
	[\eta(x)J_\kappa(F_x,G_y)+\eta(y)J_\kappa(G_y,F_x)]\dd\lam _L(\kappa)\dd x\dd y.
	\]
By \eqref{sel:measures}, $\omega=\Pi$ for $L=\G$ and $\omega=\nu_i/d_i$
for $L=\K$, $F=G=\rho_i$, $d_i>0$. Thus $\omega(\mathcal A_{8R})\leq C\envM$
by \eqref{half:envelope}. We claim
	\be \label{gauss:gain}
	\mathcal J_L(F,G)\leq\frac{\gamma}{N}\iint_{\R^N\times\R^N}\eta(x)\dd\omega(x,y)
	-c\iint_{\substack{x,y\in\R^N\\|x-y|>R\rho^{1/4}}}\eta(x)\dd\omega(x,y)+C\envM\rho^{\frac{1}{4}},
	\ee
	where $c>0$ and $C>0$ are independent of $R$.
	
For $\kappa<\ell\sqrt\rho=1/(\sqrt{\rho}\,R^2)$,
\eqref{eq:poisson-diff}--\eqref{eq:height-pair} and $F(x,h)\leq e^{-\ell h}F(x,0)$ imply
\[
 J_\kappa(F_x,G_y)\leq(\kappa/\ell)F(x,0)G(y,0)
 \leq\sqrt\rho\,F(x,0)G(y,0).
\]
Hence
$\kappa<\ell\sqrt\rho$ contributes at most $C\envM\sqrt\rho$ to $\mathcal J_L(F,G)$.

For $\kappa\geq\ell\sqrt\rho$, we replace $\eta(y)$ by $\eta(x)$.
By \eqref{gauss:scales}, $|\eta(x)-\eta(y)|\leq C|x-y|/R\leq C\rho^{1/4}\sqrt X$.
Since $J_\kappa(G_y,F_x)\leq F(x,0)G(y,0)$, \eqref{ht:law} with $b=1/2$
limits the error to $C\rho^{1/4}\omega(\mathcal A_{8R})$.
For $i=1,\ldots,N$, we apply \eqref{eq:edge} in $(x_i,y_i)\in\R^2$
and integrate against the Gaussian in $(x_j,y_j)_{j\in\{1,\ldots,N\}\setminus\{i\}}$.
The derivatives of $\eta$ satisfy
\[
 2|x_i-y_i||\pa_i\eta(x)|+\kappa^{-1}|\pa_{ii}\eta(x)|
 \leq C(\rho^{1/4}\sqrt X+\rho^{1/2})\ind_{B_{8R}}(x).
\]
We average over $i$ and use $\frac1N\sum_{i=1}^N\kappa(x_i-y_i)^2=X/N$. Hence \eqref{ht:law} yields
	\[
	\mathcal J_L(F,G)\leq\frac{1}{N}\iint_{\R^N\times\R^N}\eta(x)\mathbb E^L_{\kappa\mid x,y}[X\ind_{\{X\geq \ell\sqrt\rho\,|x-y|^2\}}]\dd\omega(x,y)+C\envM\rho^{\frac{1}{4}}.
	\]
For $|x-y|>R\rho^{1/4}$, \eqref{gauss:scales} implies
$\ell\sqrt\rho\,|x-y|^2>1$.
By \eqref{ht:law}, $\mathbb E^L_{\kappa\mid x,y}[X\ind_{\{X<1\}}]$
is positive and depends only on $\gamma\in\{n,\mu\}$, proving \eqref{gauss:gain}.

	\begin{proof}[Proof of Proposition \ref{gauss:prop}]
We multiply the identities in \eqref{ht:eq} by $\eta/q$ and $\eta/p$,
respectively, and integrate over $\R^N$. By \eqref{ht:representation},
the Newtonian terms sum to $\mathcal J_{\G}(f,g)$ after exchanging
$x,y$ in the second integral. By symmetry, the Hartree terms contribute
\[
 \frac{d_p}{2p}\mathcal J_{\K}(\rho_p,\rho_p)
 +\frac{d_q}{2q}\mathcal J_{\K}(\rho_q,\rho_q),
\]
where we omit any term with $d_i=0$, $i=p,q$.

Using the marginal densities in \eqref{sel:measures} and dropping
the nonpositive term for $\Pi$, we deduce from \eqref{gauss:damp}
and \eqref{gauss:gain} that
 \begin{align*}
 &\,\frac{\hmu}{N}\int_{\R^N}\eta(x)
 \Big(\frac{\beta_q u(x)^q}{q}+\frac{\beta_p v(x)^p}{p}\Big)\dd x
 +c\iint_{\substack{x,y\in\R^N\\|x-y|>R\rho^{1/4}}}\eta(x)\dd(\nu_p+\nu_q)(x,y)\\
 \leq&\,\int_{\R^N}\eta(x)\Big[\frac{n}{N}m_q(x,0)
 -\Big(1-\frac{\hmu}{N}\Big)\Big(\frac{m_q(x,0)}{q}+\frac{m_p(x,0)}{p}\Big)\Big]\dd x
 +C\envM(\rho^{1/4}+\rho^\var).
 \end{align*}
By \eqref{curve} and \eqref{gauss:balance}, the integral on the right equals
\[
 \frac{N-\hmu}{Np}\int_{\R^N}\eta(x)(m_q(x,0)-m_p(x,0))\dd x=O(\envM\rho).
\]
Now \eqref{gauss:target} follows from $\eta=1$ on $B_{4R}$ and
$\rho^{1/4}\leq\rho^\var$ for $\var\in(0,1/4]$.

We now suppose $d_q=0$. By \eqref{mix}, $m_q=\beta_q u^q$.
As shown in Section \ref{balls:mass}, $\delta>0$ in \eqref{sel:delta},
so $\rho\to0$ as $R\to\infty$. From \eqref{gauss:balance} with
$\eta_R$ and \eqref{gauss:target}, we obtain
\[
 \E(R)\leq 2\int_{B_{2R}}\beta_q u(x)^q\dd x+C\envM(R)\rho
 =o(\envM(R)).
\]
Since $\E(R)\geq\E(1)>0$, we also have $1+\E(R)=o(\envM(R))$.
For all large $R$, \eqref{gauss:size} and \eqref{half:envelope} would imply
\[
 \envM(R)\leq\frac12\sup_{T\geq R}\Big(\frac{R}{T}\Big)^{\gamma_0}\envM(T)
 \leq\frac12\envM(R),
\]
a contradiction. Thus $d_q>0$ and, by symmetry, $d_p>0$.
\end{proof}

For \eqref{plus}, $d_p=d_q=1$ and $\delta=0$, so we take
$\gamma_0\in(\max\{\alpha,\beta\},N-1)$ in \eqref{gauss:size}.
We combine \eqref{gauss:target}
with \eqref{sy:cut} to estimate $D(B_R)$.
\begin{lem}\label{half:main}
	Let $(u,v)$ be a positive classical solution of \eqref{plus} with $M\leq 2$ in $\R^N$. Then for some $\theta\in(0,1)$ and $C>0$, we have
	\be \label{powergain}
	D(B_R)\leq C\envM(R)^\theta\quad \text{ for }\, R\geq 1.
	\ee
\end{lem}
\begin{proof}
The proof can be found in Appendix \ref{app:technical}.
\end{proof}

	\section{Proof of Theorem \ref{main}}\label{sec:proof}
	
	We call $(u,v)$ radial if $u$ and $v$ are radially symmetric about the same point.
	
	\subsection{Local estimates for nonradial solutions}
	
	By Lemma \ref{limit} and Proposition \ref{gauss:prop}, rescaling may introduce constants $\beta_q,\beta_p$ in \eqref{plus}.
	
	\begin{lem}\label{rad:constant}
		Let $(u,v)$ be a positive classical solution of \eqref{plus}. If $u$ and $v$ are radially symmetric about the same point, then $\beta_q=\beta_p=0$.
	\end{lem}
	\begin{proof}
	The proof can be found in Appendix \ref{app:technical}.
	\end{proof}

For nonradial solutions, Proposition \ref{iso} leads to a uniform lower
estimate for $D$ on the balls in \eqref{sel:double}.
	
	\begin{lem}\label{gap}
		There exist $L_0\geq1$ and $\var>0$ depending only on $N,\mu,p,q$ with the following property. For any nonradial positive classical solution $(u,v)$ of \eqref{plus} and any $y\in\R^N$, if
		\[
		M(x)\leq 2M(y)\quad \text{ in }\, B_{\frac{L_0}{M(y)}}(y),
		\]
		then
		\[
		D\Big(B_{\frac{L_0}{M(y)}}(y)\Big)\geq\var .
		\]
	\end{lem}
	
\begin{proof}
By \eqref{sel:m} and \eqref{sy:D}, interchanging the components
does not change $M$ or $D$. Hence we may assume $p\leq q$. If the assertion fails,
there exist nonradial solutions $(u_j,v_j)$ and centers $y_j\in\R^N$
such that, for $l_j=1/M_j(y_j)$,
	\[
	M_j(x)\leq 2M_j(y_j)\quad \text{ in }\, B_{jl_j}(y_j),\quad D_{u_j,v_j}(B_{jl_j}(y_j))<\frac{1}{j}.
	\]
We use the given centers $y_j$ in Lemma \ref{limit}, since they already satisfy
\eqref{sel:double} with $z_j=y_j$. Since $d_p,d_q>0$ by
Proposition \ref{gauss:prop}, a subsequence of $(\widetilde u_j,\widetilde v_j)$
converges in $C^2_{loc}(\R^N)$ to a positive solution of \eqref{plus}.
Moreover, the potentials in \eqref{plus} and \eqref{sy:P} converge in $C^1_{loc}(\R^N)$.
For $S\in(0,j)$, Proposition \ref{sy:localized} implies
		\[
		D_{\widetilde u_j,\widetilde v_j}(B_S)\leq D_{\widetilde u_j,\widetilde v_j}(B_j(0))=D_{u_j,v_j}(B_{jl_j}(y_j))<\frac{1}{j}.
		\]
Lower semicontinuity implies $D(B_S)=0$ for any $S>0$ in the limit.
By Proposition \ref{sy:localized}, the limiting pair is radially symmetric
and strictly decreasing in the radius. By Lemma \ref{rad:constant},
$\beta_q=\beta_p=0$ for the limiting pair.

We denote the center of the limiting pair by $x_0$ and choose $x_j$ to be a maximum point
of $\widetilde v_j$ on $\overline{B_1(x_0)}$. Strict radial decrease and
uniform convergence imply $x_j\to x_0$, so $\nabla\widetilde v_j(x_j)=0$
for large $j$. Since $\lam_j=\widetilde v_j(x_j)^{-1/\beta}$ converges
to a positive number, uniqueness in Proposition \ref{cont:main} implies
\[
 (\lam_j^\alpha\widetilde u_j(x_j+\lam_j x),
  \lam_j^\beta\widetilde v_j(x_j+\lam_j x))
 \to(U,V)\quad\text{ in }\,  C^2_{loc}(\R^N).
\]
By Proposition \ref{iso}, the rescaled pair equals $(U,V)$ for all large $j$,
contrary to nonradiality.
\end{proof}
	
	\subsection{Radial symmetry under a boundedness assumption}
	
When $M$ is bounded, Lemma \ref{gap} and \eqref{powergain} limit the number of disjoint balls in $B_{2R}$ with $D\geq\var$.
	
	\begin{prop}\label{bounded:class}
		Let $(u,v)$ be a positive classical solution of \eqref{plus} with $M$ as in \eqref{sel:m}. If $M$ is bounded in $\R^N$, then $\beta_q=\beta_p=0$ and $(u,v)$ has the form \eqref{intro:orbit}.
	\end{prop}
	
\begin{proof}
By \eqref{intro:dilation} with $a=0$ and $\lam>0$ small, we may assume $M\leq2$.
By Step 4 in the proof of Lemma \ref{limit}, $u,v,f,g$ are bounded.
If $(u,v)$ is nonradial, we obtain a contradiction in two steps.

\textbf{Step 1.} A lower estimate for $D$.

Since $m_q=uf$ and $m_p=vg$, \eqref{sel:m} implies
		\be \label{end:density}
		m_q+m_p\leq M^2uv.
		\ee
For $L_0,\var$ as in Lemma \ref{gap}, we claim that some $C_1>0$
independent of $x\in\R^N$ and $t>0$ satisfies
		\be \label{detect}
		D\Big(B_{\frac{C_1}{t}}(x)\Big)\geq\var \quad \text{ if }\,(m_q+m_p)(x)>t^N.
		\ee
Indeed, if $M<1/s$ in $B_s(x)$, Harnack's inequality after dilation
and the estimates for the infima just before \eqref{mixmass} with $(\sigma,\tau)=(\alpha,\beta)$ imply
		\[
		u(x)\leq C\inf_{B_{\frac{s}{2}}(x)}u\leq Cs^{-\alpha},\quad
		v(x)\leq C\inf_{B_{\frac{s}{2}}(x)}v\leq Cs^{-\beta}.
		\]
By \eqref{end:density} and $\alpha+\beta+2=N$, we obtain
$(m_q+m_p)(x)\leq Cs^{-N}$. With $s=C_1/((1+3L_0)t)$ and
$C_1>(1+3L_0)C^{1/N}$, we have $Cs^{-N}<t^N$.
If $(m_q+m_p)(x)>t^N$, some $z\in B_s(x)$ must satisfy $M(z)\geq1/s$.
Applying \eqref{sel:double} with $j=L_0$, we find a center $y$ with
		\[
		|y-z|\leq 2L_0s,\quad \frac{L_0}{M(y)}\leq L_0s,\quad B_{\frac{L_0}{M(y)}}(y)\subset B_{(1+3L_0)s}(x)=B_{\frac{C_1}{t}}(x).
		\]
Lemma \ref{gap} on $B_{L_0/M(y)}(y)$ and monotonicity in \eqref{sy:D} prove \eqref{detect}.

\textbf{Step 2.} Growth of the local energy.

For $R\geq1$ and $t\geq C_1/R$, we choose a maximal disjoint family
of balls $B_{C_1/t}(x)$ centered in $B_R\cap\{m_q+m_p>t^N\}$.
Since $B_{C_1/t}(x)\subset B_{2R}$, \eqref{detect} and
Proposition \ref{sy:localized} limit the number of balls to
$D(B_{2R})/\var$. By maximality, every point of the superlevel set in
$B_R$ is within $2C_1/t$ of a center. Hence we obtain
\[
 |B_R\cap\{m_q+m_p>t^N\}|
 \leq Ct^{-N}D(B_{2R}).
\]
For $T\geq C_1$ large enough, $m_q+m_p\leq T^N$. Splitting the integral
over levels at $t=C_1/R$, we find
		\begin{align*}
			\E(R)=&\,N\int_0^T t^{N-1}|\{x\in B_R:m_q(x)+m_p(x)>t^N\}|\dd t\\
			\leq&\,|B_R|\Big(\frac{C_1}{R}\Big)^N+CD(B_{2R})\int_{\frac{C_1}{R}}^T\frac{\dd t}{t}\\
			\leq&\,C+CD(B_{2R})\ln(2+R).
		\end{align*}
By \eqref{powergain} and \eqref{half:envelope},
$D(B_{2R})\leq C\envM(2R)^\theta\leq C\envM(R)^\theta$. Hence we obtain
		\be \label{end:growth}
		1+\E(R)\leq C\envM(R)^\theta\ln(2+R)\quad \text{ for }\, R\geq 1,
		\ee
		where $\theta\in(0,1)$.
Applying \eqref{end:growth} at radius $sR$ and using \eqref{half:envelope},
we take the supremum over $s\geq1$ in \eqref{gauss:size} to obtain
\[
 \envM(R)^{1-\theta}\leq C\sup_{s\geq1}s^{-\gamma_0(1-\theta)}\ln(2+sR)
 \leq C\ln(2+R).
\]
Thus
		\[
		\E(R)\leq C(\ln(2+R))^{\frac{1}{1-\theta}}=o(R)\quad \text{ as }\, R\to+\infty.
		\]
		By Proposition \ref{sy:main}\textup{(ii)}, $(u,v)$ is radial, contrary to assumption. Lemma \ref{rad:constant} now implies $\beta_q=\beta_p=0$, and \eqref{intro:orbit} follows from Proposition \ref{cont:main}.
		\end{proof}
	
	\subsection{Removing the boundedness assumption}
	

\begin{lem}\label{app:representation}
Suppose that $(u,v)$ is a nonzero nonnegative classical solution of
\eqref{maineq}. Then
\[
u,v>0\quad\text{ in }\, \R^N,
\quad
K_{\mu,q}^u,K_{\mu,p}^v\in C^1_{loc}(\R^N).
\]
Moreover, the identities \eqref{intro:int} and \eqref{intro:tonelli} hold
without assuming that the total energy is finite.
\end{lem}

\begin{proof}
We first prove that both components are positive. Assume that
$u(x_0)=0$ for some $x_0\in\R^N$. Since $-\Delta u\geq0$, the strong
minimum principle gives $u\equiv0$. The first equation in
\eqref{maineq} then becomes
\[
K_{\mu,p}^v(x)v(x)^{p-1}=0,
\quad\forall\, x\in\R^N.
\]
If $v\not\equiv0$, then $K_{\mu,p}^v(x)>0$ for any $x\in \R^N$, which implies
$v\equiv0$. This contradicts the assumption that $(u,v)$ is nonzero.
Therefore, $u>0$ in $\R^N$. Interchanging $u$ and $v$ gives
$v>0$.

We next prove that $K_{\mu,q}^u$ is locally $C^1$. Fix $R>0$ and choose
$\chi\in C_c^\infty(B_{3R})$ such that $\chi\equiv1$ on $B_{2R}$.
Split the convolution into the part supported in $B_{3R}$ and the
remaining tail. For the first part, integration by parts after
differentiating $\chi u^q$, as in Step 2 of the proof of
Lemma~\ref{limit}, shows that it has continuous first derivatives in
$B_R$.

For the tail, if $x\in B_R$ and $|y|\geq2R$, then
\[
|\nabla\K(x-y)|\leq C_R|y|^{-\mu}.
\]
Also,
\[
\int_{\R^N}u(y)^q|y|^{-\mu}\,\d y
=K_{\mu,q}^u(0)<\infty.
\]
Thus dominated convergence applies to the tail, and we obtain
\[
K_{\mu,q}^u\in C^1_{loc}(\R^N).
\]

Now write $g=-\Delta u$. Applying Green's formula on expanding balls
and then letting the radius tend to infinity, we find that
$u-\G*g$ is a nonnegative harmonic function on $\R^N$. Liouville's
theorem gives
\[
u-\G*g=c
\]
for some constant $c\geq0$. If $c>0$, then $u\geq c$ everywhere, and
\[
K_{\mu,q}^u(0)
\geq c^q\int_{\R^N\setminus\overline{B_1}}|y|^{-\mu}\,\d y
=\infty,
\]
which is impossible. Hence $c=0$, so
\[
u=\G*g.
\]

The same argument applied to $(v,p)$ gives
\[
K_{\mu,p}^v\in C^1_{loc}(\R^N),
\quad
v=\G*f.
\]
Finally, the integrands in \eqref{intro:int} are nonnegative. Therefore,
Tonelli's theorem and the symmetry of $\G$ allow us to interchange the
order of integration, and \eqref{intro:int} becomes
\eqref{intro:tonelli}.
\end{proof}

\begin{proof}[Proof of Theorem \ref{main}]
By Lemma \ref{app:representation}, we have $u,v>0$ in $\R^N$, and
the identities in \eqref{intro:int} are valid.

We first consider the case $p\leq q$. Apply Lemma \ref{limit} to the
constant sequence
\[
(u_j,v_j)=(u,v),\quad z_j=0.
\]
Since $d_p,d_q>0$ by Proposition \ref{gauss:prop}, after passing to a
subsequence, $(\widetilde u_j,\widetilde v_j)$ converges in
$C^2_{loc}(\R^N)$ to a solution of \eqref{plus} with $M\leq2$.
Proposition \ref{bounded:class} shows that this limit is radial and also
solves \eqref{maineq}.

Let $x_0$ be the center of the limiting solution. Following Lemma
\ref{gap}, choose $x_j$ so that $\widetilde v_j$ attains its maximum on
$\overline{B_1(x_0)}$ at $x_j$, and set
\[
\lam_j=\widetilde v_j(x_j)^{-1/\beta}.
\]
The strict radial decrease of the limit, together with uniform convergence
on $\overline{B_1(x_0)}$, gives
\[
x_j\to x_0,
\quad
\lam_j\to\lam_*>0.
\]
For all sufficiently large $j$, $x_j$ lies in the interior of
$B_1(x_0)$. Hence
\[
\nabla\widetilde v_j(x_j)=0,
\quad
\lam_j^\beta\widetilde v_j(x_j)=1.
\]
Therefore, the rescaled pairs
\[
(
\lam_j^\alpha\widetilde u_j(x_j+\lam_j x),
\lam_j^\beta\widetilde v_j(x_j+\lam_j x)
)
\]
converge in $C^2_{loc}(\R^N)$ to a normalized radial solution.
By Theorem \ref{thm:existence}, this limit must be $(U,V)$. Proposition
\ref{iso} then gives, for all sufficiently large $j$,
\[
(
\lam_j^\alpha\widetilde u_j(x_j+\lam_j x),
\lam_j^\beta\widetilde v_j(x_j+\lam_j x)
)
=(U(x),V(x)).
\]
Returning to the original variables, we obtain \eqref{intro:orbit} with
\[
a=y_j+l_jx_j,
\quad
\lam=(l_j\lam_j)^{-1}.
\]

If $p>q$, we apply the same argument to the pair $(v,u)$ with the
exponents $(q,p)$. This proves that both components are radially symmetric
about the same point $a$. After translating $a$ to the origin and using
\eqref{intro:dilation} to normalize $v(0)=1$, Theorem
\ref{thm:existence} again yields \eqref{intro:orbit}.

Finally, radial integration of \eqref{maineq} gives
\[
u'(r)<0,\quad v'(r)<0\quad\text{ for }\, r=|x-a|>0.
\]
Thus $a$ is the unique maximum point of both components. Since $V(0)=1$,
the representation \eqref{intro:orbit} determines the scale by
\[
\lam=v(a)^{1/\beta}.
\]
The integrability and finiteness of the energies follow from Proposition
\ref{simp:main} and \eqref{intro:orbit}. Finally, \eqref{intro:tonelli}
proves the equality stated in \eqref{intro:energy}.
\end{proof}

\appendix
	\section{Proofs of some technical lemmas}\label{app:technical}
	
	For $p,q>1$, by \eqref{intro:ab}, we have $q\alpha=p\beta=N-\hmu$.
	Taking $a=0$ in \eqref{intro:dilation} and changing variables, we obtain
	\[
	 K_{\mu,q}^{u_{\lam,0}}(x)=\lam^{\hmu} K_{\mu,q}^u(\lam x),\quad
	 K_{\mu,p}^{v_{\lam,0}}(x)=\lam^{\hmu} K_{\mu,p}^v(\lam x).
	\]
	Hence the two right-hand sides of \eqref{maineq} scale with exponents
	$N-\beta$ and $N-\alpha$, respectively. Each Hartree energy in
	\eqref{intro:energy} is invariant, whereas
	\[
	 \int_{\R^N}\nabla u_{\lam,0}(x)\cdot\nabla v_{\lam,0}(x)\dd x
	 =\lam^{\alpha+\beta-n}\int_{\R^N}\nabla u(x)\cdot\nabla v(x)\dd x.
	\]
	Taking $u=v\not\equiv0$ shows that invariance for all nonnegative
	$u,v\in C_c^\infty(\R^N)$ is equivalent to $\alpha+\beta=n$, or \eqref{curve}.

	Pointwise finiteness of a potential need not imply finite energy.
	For $F(x)=(1+|x|^2)^{-(N-\hmu)/2}$, $\K*F$ is finite since $\K$ is
	locally integrable and $\K(x-y)F(y)=O(|y|^{-N-\hmu})$ as $|y|\to\infty$.
	For $r=|x|\ge2$, however, we have
	\[
	 (\K*F)(x)\ge(3r)^{-\mu}\int_{B_{2r}\setminus\overline B_r}F(y)\dd y\ge cr^{-\hmu},
	 \quad\text{so}\quad \int_{\R^N}F(x)(\K*F)(x)\dd x=+\infty.
	\]

	\begin{proof}[Proof of Lemma \ref{simp:kernel}]
	By \eqref{rad:K}, $\mathscr K'(z)<0$ for $z>0$.
	Since $z\mathscr K(z)\le\int_0^z\mathscr K(s)\dd s\to0$ as $z\downarrow0$
	and $\mathscr K(z)=O(e^{-\hmu z})$ at infinity, integration by parts yields
	\[
	 \int_0^\infty ze^{cz}|\mathscr K'(z)|\dd z
	 =\int_0^\infty(1+cz)e^{cz}\mathscr K(z)\dd z<\infty
	 \quad\text{for }\,c\in[0,\hmu).
	\]

	Suppose $\mu\in(0,n]$. We use the determinant inequality in
	Lu and Yang \cite[(5.4)]{LY2026arxiv} with Riesz order $N-\mu\in[2,N)$.
	By \eqref{rad:K}, the radial kernel in that inequality satisfies
	\[
	 K_{N-\mu}(u,t)=(ut)^{-\hmu}\mathscr K(\ln u-\ln t),\quad u,t>0.
	\]
	Taking $(u_1,u_2,t_1,t_2)=(e^z,e^{z+h},1,e^h)$, we obtain
	\[
	 \mathscr K(z)^2\ge\mathscr K(z-h)\mathscr K(z+h),
	 \quad z\in\R,\quad h>0.
	\]
	Since $\mu<N-1$, $\mathscr K$ is continuous by dominated convergence.
	Hence $\ln\mathscr K$ is concave on $\R$.
	\end{proof}
	
	
	\begin{proof}[Proof of Lemma \ref{simp:order}]
		\textbf{Step 1.} Differentiating a weighted mean.
		
		By \eqref{ex:green}, $G(t'-s)\le e^{n|t'-t|}G(t-s)$, so dominated
		convergence justifies differentiation in \eqref{simp:cov}.
		Here $\overline F_-$ and $\overline F_+$ denote the conditional means
		of $F$ under $\pi_t$ on $(-\infty,t)$ and $(t,+\infty)$, respectively.
		Splitting $(\mathsf P F)(t)$ at $t$ in \eqref{simp:cov}, we find
		\be \label{simp:means}
		(\mathsf{P}F)'(t)=n\pi_t((-\infty,t))\,\pi_t((t,+\infty))(\overline F_+-\overline F_-).
		\ee
	Since $\pi_t$ has a positive density, $\overline F_+>\overline F_-$
	for any continuous, nonconstant, nondecreasing $F$.
	For $z$ of polynomial growth, we use \eqref{ex:int} to write
	\[
	 \mathsf g R_{p,\mathcal V}z=(p-1)\mathsf g z+
	 p\mathcal V^{p-1}(\mathscr K*(\mathcal V^p z)).
	\]
	Since $\mathcal V$ is bounded and
	$\int_\R e^{c|s|}(G(s)+\mathscr K(s))\dd s<\infty$ for small $c>0$,
	we have $z,R_{p,\mathcal V}z\in L^1(\R,\dd\pi_t)$. Dominated convergence proves continuity
	of \eqref{simp:cov} in $t$. Interchanging the profiles proves the same
	for $(\mathsf Q R_{q,\mathcal U}z)'$.
		
		\textbf{Step 2.} Comparing weighted means by log-concavity.
		
	For a probability measure $\nu_0$ on $\R$, let $F,L,FL\in L^1(\R,\dd\nu_0)$
	with $L>0$ nondecreasing. By Chebyshev's integral inequality, weighting
	$\nu_0$ by $L/\int_\R L(s)\dd\nu_0(s)$ cannot lower the mean of a
	nondecreasing $F$ or raise the mean of a nonincreasing $F$.
	
	For $\mu\le n$ and $t_2>t_1$, log-concavity in Lemma \ref{simp:kernel}
	makes $L(s)=\mathscr K(t_2-s)/\mathscr K(t_1-s)$ nondecreasing.
	Taking $F=z$ and $\dd\nu_0(s)$ proportional to
	$\mathscr K(t_1-s)\mathcal V(s)^p\dd s$, we obtain
	\[
	 (R_{p,\mathcal V}z)(t_2)-(R_{p,\mathcal V}z)(t_1)\ge (p-1)(z(t_2)-z(t_1))\ge0.
	\]
	Since $p>1$ and $z$ is nonconstant, $R_{p,\mathcal V}z$ is nonconstant.
	Thus $(\mathsf P R_{p,\mathcal V}z)'>0$ by \eqref{simp:means}, and similarly $(\mathsf Q R_{q,\mathcal U}z)'>0$.
		
		\textbf{Step 3.} Comparison by radial integration.
		
		For $\mu\in(n,N)$, we consider the integral mean in $R_{p,\mathcal V}z$,
		\[
		F(s)=\frac{(\mathscr K*(\mathcal V^p z))(s)}{(\mathscr K*\mathcal V^p)(s)}.
		\]
		By \eqref{simp:means}, $(\mathsf P z)'>0$. Since
		$\mathsf P R_{p,\mathcal V}z=(p-1)\mathsf Pz+p\mathsf PF$, we need only prove
		$\overline F_-\le\overline F_+$. We set $R=e^t$ and
		$v(\rho)=\rho^{-\beta}\mathcal V(\ln\rho)$ for $\rho>0$.
		By \eqref{ex:int} and \eqref{simp:slopes}, we have
		\[
		\frac{\rho v'(\rho)}{v(\rho)}=\mathfrak{b}(\ln\rho)-\beta<0,\quad v(\rho)\leq C\rho^{-\beta}.
		\]
		We define
		\[
		\Phi_R(y)=\int_{B_R}\frac{v(|x|)^{p-1}}{|x-y|^\mu}\dd x,\quad
		\Psi_R(y)=\int_{\R^N\setminus\overline B_R}\frac{v(|x|)^{p-1}|x|^{-n}}{|x-y|^\mu}\dd x,
		\]
		and set $\dd\nu(r)=r^{N-1}v(r)^p\dd r$. By radial symmetry,
		$\Phi_R$ and $\Psi_R$ depend only on $r=|y|$ and are finite and continuous
		for $r>0$. Indeed, away from zero the densities are locally bounded
		and $\K$ is locally integrable. For $\Phi_R$ near zero and $\Psi_R$
		at infinity, respectively, we use
		\[
		 (p-1)\beta=N-\hmu-\beta<N,\quad
		 \mu+n+(p-1)\beta=N+\hmu+\alpha>N.
		\]
		
		In radial coordinates, the conditional means in \eqref{simp:means} become
		\be \label{simp:conditional}
		\overline F_-=\frac{\int_0^\infty z(\ln r)\Phi_R(r)\dd\nu(r)}{\int_0^\infty\Phi_R(r)\dd\nu(r)},\quad
		\overline F_+=\frac{\int_0^\infty z(\ln r)\Psi_R(r)\dd\nu(r)}{\int_0^\infty\Psi_R(r)\dd\nu(r)}.
		\ee
	Indeed, writing $\rho=e^s$ as in Section \ref{ex:sec}, we obtain
	\[
	 \mathsf g(s)F(s)=\rho^{\alpha+2}v(\rho)^{p-1}
	 \int_{\R^N}|{\rho\ve-y}|^{-\mu}v(|y|)^p z(\ln|y|)\dd y.
	\]
	By \eqref{ex:green}, we have
	\[
	 nG(t-s)\rho^{\alpha+2}\dd s
	 =\rho^{N-1}\dd\rho
	 \left\{\begin{aligned}
	    	& R^{-\beta}&& \text{ if }\,\rho<R,\\
	 &R^\alpha\rho^{-n}&&\text{ if }\, \rho>R. 
	 \end{aligned}\right.
	\]
	Averaging over $\ve\in\S^{N-1}$ and integrating first in $x=\rho\ve$
	proves \eqref{simp:conditional}, with $z\equiv1$ in the denominators.
	Absolute integrability from Step 1 justifies the change of order.
		
		\textbf{Step 4.} The potential for $|y|>S$.
		
		To compare $\Phi_R$ and $\Psi_R$ on $\R^N\setminus\overline{B_R}$, we fix $S>0$ and
		set $\lam=(N-\mu)/2\in(0,1)$. We consider
		\[
		 E(a)=\int_{B_S}(S^2-|x|^2)^{-\lam}|x-a|^{-\mu}\dd x.
		\]
		With $2\lam+\mu=N$ and $x=S\xi$, we have
		$E(0)=|\S^{N-1}|\int_0^1(1-r^2)^{-\lam}r^{2\lam-1}\dd r<\infty$, independently of $S$.
		For $|y|>S$ and $|x|<S$, we set
		\[
		 \mathcal P_S(y,x)=\frac{(|y|^2-S^2)^\lam}{E(0)(S^2-|x|^2)^\lam |y-x|^N}.
		\]
		We claim
		\be \label{simp:balayage}
		\int_{B_S}\mathcal P_S(y,x)|x-a|^{-\mu}\dd x
		\left\{
		\begin{aligned}
			&=|y-a|^{-\mu} && \text{ if }\, |a|<S,\\
			&<|y-a|^{-\mu} && \text{ if }\, |a|>S,\ a\neq y.
		\end{aligned}
		\right.
		\ee
		
	For $a\in B_S$, $l_\pm$ denote the distances from $a$ to $\pa  B_S$
	in the directions $\pm\theta$. Since
	$S^2-|a+\rho\theta|^2=(l_+-\rho)(l_-+\rho)$, the radial integral in
	direction $\theta$ equals
	\[
	 F_0(w)=w^\lam\int_0^1 t^{2\lam-1}(1-t)^{-\lam}(1+wt)^{-\lam}\dd t,
	 \quad w=l_+/l_-.
	\]
	Differentiating in $w$ and changing variables to $u=(1+w)t/(1+wt)$, we find
	\[
	 F_0'(w)=\lam w^{\lam-1}(1+w)^{-2\lam}
	  \int_0^1u^{2\lam-1}(1-u)^{-\lam}\dd u=w^{-2}F_0'(1/w).
	\]
	Thus $F_0(w)+F_0(1/w)$ is constant, so $E(a)=E(0)$ in $B_S$.
	By Fatou's lemma, $E\le E(0)$ on $\pa  B_S$.
	For $x\in B_S$ and $\theta\in\S^{N-1}$, $r\mapsto|x-r\theta|$
	is strictly increasing for $r>S$. Hence $E(a)<E(0)$ for $|a|>S$.

	Finally, the inversion $x^*=y+\kappa(x)(x-y)$ with
	$\kappa(x)=(|y|^2-S^2)/|x-y|^2$ satisfies
	\[
	 S^2-|x^*|^2=\kappa(x)(S^2-|x|^2),\quad
	 |x^*-a^*|^2=\kappa(x)\kappa(a)|x-a|^2,\quad \dd x^*=\kappa(x)^N\dd x.
	\]
	After the change of variables in $E(a^*)$, the integral in
	\eqref{simp:balayage} equals $|y-a|^{-\mu}E(a^*)/E(0)$, as claimed.
		
		\textbf{Step 5.} Comparing the two potentials.
		
		We fix $S\ge R$ and $|y|>S$. For $|a|>S$, only $\Psi_R$ has a positive
		density. Integrating \eqref{simp:balayage} against the respective
		densities and applying Tonelli's theorem, we obtain
	\[
			\Phi_R(y)=\int_{B_S}\mathcal P_S(y,x)\Phi_R(x)\dd x,\quad 
			\Psi_R(y)>\int_{B_S}\mathcal P_S(y,x)\Psi_R(x)\dd x.
		\]
		For the angular integral, we apply the Poisson formula on the unit ball
		to the constant function $1$ at $ry/|y|^2$.
		\[
		\int_{\S ^{N-1}}|y-r\theta|^{-N}\dd S(\theta)
		=\frac{|\S^{N-1}|\,|y|^{2-N}}{|y|^2-r^2}\quad \forall\, r\in(0,S).
		\]
		In polar coordinates, the integrals over $B_S$ are proportional to
		\[
		 \int_0^S\Phi_R(r)L_{S,y}(r)\dd\nu(r)
		 \quad\text{and}\quad \int_0^S\Psi_R(r)L_{S,y}(r)\dd\nu(r),
		\]
		respectively, with the same positive constant of proportionality. Here
		\be \label{simp:tilt}
		L_{S,y}(r)=\frac{1}{v(r)^p(S^2-r^2)^\lam (|y|^2-r^2)}\quad \text{ for }\, r\in(0,S).
		\ee
		Since $v$ decreases, $L_{S,y}$ is strictly increasing on $(0,S)$ by \eqref{simp:tilt}.
		
	To compare the ratios, we write the density of $\Phi_R$ and the kernel
	as superpositions of indicators of balls, using radial monotonicity.
	As the centers move apart, the volume of intersection cannot increase.
	Hence $\Phi_R$ is nonincreasing. For $\Psi_R$, the density is zero in $B_R$,
	and $\Delta|x-y|^{-\mu}=\mu(\mu-n)|x-y|^{-\mu-2}>0$ for $x\ne y$.
	Thus $(r^{N-1}\Psi_R')'>0$ on $(0,R)$ and $\Psi_R'(0)=0$,
	so $\Phi_R/\Psi_R$ is nonincreasing on $(0,R)$.
	Taking $S=R$ and applying Step 2 with $\Psi_R(r)\dd\nu(r)$ normalized on
	$(0,R)$ and weight $L_{R,y}$, we obtain
		\[
		\frac{\Phi_R(y)}{\Psi_R(y)}
		<\frac{\int_0^R\Phi_R(r) L_{R,y}(r)\dd\nu(r)}{\int_0^R\Psi_R(r) L_{R,y}(r)\dd\nu(r)}
		\leq\frac{\int_0^R\Phi_R(r)\dd\nu(r)}{\int_0^R\Psi_R(r)\dd\nu(r)}\quad \text{ for }\, |y|>R.
		\]
		
		\textbf{Step 6.} Comparison on finite intervals.
		
		To compare the normalized integrals in \eqref{simp:conditional}, we set
		\[
		c=\frac{\int_0^\infty\Phi_R(r)\dd\nu(r)}{\int_0^\infty\Psi_R(r)\dd\nu(r)},\quad
		D(S)=\int_0^S(\Phi_R(r)-c\Psi_R(r))\dd\nu(r).
		\]
	By definition, $D(0)=D(+\infty)=0$. For $S\in(0,R]$, Step 5 implies
	\[
	 \frac{\int_0^S\Phi_R(r)\dd\nu(r)}{\int_0^S\Psi_R(r)\dd\nu(r)}
	 \ge\frac{\int_0^R\Phi_R(r)\dd\nu(r)}{\int_0^R\Psi_R(r)\dd\nu(r)}>c.
	\]
	The strict inequality follows by integrating the comparison in Step 5
	over $(R,\infty)$. Hence $D(S)>0$ on $(0,R]$.
		
		Suppose $D$ has a first zero $S>R$. For $|y|>S$, we claim
		\[
		 \frac{\Phi_R(y)}{\Psi_R(y)}
		 <\frac{\int_0^S\Phi_R(r) L_{S,y}(r)\dd\nu(r)}{\int_0^S\Psi_R(r) L_{S,y}(r)\dd\nu(r)}
		 \le c.
		\]
		Step 5 proves the strict inequality. For the second, we use
		$D(0)=D(S)=0$, $D>0$ on $(0,S)$ and monotonicity in \eqref{simp:tilt}.
		Integrating by parts for $j\in\N$, we obtain
		\[
		 \int_0^S \min\{L_{S,y}(r),j\}\dd D(r)
		 =-\int_0^S D(r)\dd[\min\{L_{S,y}(r),j\}]\le 0.
		\]
		By Step 5, $L_{S,y}$ is integrable against $\Phi_R(r)\dd\nu(r)$ and
		$\Psi_R(r)\dd\nu(r)$ on $(0,S)$. Monotone convergence for each measure
		yields $\int_0^S L_{S,y}(r)\dd D(r)\le0$. Thus $D$ decreases strictly on
		$(S,\infty)$, contradicting $D(S)=D(+\infty)=0$.
		
		Hence $D(S)>0$ for any $S>0$. For bounded nondecreasing $z$,
		$r\mapsto z(\ln r)$ has bounded variation on $(0,+\infty)$.
		Since $D(0)=D(+\infty)=0$, Stieltjes integration by parts yields
		\[
		\int_0^\infty z(\ln r)(\Phi_R(r)-c\Psi_R(r))\dd\nu(r)
		=-\int_0^\infty D(r)\dd[z(\ln r)]\leq 0.
		\]
		For $z$ of polynomial growth, we replace $z$ by $\max(-j,\min(z,j))$.
		Absolute convergence in \eqref{simp:conditional} justifies the limit
		$j\to\infty$. Thus $\overline F_-\le\overline F_+$ and
		$(\mathsf P R_{p,\mathcal V}z)'>0$ by \eqref{simp:means} and Step 3.
		Interchanging the profiles in Steps~3--6 yields $(\mathsf Q R_{q,\mathcal U}z)'>0$.
		\end{proof}

	
	\begin{proof}[Proof of Lemma \ref{cont:smooth}]
		\textbf{Step 1.} Derivatives of the first radial profile.
		
		We begin by choosing a small convex neighborhood of $(\beta_*,w_*)$ on which
		\eqref{cont:strict} holds uniformly, $w(t)\in[c,C]$ for all $t\in[-\infty,+\infty]$,
		$\beta\in(\beta_*-\var/4,\beta_*+\var/4)$ and $p,q\in[1+c,C]\subset(1,\infty)$.
		By \eqref{cont:map}, $\mathcal V(t)\in[c\rho_\beta(t),C\rho_\beta(t)]$.
		Since $\Phi_p(\beta)=\alpha+2$ and $\gamma<\min\{\beta,\Phi_p(\alpha)\}$,
		the estimates following \eqref{cont:rates} yield uniform rates
		$(\alpha,\gamma)$ for $\mathcal U=TA_p(\mathcal V)$ even when $\mathcal F(\beta,w)\ne0$.
		
	We write $I(t,s,r)=G(t-s)\mathscr K(s-r)\mathcal V(r)^p\mathcal V(s)^{p-1}$
	for the integrand of $\mathcal U(t)$ on $\R^2$.
Estimates for $I$ and its parameter derivatives are understood off the null set $s=r$,
since $\mathscr K(0)=+\infty$ for $\mu\ge N-1$.
Here $D^j$ denotes the $j$th Fr\'echet derivative in $(\beta,w)$, and $|D^j I|$ denotes its operator norm.
We use $p',p'',q',q''$ for derivatives with respect to $\beta$.
	For a unit direction $(\dot\beta,z)$, we have
	\[
	 \pa_\beta\ln G(t-s)=s-t,\quad
	 D\ln\mathcal V(s)[\dot\beta,z]=\dot\beta s+z(s)/w(s).
	\]
	Since $|\ln\mathcal V(s)|\le C(1+|s|)$, $w\ge c$ and $p',p''$
	are bounded, direct differentiation yields, for $j=1,2$,
	\[
	 |D^j I|\le C(1+|t|+|s|+|r|)^jI,\quad
	 I\le C\mathscr K(s-r)e^{-c(|s|+|r|)}.
	\]
	Since $\mathscr K\in L^1(\R)$, differentiation under the integral is justified.
	We now prove the relative estimate
		\be \label{cont:Du}
		|D^j\mathcal U(t)|\leq C(1+|t|)^j\mathcal U(t)\quad \text{ for }\, j=1,2.
		\ee
	Here we choose $M$ with $cM/2>n$. On $|s|+|r|\le M(1+|t|)$, direct integration
	of the first estimate proves \eqref{cont:Du}. Since integration of $I$
	on $[-1,1]^2$ yields $\mathcal U(t)\ge c_1e^{-n|t|}$, the remaining integral satisfies
	\[
	 \iint_{\substack{(s,r)\in\R^2\\|s|+|r|>M(1+|t|)}} |D^jI(t,s,r)|\dd s\dd r
	 \le C(1+|t|)^je^{-cM(1+|t|)/2}\le C(1+|t|)^j\mathcal U(t).
	\]
		
		\textbf{Step 2.} Derivatives of the nonlinear term.
		
	Step 1 and \eqref{cont:Du} imply $|\ln\mathcal U(t)|\le C(1+|t|)$ and
	$|D^j\ln\mathcal U(t)|\le C(1+|t|)^j$ for $j=1,2$.
	Since $q',q''$ are bounded, differentiating $\mathsf f=A_q(\mathcal U)$
	under the integral yields
	\[
	 |D^j\mathsf f(t)|\le C\int_\R(1+|t|+|s|)^j
	 \mathscr K(t-s)\mathcal U(s)^q\mathcal U(t)^{q-1}\dd s.
	\]
	Estimating the polynomial by $C_\delta e^{\delta(|t|+|s|)}$ and
	using the convolution estimate after \eqref{cont:rates}, we obtain,
	for $x=\alpha,\gamma$ at $-\infty,+\infty$, respectively, the decay rate
		\[
		(q-1)x-\delta+\min\{\hmu,qx-\delta\}-\delta\geq\Phi_q(x)-3\delta.
		\]
		The last $\delta$ accounts for coincident rates in the convolution.
		We choose $\delta\in(0,\var)$ with $\delta<(q-1)\min\{\alpha,\gamma\}$
		uniformly in $\beta$. Since $\Phi_q(\alpha)=\beta+2$ and
		$\Phi_q(\gamma)>\alpha+4\var$ by \eqref{cont:strict},
		$D^j\mathsf f$ satisfies \eqref{cont:qsource} uniformly for $j=0,1,2$.
		
	After $s\mapsto t-s$, dominated convergence proves continuity in $t$.
	Taylor's formula in $(\beta,w)$ and the uniform estimate for $D^2\mathsf f$
	imply $C^1$ dependence of $\mathsf f$ on $(\beta,w)$ in $\mathcal Y$.
	By \eqref{cont:P} and the estimates following \eqref{cont:endvalues},
	$\widehat T_\beta:\mathcal Y\to\mathcal X$ is compact and $C^1$ in $\beta$
	in operator norm. Hence $\mathcal F$ in \eqref{cont:map} is $C^1$ and
	$D_w\mathcal F=\mathrm{Id}-\widehat T_\beta D_w\mathsf f$.
		\end{proof}
	
	For \eqref{sy:lower}, we fix distinct $z,w\in\ve^\perp$ and consider
	the lines through $z,w$ parallel to $\ve$. As in \eqref{sy:lineweights}, we take
	\[
	 \tau,t,r>0,\quad J=(c_-,c_+)\in\operatorname{Comp}\{P_w>\tau\},\quad
	 I\in\operatorname{Comp}\{u_z>t\},\quad \IB=I\cap D_r(J).
	\]
	\begin{proof}[Proof of Lemma \ref{sy:weighted}]
		\textbf{Step 1.} Values of $u_z$ on $\pa\IB$.
		
		For fixed $r,t>0$ and $\IB\ne\varnothing$, we have $u_z=t$ on $\pa  I$ and
		$\pa \IB\subset\pa  I\cup\{m_J-r,m_J+r\}$. Each point $m_J\pm r$
		belongs to at most one open interval $I$. Since $|\IB|\le2r$, we have
		\[
		 \sum_{\substack{I\in\operatorname{Comp}\{u_z>t\}\\ I\cap D_r\ne\varnothing}}|\IB|\overline u_{\pa  \IB}
		 \leq t\sum_{\substack{I\in\operatorname{Comp}\{u_z>t\}\\ I\cap D_r\ne\varnothing}}|\IB|+r[(u_z(m_J-r)-t)_++(u_z(m_J+r)-t)_+].
		\]
	We integrate first against
	$q\dd(t^{q-1})$ and then against $\omega_J(r)\dd r$. Since
	$q\int_0^a t\dd(t^{q-1})=(q-1)a^q$ and
	$q\int_0^a(a-t)\dd(t^{q-1})=a^q$, \eqref{sy:layers} and
	$s=m_J\pm r$ yield
		\be\label{sy:one}
		q\int_0^\infty\omega_J(r)\int_0^\infty
		  \sum_{\substack{I\in\operatorname{Comp}\{u_z>t\}\\ I\cap D_r\ne\varnothing}}|\IB|\overline u_{\pa  \IB}\dd(t^{q-1})\dd r\leq\int_\R u_z^q(s)[(q-1)W(s)-(s-m_J)W'(s)]\dd s,
		\ee
	where $(q-1)W(s)\ge0$ and $-(s-m_J)W'(s)\ge0$ by \eqref{sy:layers} and symmetry.
		
		\textbf{Step 2.} Contributions at $c_-$ and $c_+$.
		
	For $x=z+s\ve$ and $y=w+s'\ve$, we split
	$s-m_J=(s-s')+(s'-m_J)$ and integrate by parts in $s'$.
\[
	 W(s)+(s-m_J)W'(s)
	 =\int_J(2-\ellmu\Theta_{\ve}(x-y))\cL_{z,w}(s-s')\dd s'-\frac{|J|}{2}[\cL_{z,w}(s-c_-)+\cL_{z,w}(s-c_+)].
\]
	By \eqref{sy:P}, integrating the last term against $u_z^q(s)\dd s\dd z$ on $\R\times\ve^\perp$
	yields $-|J|[P_w(c_-)+P_w(c_+)]/2=-|J|\tau$.
	After summing over $J$ with weight $\chi(J)$, we obtain the absolute contribution
	\[
	 \int_{\ve^\perp}\int_0^\infty\sum_{J\in\operatorname{Comp}\{P_w>\tau\}}
	    \chi(J)|J|\tau\dd\tau\dd w=\int_{\R^N}\int_0^{P(y)}\tau\chi(J^P_{\ve,y,\tau})\dd\tau\dd y
	 \le\int_{\R^N}P(y)P_\chi(y)\dd y.
	\]
	Since $0\le\Theta_\ve\le1$, the identity for $W+(s-m_J)W'$ and
	\eqref{sy:weightedmass} bound the integrated right-hand side of
	\eqref{sy:one} by $(q-2+\ellmu)\int_{\R^N}P P_\chi$ plus the endpoint
	contribution above. Thus for every admissible direction,
	\[
	 q\int_{\mathscr I_\ve}\chi(J_\IB)|\IB|\overline u_{\pa\IB}\dd\nu_{f,\ve}(\IB)
	 \le (q-1+\ellmu)\int_{\R^N}P(y)P_\chi(y)\dd y .
	\]
	We can now subtract the integrated inequality
	\eqref{sy:one} from $q\int_{\R^N}P(y)P_\chi(y)\dd y$ and use the
	identity for $W+(s-m_J)W'$ to obtain \eqref{sy:lower}.
		\end{proof}
	
	In Section \ref{sec:far}, we use log-convexity in $(s,\zeta)$ with
	$\zeta=h+s^2/2$. Let $\nu$ be a positive measure on $\Lam$ and suppose
	$F_\lam$ is positive and log-convex for each $\lam\in\Lam$.
	By H\"older's inequality, $\int_\Lam F_\lam\dd\nu(\lam)$ is log-convex
	whenever finite and positive.
	
	\begin{proof}[Proof of Lemma \ref{lem:propagation}]
	By \eqref{eq:combined-average}, $(P_tF)(s,h)\in(0,\|F\|_{L^\infty(\R\times[0,+\infty))}]$.
	For $h_2\ge h_1$, adding an independent Poisson count of mean
	$(h_2-h_1)/t$ adds only nonnegative summands to the height.
	Hence $P_tF$ is nonincreasing in $h$. Continuity follows by dominated
	convergence in each conditional average and uniform convergence of the
	Poisson series on bounded height intervals.
		
		\textbf{Step 1.} Smooth approximation.
		
		For $\var>0$, we choose a nonnegative function $\varphi_\var\in C_c^\infty((-\var,\var)\times(0,\var))$ with integral one and set
		\be \label{eq:lift-elementary}
		F_\var(s,h)=e^{-\var(h+\frac{s^2}{2})}\iint_{\R\times(0,\infty)}F(s+y,h+z)\varphi_\var(y,z)\dd y\dd z.
		\ee
	In \eqref{eq:lift-elementary} the shift
	$(s,\zeta)\mapsto(s+y,\zeta+sy+y^2/2+z)$ is affine.
	Hence $F_\var$ is log-convex in $(s,\zeta)$ by H\"older's inequality and remains positive
	and nonincreasing in $h$. Since $\varphi_\var$ has compact support in
$(-\var,\var)\times(0,\var)$, $F_\var$ is smooth across $h=0$.
	Differentiating the mollifier and exponential yields, for $i,j\in\N_0$,
		\be \label{eq:lift-elementary-derivatives}
		|\pa_s^i\pa_h^jF_\var(s,h)|\leq C_{i,j,\var}e^{-c(h+\frac{s^2}{2})},\quad c=\frac{\var}{2}.
		\ee
		In Steps~2--4, we write $F$ for $F_\var$.
		
		\textbf{Step 2.} Evolution equation for the average.
		
	For $t>0$ and $i,j\in\N_0$, we set $Z_j=\sum_{k=1}^{\mathsf M+j}E_k$,
	so $Z_0=Z$. For the derivatives of \eqref{eq:combined-average} we claim
		\be \label{eq:lift-intertwining}
		\pa_s^i\pa_h^j(P_tF)(s,h)=\mathbb E_{t,h}[(\pa_s^i\pa_h^jF)(s+Y,Z_j)].
		\ee
	We differentiate in $s$ under the expectation by
	\eqref{eq:lift-elementary-derivatives}. For each derivative in $h$,
	\eqref{eq:poisson-diff} adds an independent exponential variable $E$
	of mean $t$. Integration by parts yields
	$\mathbb E_{t,h}[H(z+E)-H(z)]/t=\mathbb E_{t,h}[H'(z+E)]$ for smooth bounded $H$
	with bounded derivative. Iteration proves \eqref{eq:lift-intertwining},
	with right derivatives at $h=0$.

	By \eqref{eq:lift-transform}, composition of the height averages sends
	$a$ to
	$\frac{a}{1+at}/(1+\tau\frac{a}{1+at})=a/(1+a(t+\tau))$.
	Uniqueness of the Laplace transform and addition of independent Gaussians
	imply $P_tP_\tau=P_{t+\tau}$. Differentiating
	$\mathbb E_{\tau,h}e^{-a(Z-h)}=\exp(h\tau a^2/(1+a\tau))$ at $a=0$ yields
	\[
	 \mathbb E_{\tau,h}(Z-h)=0,\quad
	 \mathbb E_{\tau,h}[(Z-h)^2]=2h\tau,\quad
	 \mathbb E_{\tau,h}[(Z-h)^4]=24h\tau^3+12h^2\tau^2.
	\]
	Since $Y$ has mean zero and variance $\tau$ and is independent of $Z$,
	Taylor's formula for $\psi$ with bounded derivatives through order
	three yields, locally uniformly in $h$,
	\[
	 P_\tau\psi-\psi=\tau(\tfrac12\psi_{ss}+h\psi_{hh})+O(\tau^{3/2}).
	\]

	Since $Y/\sqrt t$ and $E_k/t$ have laws independent of $t$, the Poisson
	series in \eqref{eq:lift-intertwining} defines uniformly bounded derivatives
	continuous in $(t,s,h)$ for $t>0$. As $t\downarrow0$, $Y,Z_j-h\to0$
	in mean square, proving continuity at $t=0$. Applying the expansion to
	$P_tF$ and $P_{t-\tau}F$ for the right and left difference quotients,
	respectively, yields
	\[
	 \pa_tP_tF=\tfrac12\pa_{ss}P_tF+h\pa_{hh}P_tF.
	\]
	We can differentiate the time integral of the equation in $s,h$
	and extend the resulting identities to $h=0$ by continuity.
		
		\textbf{Step 3.} Equation for the second derivatives.
		
	For $c_0>0$, we set $\phi(t,s,\zeta)=\ln[(P_tF)(s,\zeta-s^2/2)+c_0]$.
	By Step 1, $\phi(0,\cdot,\cdot)$ is convex. In $(s,\zeta)$,
	the equation in Step 2 becomes $\pa_t e^\phi=L(e^\phi)$ with
	\[
	 L=\tfrac12(\pa_s+s\pa_\zeta)^2
	    +(\zeta-s^2/2)\pa_{\zeta\zeta}
	  =\tfrac12\pa_{ss}+s\pa_{s\zeta}
	    +\zeta\pa_{\zeta\zeta}+\tfrac12\pa_\zeta.
	\]
	With $\nabla=\nabla_{s,\zeta}$, we obtain
	\[
	 \phi_t=L\phi+(\nabla\phi)^T\mathsf A\nabla\phi,\quad
	 \mathsf A=\tfrac12\begin{pmatrix}1&s\\s&2\zeta\end{pmatrix}\succeq0.
	\]
	For a unit vector $\xi=(\xi_1,\xi_2)$, we write $H(t,s,\zeta,\xi)=\phi_{\xi\xi}(t,s,\zeta)$. Since
	\[
	 \pa_\xi^2(L\phi)=LH+2H_\zeta,\quad
	 \pa_\xi\mathsf A=\tfrac12\begin{pmatrix}0&\xi_1\\ \xi_1&2\xi_2\end{pmatrix},
	\]
	two differentiations yield
	\be \label{eq:lift-directional}
	H_t=LH+2H_\zeta+2(\mathsf A\nabla\phi)\cdot\nabla H+2\phi_\zeta H+2\phi_\xi\phi_{\xi \zeta}+2(\nabla\phi_\xi)^T\mathsf A\nabla\phi_\xi.
	\ee
		
	\textbf{Step 4.} The minimum principle.
	
	For fixed $T>0$, we locate any first loss of convexity in a compact set by proving
	\be \label{eq:lift-log-bounds}
	\lim_{\zeta\to+\infty}\sup_{\substack{t\in[0,T]\\ s\in[-\sqrt{2\zeta},\sqrt{2\zeta}]}}(|\nabla\phi(t,s,\zeta)|+|\nabla^2\phi(t,s,\zeta)|)=0.
	\ee
	Indeed, by \eqref{eq:lift-elementary-derivatives},
	\eqref{eq:lift-intertwining} and $Z_j\ge Z$, we have
	\[
	 |\pa_s^i\pa_h^j P_tF|
	 \le C_{i,j,\var}\mathbb E_{t,h}e^{-cZ}
	       \mathbb E_{t,h}e^{-c(s+Y)^2/2}
	 =\frac{C_{i,j,\var}}{\sqrt{1+ct}}e^{-c\zeta/(1+ct)}.
	\]
	Continuity extends the estimate to $t=0$. For derivatives of order at most
	two in $(s,\zeta)$, the chain rule introduces powers of $s$ of degree at most
	two. Since $1+s^2\le1+2\zeta$ and $e^\phi\ge c_0$, \eqref{eq:lift-log-bounds} follows.

	We now take $C>4\sup_{t\in[0,T],\,s^2\le 2\zeta}|\nabla\phi(t,s,\zeta)|$ and $b_0>0$.
	By initial convexity and \eqref{eq:lift-log-bounds}, $H+b_0e^{Ct}$
	is positive at $t=0$ and for large $\zeta$, uniformly in unit $\xi$.
	Since $s^2\le2\zeta$, any first zero $(t_0,s_0,\zeta_0,\xi)$ occurs
	in a compact region. There $\xi$ minimizes the Hessian quadratic form,
	so $\nabla^2\phi\,\xi=H\xi$ and
	\[
	 H=-b_0e^{Ct_0},\quad H_t\le-Cb_0e^{Ct_0},\quad \phi_{\xi\zeta}=H\xi_2.
	\]
		
		We now fix the minimizing direction $\xi$. If $\zeta_0>s_0^2/2$, then
		$\nabla H=0$ and $\nabla^2H\succeq0$, so $LH\ge0$ by $\mathsf A\succeq0$.
		
		If $\zeta_0=s_0^2/2$, then $s\mapsto H(t_0,s,s^2/2,\xi)$ has a minimum
		at $s_0$. At $(t_0,s_0,s_0^2/2)$ we have
		\[
		H_s+s_0H_\zeta=0,\quad LH=\frac{1}{2}(\pa_s+s\pa_\zeta)^2H\geq 0.
		\]
		Since $\mathsf A=\tfrac12(1,s_0)^T(1,s_0)$ on the boundary at $s_0$,
		$(\mathsf A\nabla\phi)\cdot\nabla H=0$. Minimality in the inward
		direction of increasing $\zeta$ implies $H_\zeta\ge0$.
		
		Using $\mathsf A\succeq 0$ and $\phi_{\xi \zeta}=H\xi_2$ in \eqref{eq:lift-directional}, we obtain
		\[
		-Cb_0 e^{Ct_0}\geq H_t\geq 2H(\phi_\zeta+\xi_2\phi_\xi)\geq-4|\nabla\phi(t_0,s_0,\zeta_0)|b_0 e^{Ct_0},
		\]
		which contradicts the choice of $C$.
		
	Letting $b_0\downarrow0$ proves convexity for $t\in[0,T]$ up to
	the boundary by continuity. Since $T$ is arbitrary, we may let
	$c_0\downarrow0$ and then $\var\downarrow0$. In the original notation,
	$F_\var\to F$ pointwise and $F_\var\le\|F\|_{L^\infty(\R\times[0,+\infty))}$, so bounded
	convergence passes the convexity inequality to $\ln P_tF$.
		\end{proof}
	For Lemma \ref{lem:edge} we first write \eqref{eq:height-pair} in
	terms of a symmetric kernel. Under $\mathbb P_{1/\kappa,h_1}$,
	conditional on $\mathsf M=j$ with $j\in\N_0$, $Z_1$ has density
	$\kappa e^{-\kappa h_2}(\kappa h_2)^j/j!$. Averaging over the Poisson
	count of mean $\kappa h_1$, we obtain
	\be \label{eq:height-kernel}
	T_\kappa(h_1,h_2)=\kappa e^{-\kappa(h_1+h_2)}\sum_{j=0}^\infty\frac{(\kappa^2h_1h_2)^j}{(j!)^2}.
	\ee
	For independent Poisson counts of means $\kappa h_1,\kappa h_2$,
	$T_\kappa/\kappa$ is the probability of equal counts by \eqref{eq:height-kernel}.
	Hence $T_\kappa(h_1,h_2)\in[0,\kappa]$. For a smooth approximation
	\eqref{eq:lift-elementary}, applying \eqref{eq:lift-intertwining}
	to $G_y(h)=G(y,h)$ as in Section~\ref{app:height} yields
	\[
	 -\pa_{h_1}(\mathcal B_{1/\kappa}G_y)(h_1)
	 =\int_0^\infty T_\kappa(h_1,h_2)(-G_y'(h_2))\dd h_2.
	\]
	The corresponding formula for $F_x$ and symmetry of $T_\kappa$ yield
	\be\label{eq:pair-representation}
J_\kappa(F_x,G_y)+J_\kappa(G_y,F_x)
		=\int_0^\infty\int_0^\infty T_\kappa(h_1,h_2)[F_x(h_1)(-G_y'(h_2))+(-F_x'(h_1))G_y(h_2)]\dd h_1\dd h_2.		
	\ee
	
	\begin{proof}[Proof of Lemma \ref{lem:edge}]
	Steps~1--4 use the smooth approximations in \eqref{eq:lift-elementary}.
	 We write $a=-\pa_{h_1}$ and $b=-\pa_{h_2}$
	and evaluate $F,G$ at $(x,h_1),(y,h_2)$, respectively.
		
		\textbf{Step 1.} Convexity at the two points.
		
	By log-convexity in $(x,\zeta)$, the Hessian of
	$F(x+\lam,h_1-\rho-\lam^2/2)$ in $(\lam,\rho)$ at zero is
	positive semidefinite, since $\zeta=h_1+x^2/2+\lam x-\rho$ is affine.
	Applying the same argument to $G$ and using continuity at height zero,
	we find
		\[
		\begin{pmatrix}
			\pa_x^2F+aF&a\pa_xF\\
			a\pa_xF&a^2F
		\end{pmatrix}\succeq 0,\quad
		\begin{pmatrix}
			\pa_y^2G+bG&b\pa_yG\\
			b\pa_yG&b^2G
		\end{pmatrix}\succeq 0.
		\]
	We multiply the first matrix on the left by
	$\bigl(\begin{smallmatrix}0&-1\\1&x-y\end{smallmatrix}\bigr)$ and on the
	right by its transpose. The resulting matrix is positive semidefinite,
	so its product with the second matrix has nonnegative trace.
	With $\mathcal Z=b\pa_x-a\pa_y$, we expand the trace to obtain
		\be \label{eq:tensorsquare}
		0\leq[\mathcal Z^2+2(x-y)ab\mathcal Z+(x-y)^2a^2b^2+ab(a+b)](FG).
		\ee
		Since $[\mathcal Z,x-y]=a+b$, the operator in \eqref{eq:tensorsquare} equals $(\mathcal Z+(x-y)ab)^2$.
		
  \textbf{Step 2.} Integration in the two spatial variables.

	For fixed $h_1,h_2$ we integrate \eqref{eq:tensorsquare} against
	$k_\kappa(x,y)\varphi(x)\dd x\dd y$ on $\R^2$. When integrating by parts in $x,y$,
	we regard $a,b$ as commuting formal variables. After integration by parts, $a,b$ act only on $FG$. With
	$D_\kappa=ab+\kappa(a+b)$ we have
	\[
	 (-\mathcal Z+(x-y)ab)(k_\kappa\varphi)
	 =k_\kappa(-\mathcal Z+(x-y)D_\kappa)\varphi.
	\]
	Applying the identity twice and using \eqref{eq:lift-elementary-derivatives}
	to discard the boundary terms, we obtain
		\begin{align}
			0\leq&\,\iint_{\R^2}k_\kappa(x,y)\Big\{\varphi(x)[(x-y)^2D_\kappa^2-(a+b)D_\kappa]\notag\\
			&\,-2(x-y)\varphi'(x)bD_\kappa+\varphi''(x)b^2\Big\}[F(x,h_1)G(y,h_2)]\dd x\dd y.
			\label{eq:edge-parts}
		\end{align}
		
		\textbf{Step 3.} Boundary values.
		
		To recover $F(x,0)G(y,0)$ in \eqref{eq:edge-parts}, we construct
		a positive left inverse of $D_\kappa$ using \eqref{eq:height-kernel}.
		For smooth $H$ on $[0,+\infty)^2$ decaying exponentially in $h_1+h_2$
		together with all derivatives, we define
		\[
		(I_\kappa H)(h_1,h_2)=\frac{1}{\kappa}\int_0^\infty\int_0^\infty T_\kappa(\xi,\tau)H(h_1+\xi,h_2+\tau)\dd\xi\dd\tau.
		\]
	 Direct differentiation of
	\eqref{eq:height-kernel} yields
	\[
	 (\pa_{\xi\tau}+\kappa\pa_\xi+\kappa\pa_\tau)T_\kappa=0,
	 \quad T_\kappa(\xi,0)=T_\kappa(0,\xi)=\kappa e^{-\kappa\xi}.
	\]
	From the Poisson weights in the proof of \eqref{eq:poisson-diff}, we obtain
	$|\pa_\xi T_\kappa|,|\pa_\tau T_\kappa|\le2\kappa^2$,
	hence $|\pa_{\xi\tau}T_\kappa|\le4\kappa^3$.
	Integrating by parts in $I_\kappa D_\kappa H$, we find no interior term
	by the equation for $T_\kappa$ and no terms on $\xi=0$ or $\tau=0$ since
	$(\pa_\xi+\kappa)T_\kappa(\xi,0)=(\pa_\tau+\kappa)T_\kappa(0,\tau)=0$.
	Exponential decay excludes contributions at infinity, leaving
	$I_\kappa D_\kappa H=T_\kappa(0,0)H/\kappa=H$.
		
		\textbf{Step 4.} The cutoff terms.
		
	For $H$ as in Step 3, $I_\kappa H$ decays exponentially since
	$T_\kappa/\kappa\le1$. Moreover, $I_\kappa$ commutes with $a,b$.
	Thus \eqref{eq:lift-elementary-derivatives}
	and Fubini's theorem justify applying $\kappa I_\kappa^2$ inside
	\eqref{eq:edge-parts}. At $h_1=h_2=0$, Step 3 and
	\eqref{eq:pair-representation} imply
	\[
	 \kappa I_\kappa((a+b)(FG))(0,0)
	 =J_\kappa(F_x,G_y)+J_\kappa(G_y,F_x).
	\]
	In \eqref{eq:edge-parts}, the term multiplying $\varphi$ now equals
	$\kappa(x-y)^2F(x,0)G(y,0)-J_\kappa(F_x,G_y)-J_\kappa(G_y,F_x)$.
	For $m=1,2$, monotonicity and convexity in height imply
	$a^mF,b^mG\ge0$. All terms in the expansion of $D_\kappa^m(FG)$
	are therefore nonnegative, so
	\[
	 0\le \kappa^m b^m(FG)\le D_\kappa^m(FG),\quad
	 0\le\kappa^m I_\kappa^m b^m(FG)\le FG.
	\]
	Using $m=1$ for $\varphi'$ and $m=2$ for $\varphi''$, we obtain
	\eqref{eq:edge} for the smooth approximations.
		
		\textbf{Step 5.} Passing to the limit.
		
	By \eqref{eq:poisson-diff} and bounded convergence, we have
	\[
	 -\pa_h(\mathcal B_{1/\kappa}[G_\var(y,\cdot)])(h)
	 =\kappa\mathbb E_{1/\kappa,h}[G_\var(y,Z)-G_\var(y,Z_1)]
	 \to -\pa_h(\mathcal B_{1/\kappa}G_y)(h),
	\]
	and similarly for $F_\var$. We apply Fatou's lemma to the nonnegative
	integrands on the left of \eqref{eq:edge} using \eqref{eq:height-pair}.
	On the right, dominated convergence applies with the integrable majorant
	$C\ind_{\operatorname{supp}\varphi}(x)(1+(x-y)^2)e^{-\kappa(x-y)^2/2}$.
		\end{proof}

	To prove sharpness in \eqref{eq:edge}, we take $\kappa=1$ and $F(x,h)=G(x,h)=e^{-h-x^2/2}$.
	By \eqref{eq:lift-transform},
	$J_1(F_x,G_y)=J_1(G_y,F_x)=F(x,0)G(y,0)/3$. Since
	\[
	 k_1(x,y)F(x,0)G(y,0)=e^{-(x+y)^2/4}e^{-3(x-y)^2/4},
	\]
	the mean of $(x-y)^2$ under the normalized Gaussian weight is $2/3$.
	For $0\le\varphi\in C_c^2(\R)$ with $\varphi(0)=1$, we use
	$\varphi(x/R)$ in \eqref{eq:edge}. Dominated convergence as
	$R\to\infty$ yields equality with a positive limit, proving sharpness.
	
	For the terms involving $\ell$, we recall from the definitions after \eqref{half:envelope} and in \eqref{gauss:scales}
	that $\envM=\envM(R)$, $\rho=(R^\delta\envM)^{-1/(4N)}$ and $\ell=1/(\rho R^2)$.
	
	\begin{proof}[Proof of Lemma \ref{lem:damp}] The proof is divided into the following steps.

		\textbf{Step 1.} Choosing the exponents.
		
		For fixed $R\ge1$, we choose $s_q=s_q(R)$ and $s_p=s_p(R)$ as follows. We set $s_q=2q-1$ if
		\be \label{gauss:small}
		d_q>0\quad \text{ and }\quad R^{\hmu+\frac{\delta}{2}}\inf_{B_{8R}}A\leq C_*,
		\ee
		and $s_q=q-1$ otherwise. For $s_p$, we replace $(q,d_q,A)$ by $(p,d_p,B)$.
		
		To compare the exponents, we set $U_R=R^\sigma\inf_{B_{8R}}u$ and $V_R=R^\tau\inf_{B_{8R}}v$.
		With $r_p,r_q$ from \eqref{sel:powers}, the proof of \eqref{mixmass} yields
		\[
		 U_R+V_R\le C,\quad U_R\ge cV_R^{r_p},\quad V_R\ge cU_R^{r_q}.
		\]
		If $s_q\ne r_q$, then $d_q>0$ but \eqref{gauss:small} fails.
		Restricting the Newton integral for $v$ in \eqref{mix} to $B_{8R}$, we find
		\[
		V_R\geq cR^{\tau+2-(q-1)\sigma}(\inf_{B_{8R}}A)U_R^{q-1}.
		\]
		By $2q\sigma=\sigma+\tau+2+N-\mu$ and \eqref{sel:delta}, the exponent of $R$ equals
		\[
		\sigma+\tau+2-q\sigma=\frac{\sigma+\tau+2-N+\mu}{2}=\hmu+\frac{\delta}{2}.
		\]
		Consequently $V_R/U_R^{s_q}\ge cC_*$ if $s_q\ne r_q$, and similarly
		$U_R/V_R^{s_p}\ge cC_*$ if $s_p\ne r_p$. Each unchanged exponent
		yields a ratio of at least $c$. If $s_ps_q\le1<r_pr_q$, at least
		one exponent changes, so for $C_*\ge1$, we obtain
		\[
		 \max\{1,C\}\ge V_R^{1-s_p s_q}
		 =\frac{V_R}{U_R^{s_q}}\Big(\frac{U_R}{V_R^{s_p}}\Big)^{s_q}
		 \ge c\min\{C_*,C_*^{s_q}\}.
		\]
		Since $s_q\in\{q-1,2q-1\}$ and $c,C$ are independent of $R,C_*$,
		choosing $C_*$ sufficiently large rules out $s_ps_q\le1$ uniformly in $R$. Thus
		\be \label{gauss:product}
		s_p s_q>1\quad \text{ for all }\, R\geq 1.
		\ee
		
		Now suppose $s_q=2q-1$. For $x,x'\in B_{8R}$ and $|x-y|>\rho R$,
		$|x'-y|\le(1+16/\rho)|x-y|$ by the triangle inequality. Hence
		\[
		d_q\int_{\R^N\setminus\overline B_{\rho R}(x)}\K(x-y)u(y)^q\dd y\leq C\rho^{-\mu}\inf_{B_{8R}}A.
		\]
		 By \eqref{sel:measures} and \eqref{half:envelope}, we have
		\[
		d_q(16R)^{-\mu}\Big(\int_{B_{8R}}u(x)^q\dd x\Big)^2\leq\nu_q(B_{8R}\times B_{8R})\leq C\envM.
		\]
		Thus $\int_{B_{8R}}u(x)^q\dd x\le CR^{\hmu}\envM^{1/2}$.
		Integrating the potential estimate against $u^q$ on $B_{8R}$ and using
		symmetry of $\nu_q$, $\beta_q\le\inf_{B_{8R}}A$ and \eqref{gauss:small}, we obtain
		\be\label{gauss:far}
			\nu_q\{(x,y)\in\mathcal A_{8R}:|x-y|>\rho R\}+\beta_q\int_{B_{8R}}u(x)^q\dd x\leq C\rho^{-\mu}R^{-\hmu-\frac{\delta}{2}}R^{\hmu} \envM^{\frac{1}{2}}
			=C\envM\rho^{2N-\mu}\leq C\envM\rho,
		\ee
		where the last two steps use $R^{-\delta}=\envM\rho^{4N}$ and $\mu<N$. If $s_p=2p-1$, the same argument applies to $\nu_p$.
		
		For $i=p,q$ with $s_i=2i-1$, we use $|\eta(x)-\eta(y)|\le C\rho$
		on $|x-y|\le\rho R$ and \eqref{gauss:far} on $|x-y|>\rho R$.
		Combining the two estimates with \eqref{half:envelope}, we obtain
		\[
		\iint_{\R^N\times\R^N}|\eta(x)-\eta(y)|\dd\nu_i(x,y)\leq C\envM\rho.
		\]
		
		\textbf{Step 2.} Comparison with the boundary values.
		
		For $F\in\{u,v,A,B,f,g\}$ and $z=\ell h$, we write
		\[
		\widetilde F_R(x,z)=\frac{F(x,z/\ell)}{F(x)}\quad \text{ for }\,(x,z)\in\R^N\times[0,+\infty).
		\]
		Positivity and monotonicity in $h$ imply $\widetilde F_R(x,z)\in(0,1]$.
		Moreover, by \eqref{ht:fields}, we have
		\[
		\widetilde f_R=e^{-z}\widetilde A_R(\widetilde u_R)^{q-1},\quad \widetilde g_R=e^{-z}\widetilde B_R(\widetilde v_R)^{p-1}.
		\]
		For fixed $R$ and $F\in\{u,A\}$, we define
		\[
		I_F(t)=\frac{1}{\envM}\int_{\R^N}\eta(x)m_q(x)\int_0^\infty e^{-z}\widetilde F_R(x,z)^t\dd z\dd x,\quad t>0.
		\]
		For $F\in\{v,B\}$ we replace $m_q$ by $m_p$.
		Each subscript specifies the weight even when functions coincide.
		We fix $\zeta\in(0,\min\{1,n/2,\mu/2\})$.
		Steps~3 and~4 establish, for $t\ge1$,
		\begin{align}
			I_v(t)\leq&\,\frac{1}{\envM}\int_{\R^N}\eta(y)m_q(y)\int_0^\infty \widetilde f_R(y,z)^t\dd z\dd y+C\rho^\zeta,\label{gauss:j}\\
			I_{A}(t)\leq&\,I_u(qt)+C\rho^\zeta\quad \text{ if }\, s_q=2q-1,\label{gauss:h}
		\end{align}
		where $C$ is independent of $t,R$. Interchanging the equations yields the corresponding estimates for $I_u$ and $I_B$.
		
		\textbf{Step 3.} Integration of the height average.
		
	For $\theta>0$, we integrate the Poisson weights in $z$ and sum the conditional
	densities for positive counts to obtain
	\[
	 \int_0^\infty \mathbb P_{\theta,z}(\mathsf M=j)\dd z=\theta
	 \quad(j\in\N_0),\quad
	 \frac{e^{-s/\theta}}{\theta}\sum_{j=1}^\infty
	 \frac{(s/\theta)^{j-1}}{(j-1)!}=\frac1\theta\quad(s>0).
	\]
	Since $Z=0$ for $\mathsf M=0$, Tonelli's theorem yields, for $H\ge0$,
	\[
	 \int_0^\infty(\mathcal B_\theta H)(z)\dd z
	 =\theta H(0)+\int_0^\infty H(s)\dd s.
	\]
	For measurable $H\colon[0,+\infty)\to[0,1]$, we deduce
		\be \label{gauss:average}
		\int_0^\infty e^{-z}[(\mathcal B_\theta H)(z)]^t\dd z\leq\int_0^\infty H(s)^t\dd s+\min\{1,\theta\}\quad \text{ for }\, t\geq 1.
		\ee
		For $\theta\le1$, we use Jensen's inequality, $e^{-z}\le1$ and the integral identity for $H^t$.
		For $\theta>1$, $(\mathcal B_\theta H)(z)\in[0,1]$ suffices.
		
		\textbf{Step 4.} Comparing the two energy densities.
		
		For $(L,\gamma)=(\G,n)$ or $(\K,\mu)$ and $x\ne y$, we recall the probability measure
		$\mathbb P^L_{\kappa\mid x,y}$ defined after \eqref{ht:freq}.
		With $z=\ell h$, \eqref{ht:fields} becomes
		\[
		\widetilde v_R(x,z)=\int_{\R^N}\frac{\G(x-y)f(y)}{v(x)}
		\int_0^\infty\Big(\mathcal B_{\frac{\ell}{\kappa}}[\widetilde f_R(y,\cdot)]\Big)(z)\dd\mathbb P^{\G}_{\kappa\mid x,y}(\kappa)\dd y.
		\]
		Under the rescaling, the Poisson count does not change and each exponential
		variable has mean $\ell/\kappa$. By \eqref{mix}, the outer density integrates
		to one. Multiplying by the weight in $I_v$, we find
		\[
		v(x)g(x)\frac{\G(x-y)f(y)}{v(x)}\dd x\dd y=\dd\Pi(y,x).
		\]
		By \eqref{sel:measures}, the $y$-marginal of $\dd\Pi(y,x)$ is $m_q(y)\dd y$.
		
		We first apply Jensen's inequality to the averages in $y$ and $\kappa$.
		By \eqref{gauss:average} with $\theta=\ell/\kappa$, the error is at most
		\[
		\frac{1}{\envM}\iint_{\R^N\times\R^N}\eta(x)\mathbb E^{\G}_{\kappa\mid x,y}\Big[\min\Big\{1,\frac{\ell}{\kappa}\Big\}\Big]\dd\Pi(y,x).
		\]
		By \eqref{pi:far}, $|x-y|>\rho R$ contributes at most $C\rho$.
		For $|x-y|\in(0,\rho R]$, \eqref{gauss:scales} implies $\ell|x-y|^2\le\rho$.
		Taking $X=\kappa|x-y|^2$ and $b=-\zeta>-\gamma/2$ in \eqref{ht:law}, we obtain
		\[
		\mathbb E^L_{\kappa\mid x,y}\Big[\min\Big\{1,\frac{\ell}{\kappa}\Big\}\Big]\leq(\ell|x-y|^2)^\zeta\mathbb E^L_{\kappa\mid x,y}[X^{-\zeta}]\leq C\rho^\zeta.
		\]
		By \eqref{ht:fields}, $\widetilde f_R(y,z)\le e^{-z}$. Thus for $t\ge1$,
		the error in replacing $\eta(x)$ by $\eta(y)$ is at most
		\[
		 \frac1{t\envM}\iint_{\R^N\times\R^N}|\eta(x)-\eta(y)|\dd\Pi(y,x)
		 \le C\rho
		\]
		by \eqref{gauss:balance}. Integration in $x$ now proves \eqref{gauss:j}.
		
		For $s_q=2q-1$, Jensen's inequality for $\widetilde A_R$ includes
		the value $1$ with weight $\beta_q/A(x)$. By \eqref{gauss:far},
		its contribution is at most $\envM^{-1}\int_{\R^N}\eta(x)\beta_q u(x)^q\dd x\le C\rho$.
		Multiplying the remaining measure by $m_q(x)\dd x$ yields
		$\dd\nu_q(x,y)\dd\mathbb P^{\K}_{\kappa\mid x,y}(\kappa)$.
		By \eqref{ht:fields}, we now replace $\widetilde f_R(y,z)$ by
		\[
		 \frac{\rho_q(y,z/\ell)}{\rho_q(y,0)}
		 =e^{-z}\widetilde u_R(y,z)^q.
		\]
		For $t\ge1$, the averaging error in \eqref{gauss:average} is bounded,
		as above with $\gamma=\mu$, by
		\[
		 \frac{C}{\envM}\Big(\rho^\zeta\nu_q(\mathcal A_{8R})
		 +\nu_q\{(x,y)\in\mathcal A_{8R}:|x-y|>\rho R\}\Big)
		 \le C\rho^\zeta
		\]
		by \eqref{half:envelope} and \eqref{gauss:far}. Replacing $\eta(x)$ by $\eta(y)$
		costs at most $C\rho/t$ by Step 1. Since $e^{-tz}\le e^{-z}$ for $t\ge1$ and
		$\nu_q$ has marginal density $m_q-\beta_qu^q\le m_q$, we obtain \eqref{gauss:h}.
		
		\textbf{Step 5.} Iterating the integral estimates.
		
		For $s_q=q-1$, we use $\widetilde A_R\le1$ in \eqref{gauss:j}.
		For $s_q=2q-1$, the weighted arithmetic--geometric mean inequality implies
		\[
		(\widetilde u_R)^{(q-1)t}(\widetilde A_R)^t\leq\frac{q-1}{2q-1}(\widetilde u_R)^{(2q-1)t}+\frac{q}{2q-1}(\widetilde A_R)^{\frac{(2q-1)t}{q}}.
		\]
		Applying \eqref{gauss:h} at $(2q-1)t/q\ge1$ brings the second term
		to the same exponent $(2q-1)t$ as the first. Using $e^{-tz}\le e^{-z}$
		in \eqref{gauss:j} and interchanging the equations, we obtain
		\be \label{gauss:iter}
		I_v(t)\leq I_u(s_qt)+C\rho^\zeta,\quad I_u(t)\leq I_v(s_pt)+C\rho^\zeta\quad \text{ for }\, t\geq 1.
		\ee
		Since $\widetilde f_R,\widetilde g_R\le e^{-z}$,
		\eqref{gauss:j} and its counterpart for $I_u$ imply $I_v(t)+I_u(t)\le C/t+C\rho^\zeta$.
		
		Since $s_p\ge p-1$ and $s_q\ge q-1$, we start at
		\[
		t_0=\max\Big\{1,\frac{1}{p-1},\frac{1}{q-1}\Big\}.
		\]
		For $t\ge t_0$, two applications of \eqref{gauss:iter} replace $t$ by
		$s_ps_qt$, which exceeds $t$ by \eqref{gauss:product}. After $j\in\N_0$ iterations, we obtain
		\[
		I_v(t_0)+I_u(t_0)\leq I_v((s_p s_q)^jt_0)+I_u((s_p s_q)^jt_0)+Cj\rho^\zeta\leq\frac{C}{(s_p s_q)^jt_0}+C(j+1)\rho^\zeta.
		\]
		We choose the least $j\ge0$ with $(s_ps_q)^jt_0\ge\rho^{-\zeta}$.
		Since $s_ps_q$ takes only finitely many values, all greater than one,
		$j\le C(1+|\ln\rho|)$. By \eqref{half:envelope}, the measures defining
		$I_u,I_v$ have uniformly bounded mass. H\"older's inequality yields
		\[
		I_u(1)+I_v(1)\leq C[(1+|\ln\rho|)\rho^\zeta]^{\frac{1}{t_0}}\leq C\rho^{\frac{\zeta}{2t_0}}.
		\]
		Returning to $h=z/\ell$ and using $\widetilde f_R,\widetilde g_R\le e^{-z}$, we find
		\[
		\ell\int_{\R^N}\eta(x)\int_0^\infty[m_q(x,h)+m_p(x,h)]\dd h\dd x
		\leq \envM[I_u(1)+I_v(1)]\leq C\envM\rho^{\frac{\zeta}{2t_0}}.
		\]
		Since $\rho\in(0,1]$, \eqref{gauss:damp} follows with $\var=\min\{1/4,\zeta/(2t_0)\}$.
		\end{proof}
	

\begin{proof}[Proof of Lemma \ref{half:main}]
	\textbf{Step 1.} Estimating the Hartree density on balls.
	
	For \eqref{plus}, $\delta=0$ and $\rho=\envM^{-1/(4N)}$.
	Decreasing $\var$ in \eqref{gauss:target} shrinks the integration region
	and increases the right-hand side, so we may take $\var\in(0,1]$.
	We set $\xi=\var/(4N)$ and $r=R\rho^\var=R\envM^{-\xi}$.
	For the $u^q$ term in \eqref{gauss:target}, we obtain
	\be \label{half:far}
	\int_{B_{4R}}\int_{\R^N\setminus\overline B_r(x)}\frac{u(x)^qu(z)^q}{|x-z|^\mu}\dd z\dd x\leq C\envM^{1-\xi}.
	\ee
	Taking $\eta=\eta_R$ in \eqref{gauss:balance} and using
	\eqref{gauss:target}, we obtain
	\[
	 C_{\G}(R)+\int_{B_{2R}}(\beta_q u^q+\beta_p v^p)(x)\dd x
	 \le C\envM(\rho+\rho^\var)\le C\envM^{1-\xi}.
	\]
	By \eqref{plus}, $u^q(\K*u^q)\le uf$.
	Splitting $B_R\times B_R$ at $|x-z|=r$ and using \eqref{half:far}
	for $|x-z|>r$, we find
	\[
	 \Big(\int_{B_R}u(x)^q\dd x\Big)^2
	 \le r^\mu\mathcal E(R)+CR^\mu\envM^{1-\xi}
	 \le CR^\mu(\envM^{1-\mu\xi}+\envM^{1-\xi}).
	\]
	Taking square roots with $\zeta=\min\{1,\mu\}\xi/2$ and $\envM\ge1$ yields
		\be \label{half:density}
		\int_{B_R}u(x)^q\dd x\leq CR^{\hmu} \envM^{\frac{1}{2}-\zeta}.
		\ee
		
	\textbf{Step 2.} Estimating the auxiliary potentials.
	
	For $y\in B_R$ and $|x|\in(2^jR,2^{j+1}R]$, $j\ge1$, we have
	$|x-y|\ge2^{j-1}R$. Applying \eqref{half:density} at radius $2^{j+1}R$
	and summing with \eqref{half:envelope} and $\ellmu-\hmu=N/2$ yields
	\begin{align}
		\int_{\R^N\setminus\overline B_{2R}}\cL(y-x)u(x)^q\dd x
		\leq&\,C\sum_{j=1}^\infty(2^jR)^{-\ellmu}(2^{j+1}R)^{\hmu} \envM(2^{j+1}R)^{\frac{1}{2}-\zeta}\notag\\
		\leq&\,CR^{-\frac{N}{2}}\envM^{\frac{1}{2}-\zeta}\sum_{j=1}^\infty2^{-\frac{jN}{2}+(j+1)\gamma_0\Big(\frac{1}{2}-\zeta\Big)}\notag\\
		\leq&\,CR^{-\frac{N}{2}}\envM^{\frac{1}{2}-\zeta},\label{half:tail}
	\end{align}
	where the series converges because $\gamma_0<N-1$.
	For the integral over $B_{2R}$, we use \eqref{half:density},
	\eqref{sy:L} and Tonelli's theorem as in the proof of \eqref{sy:pbound}.
	\[
	\begin{aligned}
	 \int_{B_R}(\cL*(u^q\ind_{B_{2R}}))(y)\dd y
	   &\le \int_{B_{2R}}u(x)^q\dd x\int_{B_{3R}}\cL(z)\dd z
	   \le CR^{N/2}\envM^{1/2-\zeta},\\
	 \int_{\R^N}|(\cL*(u^q\ind_{B_{2R}}))(y)|^2\dd y
	   &\le\mathcal E(2R)\le C\envM.
	\end{aligned}
	\]
	Adding the contribution from \eqref{half:tail} in $L^1(B_R)$ and $L^2(B_R)$, we obtain
		\be \label{half:mass}
		\int_{B_R}P(y)\dd y\leq CR^{\frac{N}{2}}\envM^{\frac{1}{2}-\zeta},\quad \int_{B_R}P(y)^2\dd y\leq C\envM.
		\ee
		By \eqref{half:envelope}, \eqref{half:mass} also holds on $B_{cR}$ for each fixed $c\geq 1$, with a constant depending on $c$.
		
	\textbf{Step 3.} Short and long intervals.
	
	In \eqref{sy:errors}, $\eta_R(y)=\chi_R(J^P_{\ve,y,\tau})=0$ for $|y|\ge2R$.
For $\kappa=\envM^{-\zeta/(2N)}\le1$ and $|J^P_{\ve,y,\tau}|\le\kappa R$,
we have $\eta_R(y)-\chi_R(J^P_{\ve,y,\tau})\in[0,C\kappa]$
since $|\nabla\eta_R|\le C/R$.
	By \eqref{half:mass}, the short intervals therefore contribute at most $C\kappa\int_{B_{2R}}P(y)^2\dd y\leq C\kappa \envM$.
		
		For almost every $y\in B_{2R}$ and $\tau\in(0,P(y))$, if $|J^P_{\ve,y,\tau}|>\kappa R$, at least one of the two segments from $y$ to $y\pm(\kappa R/2)\ve$ is contained in $\{P>\tau\}$. Hence
		\[
		\tau\frac{(\frac{\kappa R}{2})^N}{N}\ind_{\{|J^P_{\ve,y,\tau}|>\kappa R\}}\leq\int_0^{\frac{\kappa R}{2}}[P(y+t\ve)+P(y-t\ve)]t^{N-1}\dd t.
		\]
		Averaging over $\ve$ in polar coordinates and using
		$B_{\kappa R/2}(y)\subset B_{3R}$, $\kappa^N=\envM^{-\zeta/2}$ and \eqref{half:mass}, we find
		\[
		\operatorname*{avg}_{\ve\in\S^{N-1}}\ind_{\{|J^P_{\ve,y,\tau}|>\kappa R\}}\leq\frac{C}{\tau(\kappa R)^N}\int_{B_{3R}}P(x)\dd x\leq\frac{C\envM^{\frac{1-\zeta}{2}}}{\tau R^{\frac{N}{2}}}.
		\]
	Since $\min\{1,a\}\le\sqrt a$ for $a\ge0$,
	we use the square root of the estimate above for the average in \eqref{sy:errors}.
	Integrating $\tau^{-1/2}$ on $(0,P(y))$ and applying H\"older's inequality with \eqref{half:mass} yields
	\[
	 L_P(R)\le C\kappa\envM
	 +CR^{-N/4}\envM^{(1-\zeta)/4}\int_{B_{2R}}P(y)^{3/2}\dd y
	 \le C(\envM^{1-\zeta/(2N)}+\envM^{1-\zeta/4}).
	\]
		
		\textbf{Step 4.} Comparing the cutoff at two points.
		
	In $C_{\cL}(R)$ from \eqref{sy:errors}, $|x|>4R$ contributes only
	for $y\in B_{2R}$. By \eqref{half:tail} and \eqref{half:mass} at radius $2R$,
	the term with $u(x)^qP(y)$ on $|x|>4R$ contributes at most $C\envM^{1-2\zeta}$.

	For $x\in B_{4R}$, we set $s=R\envM^{-\xi/2}$. On $|x-y|\le s$,
	$|\eta_R(x)-\eta_R(y)|\le Cs/R$. By \eqref{sy:potentials}, the integral
	over this region is at most $C(s/R)\mathcal E(4R)\le C\envM^{1-\xi/2}$.
	On $|x-y|>s$ we insert $P=\cL*u^q$ and use
	\[
	 \int_{\R^N\setminus\overline B_s(x)}\cL(x-y)\cL(y-z)\dd y
	 \le C\K(x-z)
\left\{\begin{aligned}
    	  &1&&\text{ if }\,|x-z|>r,\\
	  &(r/s)^\mu&&\text{ if }\, |x-z|\le r.
\end{aligned}\right.
	\]
	Indeed, \eqref{sy:L} suffices unless $|x-z|\le r$ and $s\ge2r$.
	In that case $|y-z|\ge|x-y|/2$ and the integral is at most
	$C\int_s^\infty t^{N-1-2\ellmu}\dd t=Cs^{-\mu}$.
	Integrating against $u(x)^qu(z)^q\dd x\dd z$ over $B_{4R}\times\R^N$ and applying \eqref{half:far} yields
	\[
	 C\envM^{1-\xi}+C(r/s)^\mu\mathcal E(4R)
	 \le C(\envM^{1-\xi}+\envM^{1-\mu\xi/2}).
	\]
	Repeating Steps~1--4 with $v^p,Q$, we estimate $L_Q(R)$ and the term
	with $v(x)^pQ(y)$ in $C_{\cL}(R)$. Since $2\zeta=\min\{\xi,\mu\xi\}$ and $N\ge3$,
	every exponent is at most $\theta=1-\zeta/(2N)<1$.
	Applying \eqref{sy:cut} now proves \eqref{powergain}.
		\end{proof}
		
	\begin{proof}[Proof of Lemma \ref{rad:constant}]
	By translation, we may take the center of symmetry at zero and set $r=e^t$.
	By radial integration, $u',v'<0$ for $r>0$. Since $\beta_q,\beta_p\ge0$,
	\eqref{simp:powers} still holds and $\mathcal U,\mathcal V$ remain bounded.
	Restricting the Newton integrals in \eqref{plus} to $B_r$
	and using \eqref{intro:ab}, we obtain
	\[
	 \mathcal U(t)\ge c\beta_p e^{\hmu t}\mathcal V^{p-1},\quad
	 \mathcal V(t)\ge c\beta_q e^{\hmu t}\mathcal U^{q-1}.
	\]
	Suppose $\beta_p+\beta_q>0$. For $\beta_p>0$,
	$\mathcal V^{p-1}\le C\beta_p^{-1}e^{-\hmu t}\to0$ as $t\to\infty$,
	so $\mathcal U\to0$ by \eqref{simp:powers}.
	For $\beta_q>0$, we interchange the profiles. In either case,
	\[
	 e^{\hmu t}(\beta_q\mathcal U^q+\beta_p\mathcal V^p)
	 \le C\mathcal U\mathcal V\to0.
	\]
	Since $-r^{N-1}u'$ is increasing, integration from $r$ to $\infty$
	yields $-ru'\le nu$, and similarly $-rv'\le nv$. Thus
	$|\mathcal U'|\le n\mathcal U$ and $|\mathcal V'|\le n\mathcal V$.

	We repeat the proof of \eqref{simp:pohoz}, integrating the extra terms
	$\beta_q e^{\hmu t}(\mathcal U^q)'/q$ and
	$\beta_p e^{\hmu t}(\mathcal V^p)'/p$ by parts. All boundary terms
	at $-\infty$ are zero by regularity at the origin. We obtain
		\begin{align*}
			&\mathcal U'\mathcal V'-\alpha\beta\mathcal U\mathcal V
			+\frac{\mathcal U^q}{q}(\mathscr K*\mathcal U^q+\beta_q e^{\hmu t})
			+\frac{\mathcal V^p}{p}(\mathscr K*\mathcal V^p+\beta_p e^{\hmu t})\\
			=&\,\frac{J_q[\mathcal U]}{q}+\frac{J_p[\mathcal V]}{p}
			+\frac{\hmu\beta_q}{q}\int_{-\infty}^t e^{\hmu s}\mathcal U(s)^q\dd s
			+\frac{\hmu\beta_p}{p}\int_{-\infty}^t e^{\hmu s}\mathcal V(s)^p\dd s.
		\end{align*}
	Since $\mathscr K\in L^1(\R)$ and $\mathcal U,\mathcal V$ are bounded,
	$\mathscr K*\mathcal U^q$ and $\mathscr K*\mathcal V^p$ remain bounded.
	Hence the left-hand side tends to zero as $t\to\infty$.
	On the right, $J_q,J_p\ge0$ by Lemma \ref{simp:kernel}, while the sum of
	the last two terms is positive at $t=0$ and nondecreasing.
	Hence $\beta_q=\beta_p=0$.
		\end{proof}

	\medskip

		\noindent\textbf{Acknowledgments.}
	 Y. Guo is partially supported by the National Natural Science Foundation of China (No. 12271283) and National Key
R \& D Program (2023YFA1010002).	Z. Tang is partially supported by the National Natural Science Foundation
		of China (Grant Nos.~12471099 and 12271223).
		H. Wang is partially supported by the China Postdoctoral Science Foundation
		(Grant No. 2026M793418).

\medskip

	\noindent\textbf{Data availability.} No datasets were generated or analysed in this study.
	
	\medskip
	\noindent\textbf{Conflict of interest.} The corresponding author declares no conflict of interest on behalf of all authors.
	
	\medskip
	\noindent\textbf{AI declaration.} The authors used OpenAI models to explore proof strategies,
	verify calculations, and revise the exposition. The authors take responsibility for the final manuscript.


\begin{thebibliography}{99}
	


\bibitem{BG2010}
    M.-F.~Bidaut-V\'eron and H.~Giacomini,
    A new dynamical approach of Emden--Fowler equations and systems,
    \emph{Adv. Differential Equations} \textbf{15} (2010), 1033--1082.

\bibitem{BM1998}
    I.~Birindelli and E.~Mitidieri,
    Liouville theorems for elliptic inequalities and applications,
    \emph{Proc. Roy. Soc. Edinburgh Sect. A} \textbf{128} (1998), 1217--1247.

		\bibitem{BM2002}
		J. Busca and R. Man\'asevich, A Liouville-type theorem for Lane--Emden
		systems, \emph{Indiana Univ. Math. J.} \textbf{51} (2002), 37--51.


		\bibitem{CD2019}
		D. Cao and W. Dai, Classification of nonnegative solutions to a
		bi-harmonic equation with Hartree type nonlinearity,
		\emph{Proc. Roy. Soc. Edinburgh Sect. A} \textbf{149} (2019),
		no.~4, 979--994.


		\bibitem{CL2009}
		W. Chen and C. Li, An integral system and the Lane--Emden conjecture,
		\emph{Discrete Contin. Dyn. Syst.} \textbf{24} (2009), 1167--1184.

		\bibitem{CLO2005}
		W. Chen, C. Li, and B. Ou, Classification of solutions for a
		system of integral equations, \emph{Comm. Partial Differential
			Equations} \textbf{30} (2005), 59--65.

		\bibitem{CLO2006}
		W. Chen, C. Li, and B. Ou, Classification of solutions for an integral
		equation, \emph{Comm. Pure Appl. Math.} \textbf{59} (2006), 330--343.

\bibitem{CW2024}
    W.~Chen and Z.~Wang,
    A nonexistence result for the Choquard-type Hamiltonian system,
    \emph{Qual. Theory Dyn. Syst.} \textbf{23} (2024), Paper No.~62.

\bibitem{CDH2026}
    Y.~Chen, W.~Dai, and B.~Huang,
    Mixed order conformally invariant system with exponential growth and nonlocal
    nonlinear terms in critical dimensions,
    \emph{J. Differential Equations} \textbf{479} (2026), Paper No.~114632.

\bibitem{CLZ2022}
    X.~Cheng, K.~Li, and Z.~Zhang,
    Liouville-type theorems for generalized H\'enon--Lane--Emden Schr\"odinger systems
    in $\R^2$ and $\R^3$,
    \emph{Topol. Methods Nonlinear Anal.} \textbf{59} (2022), 331--357.

\bibitem{CH2019}
    Z.~Cheng and G.~Huang,
    A Liouville theorem for the subcritical Lane--Emden system,
    \emph{Discrete Contin. Dyn. Syst.} \textbf{39} (2019), 1359--1377.

\bibitem{CDFM1992}
    P.~Cl\'ement, D.~G.~de~Figueiredo, and E.~Mitidieri,
    Positive solutions of semilinear elliptic systems,
    \emph{Comm. Partial Differential Equations} \textbf{17} (1992), 923--940.

\bibitem{C2013}
    C.~Cowan,
    Liouville theorems for stable Lane--Emden systems and biharmonic problems,
    \emph{Nonlinearity} \textbf{26} (2013), 2357--2371.

		\bibitem{DFQ2018}
		W. Dai, Y. Fang, and G. Qin, Classification of positive solutions
		to fractional order Hartree equations via a direct method of moving
		planes, \emph{J. Differential Equations} \textbf{265} (2018),
		no.~5, 2044--2063.

		\bibitem{DLQ2021}
		W. Dai, Z. Liu, and G. Qin, Classification of nonnegative solutions
		to static Schr\"odinger--Hartree--Maxwell type equations,
		\emph{SIAM J. Math. Anal.} \textbf{53} (2021), no.~2, 1379--1410.

		\bibitem{DQ2023}
		W. Dai and G. Qin, Classification of solutions to conformally
		invariant systems with mixed order and exponentially increasing
		or nonlocal nonlinearity, \emph{SIAM J. Math. Anal.}
		\textbf{55} (2023), no.~3, 2111--2149.

		\bibitem{DGY2022}
		L. Du, F. Gao, and M. Yang, On elliptic equations with Stein--Weiss
		type convolution parts, \emph{Math. Z.} \textbf{301} (2022),
		2185--2225.

		\bibitem{DLY2025}
		L. Du, X. Li, and M. Yang, On the Lane--Emden conjecture with
		convolution part, \emph{J. London Math. Soc.} (2)
		\textbf{111} (2025), no.~1, e70064.

		\bibitem{DY2019}
		L. Du and M. Yang, Uniqueness and nondegeneracy of solutions for a
		critical nonlocal equation, \emph{Discrete Contin. Dyn. Syst.}
		\textbf{39} (2019), 5847--5866.

		\bibitem{ES2007}
		A. Elgart and B. Schlein, Mean field dynamics of boson stars,
		\emph{Comm. Pure Appl. Math.} \textbf{60} (2007), 500--545.

\bibitem{FG2014}
    M.~Fazly and N.~Ghoussoub,
    On the H\'enon--Lane--Emden conjecture,
    \emph{Discrete Contin. Dyn. Syst.} \textbf{34} (2014), 2513--2533.

		\bibitem{FF1994}
		D. G. de Figueiredo and P. L. Felmer, A Liouville-type theorem for
		elliptic systems, \emph{Ann. Scuola Norm. Sup. Pisa Cl. Sci.} (4)
		\textbf{21} (1994), 387--397.

		\bibitem{FS2005}
		D. G. de Figueiredo and B. Sirakov, Liouville type theorems,
		monotonicity results and a priori bounds for positive solutions of
		elliptic systems, \emph{Math. Ann.} \textbf{333} (2005), 231--260.

		\bibitem{GS1981a}
		B. Gidas and J. Spruck, A priori bounds for positive solutions of
		nonlinear elliptic equations, \emph{Comm. Partial Differential
		Equations} \textbf{6} (1981), 883--901.

		\bibitem{GS1981b}
		B. Gidas and J. Spruck, Global and local behavior of positive
		solutions of nonlinear elliptic equations, \emph{Comm. Pure Appl.
		Math.} \textbf{34} (1981), 525--598.

		\bibitem{GHPY2026}
		Y. Guo, Y. Hu, S. Peng, and T. Yuan, Classification of positive
		solutions to the critical Lane--Emden system, preprint (2026),
		\href{https://arxiv.org/abs/2610.27875}{arXiv:2610.27875}.

		\bibitem{GNTW2026}
		Y. Guo, M. Niu, Z. Tang, and H. Wang,
		A proof of the Hartree Lane--Emden conjecture, preprint (2026),
		\href{https://arxiv.org/abs/2612.26313}{arXiv:2612.26313}.

		\bibitem{GP2023}
		Y. Guo and S. Peng, Classification of solutions for mixed order
		conformally system with Hartree-type nonlinearity in $\R^n$,
		\emph{Bull. Math. Sci.} \textbf{13} (2023), no.~2, 2350002.

		\bibitem{H2007}
		F. Hang, On the integral systems related to Hardy--Littlewood--Sobolev
		inequality, \emph{Math. Res. Lett.} \textbf{14} (2007), no.~3, 373--383.

\bibitem{HZ2026}
    L.-H.~Huang and W.~Zou,
    Liouville-type theorems for stable solutions of the H\'enon--Lane--Emden system,
    \emph{J. Lond. Math. Soc. (2)} \textbf{113} (2026), Paper No.~e70412.

		\bibitem{HV1996}
		J. Hulshof and R. C. A. M. van der Vorst, Asymptotic behaviour
		of ground states, \emph{Proc. Amer. Math. Soc.} \textbf{124}
		(1996), no.~8, 2423--2431.

		\bibitem{L2020}
		P. Le, On classical solutions to the Hartree equation, \emph{J. Math.
		Anal. Appl.} \textbf{485} (2020), 123859.

		\bibitem{L2021}
		P. Le, Classical solutions to a Hartree type system,
		\emph{Math. Nachr.} \textbf{294} (2021), 2355--2366.

\bibitem{L2026}
    P.~Le,
    The polyharmonic H\'enon--Lane--Emden conjecture,
    preprint (2026), \href{https://arxiv.org/abs/2611.02448}{arXiv:2611.02448}.

		\bibitem{Lei2018}
		Y. Lei, Liouville theorems and classification results for a nonlocal
		Schr\"odinger equation, \emph{Discrete Contin. Dyn. Syst.} \textbf{38}
		(2018), 5351--5377.

\bibitem{L2022}
    H.~Li,
    A Liouville theorem for the H\'enon--Lane--Emden system in four and five dimensions,
    \emph{Adv. Nonlinear Stud.} \textbf{22} (2022), 517--533.

		\bibitem{LLW2025}
		K. Li, M. Li, and J. Wei, On a new region for the Lane--Emden
		conjecture in higher dimensions, preprint (2025),
		\href{https://arxiv.org/abs/2510.06613}{arXiv:2510.06613}.

\bibitem{LLZ2026}
    K.~Li, H.~Lu, and Z.~Zhang,
    The fractional H\'enon--Lane--Emden conjecture and some critical nonexistence
    phenomena,
    preprint (2026), \href{https://arxiv.org/abs/2610.22802}{arXiv:2610.22802}.

\bibitem{LYZ2024}
    K.~Li, M.~Yu, and Z.~Zhang,
    Liouville-type theorems for fractional Hardy--H\'enon systems,
    \emph{Nonlinear Differential Equations Appl.} \textbf{31} (2024), Paper No.~15.

\bibitem{LZ2019}
    K.~Li and Z.~Zhang,
    Proof of the H\'enon--Lane--Emden conjecture in $\R^3$,
    \emph{J. Differential Equations} \textbf{266} (2019), 202--226.

\bibitem{LZ2021}
    K.~Li and Z.~Zhang,
    Liouville-type theorem for higher-order Hardy--H\'enon system,
    \emph{Commun. Pure Appl. Anal.} \textbf{20} (2021), 3851--3869.

		\bibitem{LL2023}
		L. Li and Y. Lei, On Liouville theorems of a Hartree--Poisson system,
		\emph{Proc. Edinb. Math. Soc.} (2) \textbf{66} (2023), 1154--1178.

		\bibitem{Li2004}
		Y. Y. Li, Remark on some conformally invariant integral equations: the
		method of moving spheres, \emph{J. Eur. Math. Soc.} \textbf{6} (2004),
		153--180.

		\bibitem{LZ1995}
		Y. Y. Li and M. Zhu, Uniqueness theorems through the method of moving
		spheres, \emph{Duke Math. J.} \textbf{80} (1995), 383--417.

		\bibitem{LY1987}
		E. H. Lieb and H.-T. Yau, The Chandrasekhar theory of stellar collapse
		as the limit of quantum mechanics, \emph{Comm. Math. Phys.}
		\textbf{112} (1987), 147--174.

\bibitem{L1998}
    C.-S.~Lin,
    A classification of solutions of a conformally invariant fourth order equation in
    $\R^n$,
    \emph{Comment. Math. Helv.} \textbf{73} (1998), 206--231.

		\bibitem{L1985}
		P.-L. Lions, The concentration-compactness principle in the
		calculus of variations. The limit case, Part~1,
		\emph{Rev. Mat. Iberoam.} \textbf{1} (1985), no.~1, 145--201.

\bibitem{LZ2026}
    H.~Lu and Z.~Zhang,
    New result on Lane--Emden conjecture with exponents in a disk,
    preprint (2026), \href{https://arxiv.org/abs/2610.09526}{arXiv:2610.09526}.

\bibitem{LY2026}
    Q.~Lu and M.~Yang,
    Critical hyperbola for a mixed Lane--Emden system: existence and nonexistence,
    \emph{Commun. Pure Appl. Anal.} \textbf{29} (2026), 97--126.

\bibitem{LY2026arxiv}
    Q.~Lu and M.~Yang,
    Non-degeneracy for the critical Hartree type Lane--Emden system,
    preprint (2026), \href{https://arxiv.org/abs/2612.32672}{arXiv:2612.32672}.

\bibitem{MC2006}
    L.~Ma and D.~Chen,
    A Liouville type theorem for an integral system,
    \emph{Commun. Pure Appl. Anal.} \textbf{5} (2006), 855--859.

\bibitem{MYZ2022}
    M.~Melgaard, M.~Yang, and X.~Zhou,
    Regularity, symmetry and asymptotic behaviour of solutions for some
    Stein--Weiss-type integral systems,
    \emph{Pacific J. Math.} \textbf{317} (2022), 153--186.

\bibitem{MW2026}
    L.~Mei and J.~Wei,
    A proof of the fractional Lane--Emden conjecture,
    preprint (2026), \href{https://arxiv.org/abs/2610.10188}{arXiv:2610.10188}.

		\bibitem{M1993}
		E. Mitidieri, A Rellich type identity and applications, \emph{Comm.
		Partial Differential Equations} \textbf{18} (1993), 125--151.

		\bibitem{M1996}
		E. Mitidieri, Nonexistence of positive solutions of semilinear
		elliptic systems in $\R^N$, \emph{Differential Integral Equations}
		\textbf{9} (1996), 465--479.

\bibitem{M2026a}
    E.~Mitidieri,
    Rellich identities and the Lane--Emden conjecture near the critical hyperbola,
    preprint (2026), \href{https://arxiv.org/abs/2612.07306}{arXiv:2612.07306}.

		\bibitem{M2026b}
		E. Mitidieri, The Lane--Emden conjecture via the Rellich identity and
		De Giorgi--Stampacchia truncations, preprint (2026),
		\href{https://arxiv.org/abs/2612.18920}{arXiv:2612.18920}.

		\bibitem{MVS2017}
		V. Moroz and J. Van Schaftingen, A guide to the Choquard equation,
		\emph{J. Fixed Point Theory Appl.} \textbf{19} (2017), 773--813.

\bibitem{MHH2017}
    F.~Mtiri, A.~Harrabi, and H.~Hajlaoui,
    Liouville theorems for stable solutions of the weighted Lane--Emden system,
    \emph{Discrete Contin. Dyn. Syst.} \textbf{37} (2017), 265--279.

\bibitem{MY2019}
    F.~Mtiri and D.~Ye,
    Liouville theorems for stable at infinity solutions of Lane--Emden system,
    \emph{Nonlinearity} \textbf{32} (2019), 910--926.

		\bibitem{NTWX2026}
		M. Niu, Z. Tang, H. Wang, and X. Xie, Uniqueness and nonexistence
		theorems for mixed-order conformally invariant systems with exponentially
		increasing and convolution-type nonlinearities in $\R^n$,
		\emph{J. Differential Equations} \textbf{482} (2026), 114722.

\bibitem{NTWX2027}
    M.~Niu, Z.~Tang, H.~Wang, and X.~Xie,
  Liouville theorem for asymmetric fractional and higher-order Hartree system and its applications,  \href{https://www.aimsciences.org/article/doi/10.3934/dcds.2026.105590}
  {\emph{Discrete Contin. Dyn. Syst.} \textbf{63} (2027), Paper No.~105590}.

		\bibitem{O2026}
		OpenAI, \href{https://github.com/openai/math/tree/main/preprints/The-Subcritical-Henon-Lane-Emden-Conjecture-September-24-2026}{The subcritical H\'enon--Lane--Emden conjecture},
		preprint (24 September 2026).

		\bibitem{P2022}
		S. Peng, Existence and Liouville theorems for coupled fractional
		elliptic system with Stein--Weiss type convolution parts, \emph{Math.
		Z.} \textbf{302} (2022), 1593--1626.

\bibitem{P2012}
    Q.~H.~Phan,
    Liouville-type theorems and bounds of solutions for Hardy--H\'enon elliptic systems,
    \emph{Adv. Differential Equations} \textbf{17} (2012), 605--634.

		\bibitem{PQS2007}
		P. Pol\'a\v{c}ik, P. Quittner, and P. Souplet,
		Singularity and decay estimates in superlinear problems via
		Liouville-type theorems, I: Elliptic equations and systems,
		\emph{Duke Math. J.} \textbf{139} (2007), no.~3, 555--579.

\bibitem{PS1986}
    P.~Pucci and J.~Serrin,
    A general variational identity,
    \emph{Indiana Univ. Math. J.} \textbf{35} (1986), 681--703.

\bibitem{RZ2000}
    W.~Reichel and H.~Zou,
    Non-existence results for semilinear cooperative elliptic systems via moving
    spheres,
    \emph{J. Differential Equations} \textbf{161} (2000), 219--243.

\bibitem{SZ1994}
    J.~Serrin and H.~Zou,
    Non-existence of positive solutions of semilinear elliptic systems,
    in \emph{A Tribute to Ilya Bakelman}, Discourses Math. Appl. \textbf{3} (1994),
    55--68.

		\bibitem{SZ1996}
		J. Serrin and H. Zou, Non-existence of positive solutions of
		Lane--Emden systems, \emph{Differential Integral Equations}
		\textbf{9} (1996), 635--653.

		\bibitem{SZ1998}
		J. Serrin and H. Zou, Existence of positive solutions of the
		Lane--Emden system, \emph{Atti Sem. Mat. Fis. Univ. Modena}
		\textbf{46} (1998), 369--380.

		\bibitem{S2009}
		P. Souplet, The proof of the Lane--Emden conjecture in four space
		dimensions, \emph{Adv. Math.} \textbf{221} (2009), no.~5, 1409--1427.

\bibitem{S1995}
    M.~A.~S.~Souto,
    A priori estimates and existence of positive solutions of non-linear cooperative
    elliptic systems,
    \emph{Differential Integral Equations} \textbf{8} (1995), 1245--1258.

		\bibitem{T1976}
		G. Talenti, Best constant in Sobolev inequality, \emph{Ann. Mat. Pura
		Appl.} (4) \textbf{110} (1976), 353--372.

		\bibitem{W2024}
		J. Wang, Classification and qualitative analysis of positive solutions
		of the nonlinear Hartree type system, \emph{Math. Z.} \textbf{306}
		(2024), Paper No.~5.

\bibitem{XL2026}
    Y.~Xu and H.~Luo,
    Liouville type theorems for higher order elliptic systems,
    \emph{J. Differential Equations} \textbf{453} (2026), Paper No.~113823.

		\bibitem{YRZ2022}
		M. Yang, V. D. R\u{a}dulescu, and X. Zhou, Critical Stein--Weiss
		elliptic systems: symmetry, regularity and asymptotic properties of
		solutions, \emph{Calc. Var. Partial Differential Equations}
		\textbf{61} (2022), Paper No.~109.

\bibitem{Z2027}
    R.~Zhang,
    Liouville-type theorems for the higher order Hartree type Hamiltonian system,
    \emph{Discrete Contin. Dyn. Syst. Ser. S} \textbf{35} (2027), 185--212 (published
    online 31 August 2026).

\bibitem{Z2002}
    H.~Zou,
    A priori estimates for a semilinear elliptic system without variational structure
    and their applications,
    \emph{Math. Ann.} \textbf{323} (2002), 713--735.

\end{thebibliography}
\end{document}